\documentclass[11pt,reqno]{amsart}
\usepackage[T1]{fontenc}
\usepackage{lmodern}
\usepackage{amsmath,amssymb,amsthm,mathtools}
\usepackage[margin=1.03in]{geometry}
\usepackage{microtype}
\usepackage{enumitem}
\usepackage{xcolor}
\definecolor{revisionorange}{HTML}{B74D00}

\ifdefined\SpringerReviewOnly
  
\fi
\usepackage[colorlinks=true,linkcolor=blue!45!black,citecolor=blue!45!black,urlcolor=blue!45!black]{hyperref}
\usepackage{booktabs}
\usepackage{tikz}
\allowdisplaybreaks[2]
\setlist[enumerate]{leftmargin=*,itemsep=3pt}
\setlist[itemize]{leftmargin=*,itemsep=3pt}
\newtheorem{theorem}{Theorem}[section]
\newtheorem{lemma}[theorem]{Lemma}
\newtheorem{proposition}[theorem]{Proposition}
\newtheorem{corollary}[theorem]{Corollary}
\newtheorem{externaltheorem}[theorem]{External theorem}
\theoremstyle{definition}
\newtheorem{definition}[theorem]{Definition}
\newtheorem{example}[theorem]{Example}
\theoremstyle{remark}
\newtheorem{remark}[theorem]{Remark}
\newcommand{\qbinom}[2]{\genfrac{[}{]}{0pt}{}{#1}{#2}_{q}}
\newcommand{\Gaus}[2]{\qbinom{#1}{#2}}
\newcommand{\qfac}[1]{(q;q)_{#1}}

\newcommand{\nstat}{\mathfrak n}
\newcommand{\cc}{\operatorname{cc}}
\newcommand{\one}{\mathbf 1}
\newcommand{\sgn}{\operatorname{sgn}}

\newcommand{\FP}{\mathsf{FP}}
\newcommand{\NP}{\mathsf{NP}}
\newcommand{\sharpP}{\#\mathsf{P}}
\newcommand{\sharpL}{\#\mathsf{L}}
\newcommand{\sharpTISP}{\#\mathsf{TISP}}
\newcommand{\GapL}{\mathsf{GapL}}
\newcommand{\coNP}{\mathsf{coNP}}
\newcommand{\PP}{\mathsf{P}}

\newcommand{\Z}{\mathbb Z}  
\newcommand{\N}{\mathbb Z_{\ge0}}
\newcommand{\A}{\mathcal A}
\newcommand{\C}{\mathcal C}
\newcommand{\F}{\mathcal F}
\newcommand{\ip}[2]{\left\langle #1,#2\right\rangle}

\title[Two-row Kronecker coefficients via Gaussian forests]{Two-row Kronecker coefficients\\via Gaussian forests}
\author{Aaron Lauda and Greta Panova}
\address{University of Southern California, Los Angeles, USA. \texttt{lauda,gpanova@usc.edu}}
\date{December 6, 2026}
\hypersetup{
 pdftitle={Two-row Kronecker coefficients via Gaussian forests},
 pdfsubject={Positive forest formulas, unary counting complexity, positivity, and logarithmic space},
 pdfkeywords={Kronecker coefficients, rigged configurations, GOS, KOH, counting complexity}
}
\begin{document}
\begin{abstract}
We give a positive combinatorial formula for $g(\lambda,\mu,(n-k,k))$ for arbitrary partitions $\lambda,\mu\vdash n$. The combinatorial objects are labeled forests of rooted trees equipped with a partition configuration and ballot markings. The proof realizes $(s_\lambda*s_\mu)(1,q)$ as a normalized rectangular parabolic Kostka polynomial and reinterprets this as a specialization of a Kirillov--Schilling--Shimozono rigged configurations formula. Its centered Gaussian expansion then gives the forests through the marked-tree construction of Pak--Panova--Swanson.  The marked forests give membership in $\sharpP$ for partitions supplied as lists of parts encoded in either binary or unary. An explicit contingency table count reduction gives $\sharpP$-completeness under deterministic polynomial-time Turing reductions even for unary input.  
We also analyze the space needed to count the forests, which is $O((\ell(\lambda)+\ell(\mu))\log(2+n)+\log^2(2+n))$ for inputs in unary. 
\end{abstract}
\maketitle

\section{Introduction}

Kronecker coefficients are the multiplicities of irreducible representations of the symmetric group in the tensor product of two other irreducible representations. Equivalently, for partitions $\lambda,\mu,\nu\vdash n$, they are defined via Schur functions by
\[
 s_\lambda*s_\mu=\sum_{\nu\vdash n}g(\lambda,\mu,\nu)s_\nu,
\]
where $*$ denotes the internal product of symmetric functions. Murnaghan initiated the study of these multiplicities in 1938 \cite{Mur38}, quickly realizing that they are difficult to compute. Following the proof of the Littlewood--Richardson rule for the analogous $GL_N(\mathbb{C})$ multiplicities in the 1970's, researchers in algebraic combinatorics turned their attention to the Kronecker coefficients searching for a positive combinatorial formula. To this day a positive combinatorial interpretation in general remains a central problem in algebraic combinatorics and was coined as Problem 10 in Stanley's influential survey~\cite{Sta00}. Over time various special cases have been resolved, the most general ones are when one partition is a hook and the others arbitrary~\cite{Bla17,Liu17}, when one partition is a two-row $(n-k,k)$ with another one satisfying $\max\{\lambda_1,\ell(\lambda)\}\geq 2k-1$~\cite{BO05}, and several others, see~\cite{PanCDM} for the detailed background. Here we consider arbitrary unrestricted partitions $\lambda,\mu$ and a two-row third partition $\nu=(n-k,k)$. 

While ``positive combinatorial interpretation'' is not formally defined, the closest, at present, formal definition is through computational complexity theory. For these types of problems the question translates to ``determine if the problem of computing the Kronecker coefficients is in the class $\sharpP$''. 
In~\cite[Conjecture~5.17]{PanCDM} the second author conjectured that computing Kronecker coefficients with \emph{one} two-row partition belongs to $\sharpP$ if and only if the unrestricted computation belongs to $\sharpP$, which would make the special two-row case as difficult as the general. Here we exhibit a combinatorial interpretation for $g(\lambda,\mu,\nu)$ when only $\nu=(n-k,k)$, thereby showing that it is in $\sharpP$. This limits the approaches to showing that computing general Kronecker coefficients is not in $\sharpP$  under reasonable complexity theoretic assumptions. 

The proof starts with the identity
\begin{equation}\label{eq:intro-difference}
 g(\lambda,\mu,(n-k,k))=[q^k](1-q)F_{\lambda,\mu}(q),
 \qquad F_{\lambda,\mu}(q)=(s_\lambda*s_\mu)(1,q),
\end{equation}
where the coefficients of $F_{\lambda,\mu}(q)$ are sums of
products of Littlewood--Richardson coefficients, as observed
in the proof of \cite[Lemma~3.1]{PP14}. The difficulty in
obtaining a positive combinatorial rule from this identity
is that it expresses the Kronecker coefficient as a difference
of two nonnegative integers.

For $\lambda=\mu$ rectangular, $F_{\lambda,\mu}(q)$ is a
Gaussian polynomial. In this case, Pak, Panova and Swanson
\cite{PPS26} give a combinatorial interpretation of its
successive differences in terms of rooted labeled trees.
Their construction also gives a positive rule for plethysm
coefficients with two-row output.

Our approach is to reduce the general case to a similar
combinatorial problem. Using a fermionic expansion, we express
$F_{\lambda,\mu}(q)$ as a sum of shifted products of Gaussian
polynomials. The key observation is that every summand is
symmetric and unimodal about the same center $n/2$.
Consequently, the successive differences in
\eqref{eq:intro-difference} are nonnegative term by term
for $k\le n/2$. Applying the marked-tree construction of~\cite{PPS26} to each product gives a positive
combinatorial rule in terms of marked forests.

Our combinatorial objects are \emph{marked forests} $\F(\lambda,\mu)$, specified in detail in Definition~\ref{def:global-forest}. A forest begins with an admissible tuple of partitions. Each occupied string in the tuple supplies a Gaussian polynomial, which is expanded as a generating function of rooted KOH trees as in~\cite{PPS26}. The resulting ordered leaves have widths $d_1,\ldots,d_t\ge0$, and the forest has a shift to center $r_F\ge0$, constrained by $2r_F+\sum_i d_i=n$. The order on the leaves is part of the construction and is fixed before any labels are assigned.

\begin{theorem}[Positive forest rule]\label{thm:main-intro}
Let $\lambda,\mu\vdash n$ and $0\le k\le\lfloor n/2\rfloor$. Then
\begin{equation}\label{eq:intro-forest}
 (s_\lambda*s_\mu)(x,y)
 =\sum_{F\in\F(\lambda,\mu)}(xy)^{r_F}
       \prod_{i=1}^{t(F)}h_{d_i}(x,y).
\end{equation}
In particular, $g(\lambda,\mu,(n-k,k))$ is the number of forests $F\in\F(\lambda,\mu)$ together with integer labels $z_1,\ldots,z_{t(F)}$ satisfying
\begin{equation}\label{eq:intro-ballot}
 \begin{gathered}
 H_0:=0,\qquad
 0\le z_i\le\min(d_i,H_{i-1}),\qquad
 H_i:=H_{i-1}+d_i-2z_i,\\
 H_{t(F)}:=n-2k.
 \end{gathered}
\end{equation}
Every such labeled forest is counted once.
\end{theorem}

We describe the centered expansion underlying the theorem. For $n>0$, put $a=\ell(\lambda)$ and $b=\ell(\mu)$. Let $n_i$ be the successive partial sums of
\[
 \mu_b,\ldots,\mu_1,-\lambda_1,\ldots,-\lambda_a,
\]
and consider
\[
 \boldsymbol\nu=(\nu^1,\ldots,\nu^{a+b-1}),\qquad
 \nu^i\vdash n_i,\qquad \nu^0=\nu^{a+b}=\varnothing.
\]
For a partition $\rho$, let $m_j(\rho)$ be its number of parts equal to $j$, and let $Q_j(\rho)=\sum_t\min(j,\rho_t)$. Define
\[
 p_{ij}=Q_j(\nu^{i-1})-2Q_j(\nu^i)+Q_j(\nu^{i+1})
               +3j\,\one_{i=b},
 \qquad
 e(\boldsymbol\nu)=\frac12\left(n-\sum_{i=1}^{a+b-1}
                  \sum_{j=1}^{n}m_j(\nu^i)p_{ij}\right).
\]
The set $\C(\lambda,\mu)$ consists of these tuples with $p_{ij}\ge0$ whenever $m_j(\nu^i)>0$. Theorem~\ref{thm:centered-kirillov} gives the expansion
\begin{equation}\label{eq:intro-gaussian}
 F_{\lambda,\mu}(q)=
 \sum_{\boldsymbol\nu\in\C(\lambda,\mu)}q^{e(\boldsymbol\nu)}
 \prod_{i=1}^{a+b-1}
 \prod_{\substack{1\le j\le n\\m_j(\nu^i)>0}}
       \qbinom{m_j(\nu^i)+p_{ij}}{m_j(\nu^i)}~.
\end{equation}
Expanding each Gaussian factor by the KOH identity (the algebraic form \cite{Zei89} of O'Hara's constructive unimodality argument \cite{OH90}) as in~\cite{PPS26}, and homogenizing gives \eqref{eq:intro-forest}. 
In every summand, $e(\boldsymbol\nu)$ is a nonnegative integer and the degree of the Gaussian product is $n-2e(\boldsymbol\nu)$. Thus, every summand is symmetric about the same center $n/2$.

The expansion \eqref{eq:intro-gaussian} rests on Kirillov's specialization identity \cite{Kir00,Kir15}, which relates $F_{\lambda,\mu}(q)$ to a parabolic Kostka polynomial for three equal rectangles. To compute this polynomial, we group rectangular Littlewood--Richardson tableaux by the shape occupied by their first two alphabet blocks. For the outer shape used here, Greene's theorem \cite{Gre74} gives charge $n+d$, where $d$ is the number of cells of this two-block shape strictly to the right of the rectangle. A Vandermonde coefficient extraction and the Schur coproduct identify the resulting weighted sum with $q^nF_{\lambda,\mu}(q)$ via the expansion in~\cite{PP14}. After division by $q^n$, the Kirillov--Schilling--Shimozono formula \cite{KSS02} gives the centered Gaussian expansion \eqref{eq:intro-gaussian}. Expanding its factors by KOH gives a sum over forests. The two-variable Pieri rule gives the leaf markings from~\cite{PPS26}, and the markings with terminal value $H_t=n-2k$ count $g(\lambda,\mu,(n-k,k))$.
 Our forests follow the GOS-tree framework of Pak--Panova--Swanson \cite[Theorem~3.6, Remark~3.7 and Definition~3.8]{PPS26}, with the three-rectangle configurations supplying the roots.

 Encoding each partition by its list of parts written in binary, we obtain a polynomial-size certificate by compressing the forest. The resulting verifier puts two-row Kronecker counting in $\sharpP$ for both binary and unary input of the part sizes $\lambda_1, \lambda_2,\ldots$ of the two partitions.   For hardness, Theorem~\ref{thm:lr-realization} realizes each $c^\rho_{\alpha,\beta}$  as a single two-row Kronecker coefficient of size $N\le4|\rho|^2$, with one of the other inputs rectangular. Theorem~\ref{thm:ct-realization} gives a direct realization of the number of nonnegative contingency tables. Panova's unary hardness results~\cite{Pan26CT} therefore imply $\sharpP$-completeness under polynomial-time Turing reductions for unary inputs. The coefficient embeddings preserve the count exactly.

The combinatorial rule puts positivity in $\NP$ and vanishing in $\coNP$. We give a complete existential system of integer conditions for positivity, including the exceptional support patterns of individual Gaussian factors. There are also polynomial-time decision results at the boundary. Positivity at $k=\kappa:=n-|\lambda\cap\mu|$ reduces to a single LR coefficient. At $k=\kappa+1$, a common removable-corner condition gives an explicit cancellation into $O(n)$ nonnegative LR coefficients; see Theorem~\ref{thm:near-boundary-cancellation}. For unrestricted prescribed $k$,  $\NP$-hardness of positivity or membership of positivity itself in $\coNP$ remain open. Counting hardness alone does not establish either statement.

Section~\ref{sec:preliminaries} establishes the symmetric-function identities. Section~\ref{sec:rectangular-identity} defines  $K$ by tableaux and $\widehat K$ by monomial extraction, then compares both with $F$.  Section~\ref{sec:kss} states the fermionic specialization proved in Appendices~\ref{app:kss} and~\ref{app:kss-special-grading}. Section~\ref{sec:forests} constructs the forests from the centered identity. The remaining sections treat counting complexity, positivity, logarithmic space, representation theoretic meaning and further questions.
The appendices contain proofs of the relevant identities extracted from the literature.

\subsection*{Acknowledgments}
 
A.D.L.\ was partially supported by NSF grant  DMS-2601214 and the Simons Foundation Collaboration Grant on New Structures in Low-Dimensional Topology MPS-LDT-00920756 and SFI-MPS-LDT-00014760-01. 
G.P.\ was partially supported by NSF grants CCF-2302174  and DMS-2348843. 
This work was also supported in part by a grant of access to OpenAI models through the ChatGPT for Academic Researchers program. 
The second author thanks \'Alvaro Guti\'errez, Christian Ikenmeyer, Anne Schilling and Joshua Swanson for many fruitful discussions on topics appearing in this article.

\subsection*{A remark on the use of AI} The origin of this paper says something about the role of humans in what Terence Tao has called ``Math 2.0'', or AI-assisted mathematics.  
Both authors had been experimenting independently with the available models in search of a
combinatorial interpretation of Kronecker coefficients. The second author's
attempts to extend her earlier work had been unsuccessful. The first author
has long expected the diagrammatic calculus of categorified quantum groups
to be useful for proving identities in symmetric functions, and directed
his agent to approach the problem through categorification.

To give some indication of how this helped, recall that in the Grassmannian realization of categorified
$\mathfrak{sl}_2$~\cite{Lau10}, the dot labeled by the first elementary symmetric function
acts on a thick strand~\cite{KLMS12} by Pieri's rule, adding one box. Its cokernel counts
the Lefschetz strings beginning in each degree, and the graded dimension of
the cohomology of a Grassmannian is a Gaussian polynomial. This suggested
seeking an expansion of $(s_\lambda*s_\mu)(1,q)$ into shifted products of
Gaussian polynomials, all symmetric about the same center. With this specific
target, the model identified the relevant formulas of Kirillov and of
Kirillov--Schilling--Shimozono and connected them with the work of Pak,
Panova and Swanson.

So the first author's insistence on categorified quantum groups led his AI
to an application of a paper of the second author. Categorified quantum
groups do not appear in the proofs. The model also assisted with initial versions
of the proofs. We have since verified and reworked the arguments and
their presentation.

\section{Symmetric functions and coefficient extraction}\label{sec:preliminaries}

We work in the ring of symmetric functions $\Lambda$ over $\mathbb Q$, and use bracket notation for substitution of alphabets. Basic definitions and facts follow~\cite{Mac95}. The plethystic substitution is defined as a homomorphism via its action on the power sum basis as $p_r[X+Y]=p_r[X]+p_r[Y]$, $p_r[XY]=p_r[X]p_r[Y]$, and $p_r[qX]=q^rp_r[X]$. The alphabet $1+q$ consists of the two letters $1,q$. For a partition $\rho$, let $m_j(\rho) = \#\{ i: \rho_i=j\}$ be the number of parts equal to $j$, and put
\[
 z_\rho=\prod_{j\ge1}j^{m_j(\rho)}m_j(\rho)!.
\]
The Hall scalar product on $\Lambda$ is determined by
$\ip{p_\rho}{p_\sigma}=\delta_{\rho,\sigma}z_\rho$.
The Schur functions form another important basis for $\Lambda$, and are orthonormal for this product, so $\ip{s_\lambda}{s_\mu}=1$ if $\lambda=\mu$ and $0$ otherwise.

For an alphabet $X=(x_1,\ldots,x_d)$, write
\[
 \delta_d=(d-1,d-2,\ldots,0),\qquad
 \Delta_d(X)=\prod_{1\le i<j\le d}(x_i-x_j),\qquad
 \A_v(X)=\det(x_i^{v_j})_{i,j=1}^d.
\]
We use the bialternant definition for Schur functions
\begin{equation}\label{eq:bialternant-background}
 s_\rho(X)=\frac{\A_{\rho+\delta_d}(X)}{\Delta_d(X)},
 \qquad \ell(\rho)\le d.
\end{equation}
Partitions are padded with zeros when their length is prescribed. Laurent monomial extraction is denoted by $[X^v]$. Geometric products involving $q$ are expanded as formal power series in $q$.

The determinant and bialternant construction goes back to Cauchy \cite{Cau15}; see \cite[Ch.~I, (3.1)]{Mac95} for the present conventions.
The product coefficients
\[
 c^\rho_{\alpha,\beta}=\ip{s_\rho}{s_\alpha s_\beta}
\]
are the Littlewood--Richardson coefficients \cite{LR34}; their tableau rule and the modern symmetric-function identities are treated in \cite[Ch.~I, \S5 and~9]{Mac95}. We record the exact forms needed here, with self-contained proofs collected in Appendix~\ref{app:symmetric-proofs}.

\begin{lemma}[Cauchy~\cite{Cau41}, coproduct, and skew adjunction]\label{lem:cauchy-coproduct}
For independent alphabets $X,Y$,
\begin{align}
 \prod_{x\in X,y\in Y}(1-xy)^{-1}
   &=\sum_\rho s_\rho[X]s_\rho[Y],\label{eq:cauchy-background}\\
 s_\rho[X+Y]
   &=\sum_{\alpha,\beta}c^\rho_{\alpha,\beta}
                       s_\alpha[X]s_\beta[Y]
     =\sum_\alpha s_\alpha[X]s_{\rho/\alpha}[Y],
       \label{eq:coproduct-background}\\
 s_{\rho/\alpha}
   &=\sum_\beta c^\rho_{\alpha,\beta}s_\beta,
 \qquad
 \ip{s_{\rho/\alpha}}{f}=\ip{s_\rho}{s_\alpha f}.
       \label{eq:skew-adjoint-background}
\end{align}
Here $s_{\rho/\alpha}=0$ unless $\alpha\subseteq\rho$ as Young diagrams.
\end{lemma}

These formulas are \cite[Ch.~I, (4.3), (5.3), and (5.9)]{Mac95}. We will also use the involution $\omega(s_\rho)=s_{\rho'}$, where $\rho'$ denotes conjugation of the shape. On power sums it is given by $\omega(p_r)=(-1)^{r-1}p_r$.

\begin{lemma}[Vandermonde extraction]\label{lem:vandermonde}
If $f$ is a symmetric polynomial in $d$ variables and $\ell(\rho)\le d$, then
\[
 [s_\rho]f=[X^{\rho+\delta_d}]\Delta_d(X)f(X).
\]
If $f$ is a symmetric Laurent polynomial and $a,b\in\mathbb Z^d$, then
\begin{equation}\label{eq:coefficient-reciprocity}
 [X^b]\A_a(X)f(X^{-1})
       =[X^a]\A_b(X)f(X).
\end{equation}
Both assertions hold coefficientwise for formal power series in an additional variable.
\end{lemma}

The internal product is determined by
\begin{equation}\label{eq:internal-power-sums}
 p_\rho*p_\sigma=\delta_{\rho,\sigma}z_\rho p_\rho;
\end{equation}
see \cite[Ch.~I, (7.12)]{Mac95}.  This is the product of characters of the symmetric group under the Frobenius characteristic map. Since the signs of $\omega$ cancel in the two inputs of \eqref{eq:internal-power-sums},
\begin{equation}\label{eq:simultaneous-conjugation}
 s_{\lambda'}*s_{\mu'}=s_\lambda*s_\mu.
\end{equation}

The internal product also has the scalar-product realization
\begin{equation}\label{eq:internal-scalar-product}
 (s_\lambda*s_\mu)[Z]=\ip{s_\lambda[ZX]}{s_\mu[X]}_X.
\end{equation}
This follows at once by checking power sums.

\begin{lemma}[{\cite[proof of Lemma~3.1]{PP14}}]\label{lem:F}
For $\lambda,\mu\vdash n$, set $F_{\lambda,\mu}(q)=(s_\lambda*s_\mu)(1,q)$. Then
\begin{align}
 F_{\lambda,\mu}(q)
  &=\sum_{\alpha,\beta}q^{|\beta|}
                  c^\lambda_{\alpha,\beta}c^\mu_{\alpha,\beta},
       \label{eq:F-LR}\\
 g(\lambda,\mu,(n-k,k))
  &=[q^k](1-q)F_{\lambda,\mu}(q),
       \qquad 0\le k\le\lfloor n/2\rfloor.
       \label{eq:F-difference}
\end{align}
The sum in \eqref{eq:F-LR} runs over all pairs of partitions with $|\alpha|+|\beta|=n$.
\end{lemma}

We provide its proof in Appendix~\ref{app:symmetric-proofs} for completeness.

The following are some straightforward observations on symmetric functions. 

\begin{lemma}[Rotation and disconnected skew shapes]\label{lem:rotation}
A $180^\circ$ rotation preserves the skew Schur function. If a skew diagram is a union of components with disjoint rows and columns, its skew Schur function is the product of the skew Schur functions of the components.
\end{lemma}

\begin{lemma}[One-box Pieri]\label{lem:one-box-pieri}
For every partition $\eta$,
\[
 s_1s_\eta=\sum_{\rho:\,\rho/\eta\text{ is one box}}s_\rho.
\]
Consequently, $s_1^\perp s_{\mu/\eta}
=\sum_{\rho:\,\rho/\eta\text{ is one box}}s_{\mu/\rho}$.
\end{lemma}

\begin{lemma}[Pieri in two variables]\label{lem:binary-pieri}
For $a,b\ge0$,
\begin{equation}\label{eq:binary-pieri}
 h_a(x,y)h_b(x,y)
     =\sum_{z=0}^{\min(a,b)}(xy)^z h_{a+b-2z}(x,y).
\end{equation}
\end{lemma}

This is the two-variable instance of Pieri's formula; see \cite{Pie93} for the original Schubert-calculus formula and \cite[Ch.~I, (5.16)]{Mac95} for its symmetric-function form. Equivalently, \eqref{eq:binary-pieri} is the $\mathrm{GL}_2$ Clebsch--Gordan decomposition, because
$s_{(u+v,v)}(x,y)=(xy)^v h_u(x,y)$. The proof itself is completely combinatorial.

\section{Rectangular Kostka polynomials and the identity with \texorpdfstring{$F$}{F}}
\label{sec:rectangular-identity}

We first define the Kostka polynomial combinatorially, as in the charge
description recalled by Kirillov--Schilling--Shimozono
\cite[\S2.1, (2.3)]{KSS02}. We then give its equivalent monomial
expression and prove the required identity with $F$. The algebraic
definition is due to Shimozono--Weyman \cite[\S2.1, (2.2)--(2.4)]{SW98};
its equality with the charge generating function is Shimozono's theorem
\cite[Theorem~11]{Shi01}. We give an independent proof of this equality
for the two-rectangle polynomials and the three-rectangle shapes used
below. 

\subsection{The tableau definition}

Let $E=(w^h)$ be a rectangular partition and let $E^N$ mean a sequence of $N$ copies of this
rectangle, rather than a power of a partition. Divide the alphabet
$\{1,\ldots,Nh\}$ into $N$ consecutive blocks
\[
 A_i=\{(i-1)h+1,\ldots,ih\},\qquad 1\le i\le N.
\]
Let $Y_i$ be the tableau of shape $E$ whose $r$th row is filled with
$(i-1)h+r$. The row word of a semistandard tableau is read from the
bottom row to the top, each row from left to right. Write
$\operatorname{Ins}(u)$ for its ordinary row-insertion tableau under RSK and
$u|_A$ for the subword consisting of letters in $A$.

\begin{definition}[Rectangular LR tableaux and charge]
\label{def:tableau-K}
For a partition $P\vdash Nwh$, let $\operatorname{LRT}(P;E^N)$ consist
of the semistandard tableaux $T$ of shape $P$ such that
\[
 \operatorname{Ins}(\operatorname{word}(T)|_{A_i})=Y_i
 \qquad(1\le i\le N).
\]
For $1\le i<N$, let $d_i(T)$ be the number of cells strictly to the
right of column $w$ in
\[
 \operatorname{Ins}\bigl(\operatorname{word}(T)|_{A_i\cup A_{i+1}}\bigr).
\]
Define
\begin{equation}\label{eq:tableau-K}
 c_{E^N}(T):=\sum_{i=1}^{N-1}(N-i)d_i(T),\qquad
 K_{P;E^N}(q):=\sum_{T\in\operatorname{LRT}(P;E^N)}q^{c_{E^N}(T)}.
\end{equation}
An empty tableau set gives the zero polynomial.
\end{definition}

In particular, $c_{E^2}=d_1$ and $c_{E^3}=2d_1+d_2$.
For equal rectangles this is exactly the generalized charge, not the
ordinary charge of an arbitrarily standardized tableau. In Shimozono's
definition \cite[\S2.6, (2.1)]{Shi01}, generalized charge is an average
over rectangle switches. Equal adjacent rectangles act trivially
\cite[Theorem~9(A7)]{Shi01}, so the average reduces to
\eqref{eq:tableau-K}. Appendix~\ref{app:tableau-comparison} explains
this simplification directly. The standard-tableau convention
$\operatorname{CLR}$ used in KSS is related to this convention by their
standardization map \cite[Remark~2.6]{KSS02}; its ungraded version is
described in Appendix~\ref{app:kss}.

\begin{proposition}[Specialization at one]\label{prop:K-one}
For every $N\ge1$,
\[
 K_{P;E^N}(1)=[s_P]s_E^N.
\]
\end{proposition}
\begin{proof}
Group the tableaux by the shapes of their restrictions to
$A_1\cup\cdots\cup A_i$. For each consecutive pair of shapes
$\rho\subseteq\sigma$, the number of extensions rectifying to the
prescribed tableau $Y_i$ is $c^\sigma_{\rho,E}$, by the rectification
form of the LR rule \cite{White81,RW84}. Multiplying along the chain
and summing its intermediate shapes gives $[s_P]s_E^N$.
\end{proof}

\subsection{The monomial expression}

\begin{definition}[Algebraic expression]\label{def:parabolic-K}
Put $d=Nh$ and divide $X=(x_1,\ldots,x_d)$ into $N$ consecutive
blocks of size $h$. For $P\vdash Nwh$ with $\ell(P)\le d$, set
\begin{equation}\label{eq:K-coefficient}
 \widehat K_{P;E^N}(q)
 :=[X^{w\one+\delta_d}]\Delta_d(X)s_P(X)
 \prod_{\substack{i<j\\i,j\text{ in different blocks}}}
                  (1-qx_j/x_i)^{-1}.
\end{equation}
\end{definition}

The temporary notation $\widehat K$ separates a finite monomial
calculation from its tableau interpretation. The known general
identification is $\widehat K=K$ for equal rectangles
\cite[Theorem~11]{Shi01}. To compare the algebraic conventions,
expand $\Delta_ds_P$ as an alternant. Formula~\eqref{eq:K-coefficient}
becomes
\begin{equation}\label{eq:K-signed-extraction}
 \sum_{\sigma\in S_d}\sgn(\sigma)
 [X^{\sigma(P+\delta_d)-w\one-\delta_d}]
 \prod_{\substack{i<j\\i,j\text{ in different blocks}}}
                  (1-qx_i/x_j)^{-1}.
\end{equation}
This is the parabolic $q$-Kostant formula of
Shimozono--Weyman \cite[Proposition~6]{SW98}. In particular the ratios
in~\eqref{eq:K-coefficient} are $x_j/x_i$, no factorial is present,
and there is no substitution $q\mapsto q^{-1}$. The coefficients are polynomials, since pairing a nonnegative root flow with
$(d-1,d-2,\ldots,0)$ bounds its total flow by its prescribed weight.
At $q=1$ the cross-block factors cancel against the Vandermonde and
leave one Schur extraction in each block; this also gives
$\widehat K_{P;E^N}(1)=[s_P]s_E^N$.

\begin{lemma}[Two rectangles]\label{lem:two-rectangles}
For $\theta\subseteq(w^h)$, pad $\theta$ to length $h$ and put
\[
 \Omega_\theta=(w+\theta_1,\ldots,w+\theta_h,
                         w-\theta_h,\ldots,w-\theta_1).
\]
Then $s_E^2=\sum_{\theta\subseteq E}s_{\Omega_\theta}$, and for
$\Omega\vdash2wh$ of length at most $2h$,
\begin{equation}\label{eq:two-rectangles}
 K_{\Omega;E,E}(q)=\widehat K_{\Omega;E,E}(q)=
 \begin{cases}
 q^{|\theta|},&\Omega=\Omega_\theta\text{ for some }\theta\subseteq E,\\
 0,&\text{otherwise}.
 \end{cases}
\end{equation}
\end{lemma}
\begin{proof}
The multiplicity-free product and the tableau assertion follow
directly from the LR rule and rectangle complementation; their proof
is in Appendix~\ref{app:tableau-comparison}. We compute the algebraic
expression independently. Write the two blocks as $Y,Z$. Cauchy gives
\[
 \prod_{y\in Y,z\in Z}(1-qz/y)^{-1}
 =\sum_{\ell(\theta)\le h}q^{|\theta|}
                     s_\theta(Y^{-1})s_\theta(Z).
\]
Let $a=\Omega+\delta_{2h}$ and Laplace-expand $\A_a(Y,Z)$ along
the $Y$-rows. A term selects decreasing exponent sublists $a_I,a_J$
of size $h$. Lemma~\ref{lem:vandermonde} shows that its $Y$-extraction
is zero unless
\[
 a_I=(w+h)\one+\theta+\delta_h,
\]
when it is one. The $Z$-extraction is similarly zero unless
\[
 a_J=w\one-(\theta_h,\ldots,\theta_1)+\delta_h,
\]
again with coefficient one. Here one uses
\[
 \Delta_h(Z)(\textstyle\prod Z)^w s_\theta(Z^{-1})
 =\A_{w\one-(\theta_h,\ldots,\theta_1)+\delta_h}(Z).
\]
Every exponent in $a_I$ is at least $w+h$, and every exponent in
$a_J$ is at most $w+h-1$. Thus $I$ consists of the first $h$ columns
and its sign is positive. Concatenation gives
$\Omega=\Omega_\theta$; its nonnegative parts force $\theta_1\le w$.
This proves the algebraic assertion and hence the agreement of the
two definitions in this case.
\end{proof}

\subsection{Three rectangles}

Kirillov \cite[Theorem~6.6(i), (6.11)]{Kir00} identifies a principal
specialization of an internal Schur product with a parabolic Kostka
polynomial, up to a power of $q$; see also
\cite[Theorem~4.1(i), (4.7)]{Kir15}. The following is its
three-rectangle instance with an explicit normalization and a direct
proof. For $w=Q_1$, its outer shape is Kirillov's $[P,Q]_{3h}$.

\begin{theorem}[Three-rectangle specialization]\label{thm:three-rectangle}
Let $P,Q\vdash n$, with $\ell(P),\ell(Q)\le h$ and $Q_1\le w$.
Pad $P,Q$ to length $h$, put $E=(w^h)$, and define
\begin{align*}
 B&=(w^h,w-Q_h,\ldots,w-Q_1),\\
 \Gamma&=(w+P_1,\ldots,w+P_h,B).
\end{align*}
Then
\begin{equation}\label{eq:three-rectangle}
 K_{\Gamma;E^3}(q)=\widehat K_{\Gamma;E^3}(q)
                 =(s_P*s_Q)(q,q^2)
                 =q^n(s_P*s_Q)(1,q).
\end{equation}
\end{theorem}
\begin{proof}
Let $X$ be the first block and $U=Y\cup Z$ the last two. In the
kernel of~\eqref{eq:K-coefficient}, every exponent of a variable in
$X$ can only decrease. Its required extraction exponent is at least
$w+2h$. Every one of the last $2h$ entries of
$\Gamma+\delta_{3h}$ is at most $w+2h-1$. Hence only the first $h$
exponent columns can occur in the Laplace expansion along the
$X$-rows, with positive sign. Removing $(\prod X)^{w+2h}$ gives
\begin{align}
 \widehat K_{\Gamma;E^3}(q)
 ={}&[X^{\delta_h}U^{w\one+\delta_{2h}}]
 \Delta_h(X)s_P(X)\Delta_{2h}(U)s_B(U)\notag\\[-2pt]
 &\hspace{17mm}\cdot
 \prod_{x\in X,u\in U}(1-qu/x)^{-1}
 \prod_{y\in Y,z\in Z}(1-qz/y)^{-1}.
 \label{eq:first-block-extraction}
\end{align}
Apply Cauchy to the first product and write 
\[ 
\prod_{x\in X, u\in U} \frac{1}{1-qux^{-1}} = \sum_{\xi} s_\xi(qU)s_\xi(X^{-1}).
\] For its term indexed by $\xi$,
Lemma~\ref{lem:vandermonde} gives
\[
 [X^{\delta_h}]\Delta_h(X)s_P(X)s_\xi(X^{-1})
 =[X^{P+\delta_h}]\Delta_h(X)s_\xi(X)=\delta_{P,\xi}.
\]
Thus, the extraction in the $X$ variables forces $\xi=P$ and contributes $q^ns_P(U)$.
Expanding $s_Bs_P$ and applying Lemma~\ref{lem:two-rectangles}, we obtain
\begin{equation}\label{eq:algebraic-three-to-two}
 \widehat K_{\Gamma;E^3}(q)
 =q^n\sum_{\ell(\Omega)\le2h}c^\Omega_{B,P}
                       \widehat K_{\Omega;E,E}(q)
 =q^n\sum_{\theta\subseteq E}q^{|\theta|}c^{\Omega_\theta}_{B,P}.
\end{equation}

We now identify this polynomial with the combinatorially defined
$K$. Lemma~\ref{lem:three-block-charge} in
Appendix~\ref{app:tableau-comparison} proves directly that
$d_1(T)+d_2(T)=n$ for every $T\in\operatorname{LRT}(\Gamma;E^3)$.
Consequently its charge is $n+d_1(T)$. Its first two blocks have
shape $\Omega_\theta$, uniquely by Lemma~\ref{lem:two-rectangles},
and then $d_1(T)=|\theta|$. The number of extensions to $\Gamma$ is
$c^\Gamma_{\Omega_\theta,E}$. Since $\Gamma/E=P\sqcup B$ with
disjoint rows and columns, skew adjunction gives
$c^\Gamma_{\Omega_\theta,E}=c^{\Omega_\theta}_{B,P}$. Therefore
\begin{equation}\label{eq:three-to-two}
 K_{\Gamma;E^3}(q)=\widehat K_{\Gamma;E^3}(q)
 =q^n\sum_{\theta\subseteq E}q^{|\theta|}c^{\Omega_\theta}_{B,P}.
\end{equation}
This comparison uses neither the general charge-equivalence theorem
nor the fermionic formula.

Containment $\Omega_\theta\supseteq B$ is equivalent to
$\theta\subseteq Q$. In that case $\Omega_\theta/B$ consists of
$\theta$ in the upper $h$ rows and to the right of column $w$, and
a rotated copy of $Q/\theta$ in the lower $h$ rows and in columns
at most $w$. Lemma~\ref{lem:rotation} gives
$s_{\Omega_\theta/B}=s_\theta s_{Q/\theta}$ and 
$$c^{\Omega_\theta}_{B,P} = \langle s_{\Omega_\theta/B},s_P\rangle = \langle s_\theta s_{Q/\theta}, s_P\rangle = \sum_{\beta} c^{Q}_{\theta,\beta}\langle s_\theta s_\beta, s_P\rangle = \sum_\beta c^{Q}_{\theta,\beta}c^{P}_{\theta,\beta}.$$ Hence
\begin{align*}
 q^{-n}K_{\Gamma;E^3}(q) = \sum_{\theta, \beta \subseteq Q} q^{|\theta|} c^Q_{\theta,\beta}c^P_{\theta,\beta} = F_{P,Q}(q) = (s_P*s_Q)(1,q).  
\end{align*}
\end{proof}

\begin{corollary}[The normalized identity $K=F$]\label{cor:transpose-bridge}
Let $\lambda,\mu\vdash n>0$, $b=\ell(\mu)$, and
$r\ge\max(\lambda_1,\mu_1)$. Define
\[
 D=(r^b),\qquad
 \Lambda=(3r-\mu_b,\ldots,3r-\mu_1,\lambda).
\]
Then
\begin{equation}\label{eq:transpose-bridge}
 K_{\Lambda';D',D',D'}(q)=q^nF_{\lambda,\mu}(q).
\end{equation}
Thus $q^{-n}K_{\Lambda';(D')^3}$ is exactly the polynomial $F$ of
Pak--Panova, with no further normalization.
\end{corollary}
\begin{proof}
Reading columns gives
\[
 \Lambda'=(b+\lambda'_1,\ldots,b+\lambda'_r,
             b^r,b-\mu'_r,\ldots,b-\mu'_1).
\]
Apply Theorem~\ref{thm:three-rectangle} with
$h=r$, $w=b$, $P=\lambda'$, and $Q=\mu'$. The length conditions
follow from the width bound, and $Q_1=b$. Simultaneous conjugation
preserves the internal product by~\eqref{eq:simultaneous-conjugation}.
\end{proof}

\begin{remark}[The width assumption]\label{rem:width}
The range printed in \cite[Theorem~6.6(ii), (6.12)]{Kir00} is
insufficient. It permits $N=3$, $r=2$, $b=1$, and
$\lambda=\mu=(3)$, giving $\Lambda=(3,3)$ and three copies of $(2)$.
At $q=1$, the claimed equality up to a power of $q$ would equate
\[
 [s_{33}]s_2^3=1\qquad\text{and}\qquad(s_3*s_3)(1,1)=4.
\]
Here $s_2^2=s_4+s_{31}+s_{22}$ and only $s_{31}s_2$ contributes
$s_{33}$, by Pieri. The proof above does not use the printed range of part~(ii). It only uses its displayed safe width condition and agrees with the nondual statement, part~(i), of Kirillov's theorem.
\end{remark}

\section{The Kirillov--Schilling--Shimozono formula}\label{sec:kss}

We prove the specialization of the rectangular fermionic formula of
Kirillov, Schilling and Shimozono~\cite{KSS02} needed for arbitrary
two-row Kronecker coefficients. The proof is given in
Appendices~\ref{app:kss}--\ref{app:kss-special-grading}. It includes the
ungraded rectangular bijection, with its admissibility, inverse and image
arguments, and a direct calculation of the grading for the shapes below.
This specialization permits a shorter grading proof than the general
KSS theorem.

For a partition $\alpha$, let $m_j(\alpha)$ be the number of its parts equal
to $j$, and put
\[
 Q_j(\alpha)=\sum_t\min(j,\alpha_t)=\sum_{t=1}^j\alpha'_t,
 \qquad Q_0(\alpha)=0.
\]
For nonnegative integers $u,p$, write
\[
 \qbinom{u+p}{u}
 =\prod_{t=1}^{u}\frac{1-q^{p+t}}{1-q^t}.
\]

\begin{lemma}[Partitions in a rectangle]\label{lem:gaussian-box}
For $u,p\ge0$,
\begin{equation}\label{eq:gaussian-box}
 \qbinom{u+p}{u}
 =\sum_{p\ge J_1\ge\cdots\ge J_u\ge0}q^{J_1+\cdots+J_u}.
\end{equation}
This polynomial has nonnegative integer coefficients, degree $up$, constant
coefficient one, and symmetry center $up/2$.
\end{lemma}

\begin{theorem}[The required Kirillov--Schilling--Shimozono specialization]
\label{thm:kss-input}
Let $\lambda,\mu\vdash n>0$, put $b=\ell(\mu)$, and choose $r\ge n$.
Set
\[
 D=(r^b),\qquad
 \Lambda=(3r-\mu_b,\ldots,3r-\mu_1,\lambda).
\]
Consider sequences of partitions
$\boldsymbol\nu=(\nu^{1},\nu^{2},\ldots)$, with
$\nu^{0}=\varnothing$, satisfying
\begin{equation}\label{eq:kss-sizes}
 |\nu^{i}|=3r\min(i,b)-\sum_{t=1}^{i}\Lambda_t.
\end{equation}
All sufficiently late partitions in such a sequence are empty. Define
\begin{align}
 P_{ij}&=Q_j(\nu^{i-1})-2Q_j(\nu^{i})+Q_j(\nu^{i+1})
                  +3\min(j,r)\one_{i=b},\label{eq:kss-vacancies}\\
 h_{ij}&=(\nu^{i})'_j,\qquad
 \cc(\boldsymbol\nu)
       =\sum_{i,j\ge1}h_{ij}(h_{ij}-h_{i+1,j}).\label{eq:kss-cocharge}
\end{align}
Then
\begin{equation}\label{eq:kss-input}
 K_{\Lambda';D',D',D'}(q)
 =\sum_{\substack{\boldsymbol\nu\text{ satisfying }\eqref{eq:kss-sizes}\\
                   P_{ij}\ge0\text{ for all }i,j\ge1}}
 q^{\cc(\boldsymbol\nu)}
 \prod_{i,j\ge1}
       \qbinom{P_{ij}+m_j(\nu^{i})}{m_j(\nu^{i})}.
\end{equation}
An impossible size condition gives an empty sum. Factors with
$m_j(\nu^{i})=0$ are one, so every product is finite.
\end{theorem}

An admissible sequence in this theorem is a \emph{configuration}. A
\emph{rigging} of a configuration assigns to each pair $(i,j)$ a partition
\begin{equation}\label{eq:kss-rigging-box}
 J^{i,j}\subseteq
       \bigl(P_{ij}^{\,m_j(\nu^{i})}\bigr).
\end{equation}
Thus a rigging is a weakly decreasing list of $m_j(\nu^{i})$ integers
between zero and $P_{ij}$, with zero parts allowed. Parts of equal length
are indistinguishable. The cocharge of the resulting rigged configuration
is
\begin{equation}\label{eq:kss-total-cocharge}
 \cc(\boldsymbol\nu,J)
   =\cc(\boldsymbol\nu)+\sum_{i,j}|J^{i,j}|.
\end{equation}
The base cocharge is a nonnegative integer. Setting $h_{0j}=0$ gives
\[
 2\cc(\boldsymbol\nu)
   =\sum_{i\ge0,\,j\ge1}(h_{ij}-h_{i+1,j})^2.
\]

\begin{proof}[Proof of Theorem~\ref{thm:kss-input}]
Apply Theorem~\ref{thm:kss-special-fermionic} of
Appendix~\ref{app:kss-special-grading} with
\[
 h=r,\quad w=b,\quad P=\lambda',\quad Q=\mu',\quad
 E=D'=(b^r),\quad\Gamma=\Lambda'.
\]
The hypotheses hold because $r\ge n$ and $Q_1=b$.
For these data its configuration size constraint reads
\[
 |\nu^{i}|=\sum_{t>i}\Lambda_t-3r\max(b-i,0)
          =3r\min(i,b)-\sum_{t\le i}\Lambda_t.
\]
The source partition at site $b$ is $(r,r,r)$, and is empty at every
other site. Since $Q_j(r,r,r)=3\min(j,r)$, its vacancy numbers are
exactly~\eqref{eq:kss-vacancies}. Consequently
\[
 K_{\Lambda';D',D',D'}(q)
       =\sum_{(\boldsymbol\nu,J)}q^{\cc(\boldsymbol\nu,J)}.
\]
For a fixed configuration the riggings at distinct pairs $(i,j)$ can be
chosen independently. Lemma~\ref{lem:gaussian-box} therefore gives
\[
 \sum_Jq^{\sum_{i,j}|J^{i,j}|}
     =\prod_{i,j\ge1}
         \qbinom{P_{ij}+m_j(\nu^{i})}{m_j(\nu^{i})}.
\]
Grouping the preceding sum by the underlying configuration proves the
theorem.
\end{proof}

\begin{remark}[Scope of the proof]\label{rem:kss-proof-scope}
The general theorem of~\cite{KSS02} allows arbitrary outer shapes and
rectangle sequences. We prove the identity above without assuming that
theorem, the general charge/coefficient comparison theorem, or the
general KSS grading theorem.
Appendix~\ref{sec:full-bijection} proves the ungraded correspondence for
arbitrary rectangle sequences; Appendix~\ref{app:kss-special-grading}
then proves the grading for the displayed special shapes. The latter
argument uses $r\ge n$, which we may impose because $r$ is an auxiliary
parameter. Thus it covers every $\lambda,\mu\vdash n$ needed in this
paper, while making no claim to reprove the unrestricted graded KSS
theorem.
\end{remark}

\section{Centered Gaussian products and marked forests}\label{sec:forests}\label{sec:configurations}

\subsection{The centered configuration identity}
We now define a configuration model independent of the auxiliary rectangle width $r$.

\begin{definition}[The centered configuration set $\C(\lambda,\mu)$]\label{def:centered-configuration}
Let $\lambda,\mu\vdash n>0$, $a=\ell(\lambda)$, and $b=\ell(\mu)$. Let $n_0=0$, and let $n_i$ be the successive partial sums of
\begin{equation}\label{eq:centered-size-list}
 \mu_b,\mu_{b-1},\ldots,\mu_1,-\lambda_1,-\lambda_2,\ldots,-\lambda_a.
\end{equation}
Thus $n_b=n$, $n_{a+b}=0$, and $n_i>0$ for $0<i<a+b$. A \emph{configuration} is a tuple $\boldsymbol\nu=(\nu^{1},\ldots,\nu^{a+b-1})$ with $\nu^{i}\vdash n_i$, together with $\nu^{0}=\nu^{a+b}=\varnothing$. Define
\begin{align}
 u_{ij}&=m_j(\nu^{i}),\notag\\
 p_{ij}&=Q_j(\nu^{i-1})-2Q_j(\nu^{i})+Q_j(\nu^{i+1})
                   +3j\one_{i=b}.\label{eq:centered-vacancies}
\end{align}
The configuration is \emph{admissible} if $p_{ij}\ge0$ whenever $u_{ij}>0$. Denote its finite set by $\C(\lambda,\mu)$. For such a configuration set
\begin{equation}\label{eq:configuration-area}
 A(\boldsymbol\nu):=\sum_{i,j}u_{ij}p_{ij},\qquad
 e(\boldsymbol\nu):=\frac{n-A(\boldsymbol\nu)}2.
\end{equation}
Products and sums over occupied pairs $(i,j)$ will always be in increasing lexicographic order when an order is needed.
\end{definition}

\begin{lemma}[It suffices to check occupied lengths]\label{lem:occupied-vacancies}
Let $H(j)$ be a nonnegative, nondecreasing, discretely concave function on $\N$, with $H(0)=0$. For partitions $\alpha,\beta,\gamma$, set
\[
 P(j)=Q_j(\alpha)-2Q_j(\beta)+Q_j(\gamma)+H(j).
\]
If $P(j)\ge0$ at every part size of $\beta$, then $P(j)\ge0$ for every $j\ge0$.
\end{lemma}
\begin{proof}
Each $Q_j(\alpha)$ is nondecreasing and discretely concave in $j$. Between successive distinct part sizes of $\beta$, the function $Q_j(\beta)$ is affine. Thus $P$ is concave on each such interval, including the first interval starting at zero, and its minimum there is attained at an endpoint. Those endpoint values are nonnegative by hypothesis and $P(0)=0$. Beyond the largest part of $\beta$, its $Q$-function is constant, so $P$ is nondecreasing. If $\beta=\varnothing$, every term remaining in $P$ is nonnegative.
\end{proof}

\begin{theorem}[The centered Kirillov Gaussian identity]\label{thm:centered-kirillov}
For $\lambda,\mu\vdash n>0$, set $a:=\ell(\lambda)$ and $b:=\ell(\mu)$. Then
\begin{equation}\label{eq:centered-kirillov}
 F_{\lambda,\mu}(q)
 =\sum_{\boldsymbol\nu\in\C(\lambda,\mu)}
 q^{e(\boldsymbol\nu)}
 \prod_{i=1}^{a+b-1}
 \prod_{\substack{1\le j\le n\\m_j(\nu^i)>0}}
       \qbinom{m_j(\nu^i)+p_{ij}}{m_j(\nu^i)}.
\end{equation}
For every admissible configuration, $e(\boldsymbol\nu)$ is a nonnegative integer, $0\le A(\boldsymbol\nu)\le n$, and
\begin{equation}\label{eq:centered-area-identity}
 2e(\boldsymbol\nu)+A(\boldsymbol\nu)=n.
\end{equation}
Consequently, every summand has nonnegative coefficients and symmetry center $n/2$.
\end{theorem}

\begin{proof}
Take $r=n$ in Corollary~\ref{cor:transpose-bridge} and put
\[
 D=(n^b),\qquad
 \Lambda=(3n-\mu_b,\ldots,3n-\mu_1,\lambda).
\]
The width hypothesis holds, so $K_{\Lambda';(D')^3}(q)=q^nF_{\lambda,\mu}(q)$. Apply Theorem~\ref{thm:kss-input} with $r=n$. For $i\le b$, its size condition is
\[
 3ni-\sum_{t=1}^i(3n-\mu_{b+1-t})
 =\mu_b+\cdots+\mu_{b+1-i}=n_i.
\]
For $i=b+t$ it is $n-\lambda_1-\cdots-\lambda_t=n_i$, and it is zero for $i\ge a+b$. These are exactly the sizes in Definition~\ref{def:centered-configuration}.

Every configuration part is at most $n$. At any occupied length $j$, the source $3\min(j,n)$ therefore equals $3j$. Lemma~\ref{lem:occupied-vacancies}, applied with $H(j)=3\min(j,n)\one_{i=b}$, shows that our occupied-length conditions are equivalent to all the vacancy conditions in~\eqref{eq:kss-input}. Conditions at sites $i\ge a+b$ are automatic. We have proved
\begin{equation}\label{eq:kirillov-before-center}
 F_{\lambda,\mu}(q)
 =\sum_{\boldsymbol\nu\in\C(\lambda,\mu)}
 q^{\cc(\boldsymbol\nu)-n}
 \prod_{i,j:u_{ij}>0}\qbinom{u_{ij}+p_{ij}}{u_{ij}}.
\end{equation}

It remains to compute the shift. Write $h_{ij}=(\nu^{i})'_j$. For any partitions $\alpha,\beta$,
\begin{equation}\label{eq:Q-dot-product}
 \sum_{j\ge1}m_j(\alpha)Q_j(\beta)
 =\sum_{t\ge1}\alpha'_t\beta'_t,
\end{equation}
because a row of length $j$ contributes to exactly the first $j$ columns. Multiplying~\eqref{eq:centered-vacancies} by $u_{ij}$, summing, and using $|\nu^{b}|=n$ gives
\begin{align}
 A(\boldsymbol\nu)
 &=3n+\sum_{i,j}h_{ij}(h_{i-1,j}-2h_{ij}+h_{i+1,j})\notag\\
 &=3n-2\cc(\boldsymbol\nu).\label{eq:area-cocharge}
\end{align}
The zero boundary partitions justify the reindexing. Thus
$\cc(\boldsymbol\nu)-n=(n-A(\boldsymbol\nu))/2=e(\boldsymbol\nu)$.

To verify nonnegativity without appealing to the identity being proved, orient the edges of the path $0,1,\ldots,a+b$ away from its central vertex $b$. For every oriented edge $v\to w$ and column $j$, put
$d_{v w,j}=h_{v j}-h_{w j}$. These are integers; they need not be nonnegative. Telescoping on the two arms and then summing over columns gives
\[
 \sum_{v\to w,j}d_{v w,j}=2n,\qquad
 \sum_{v\to w,j}d_{v w,j}^{\,2}=2\cc(\boldsymbol\nu).
\]
It follows that
\begin{equation}\label{eq:nonnegative-shift}
 e(\boldsymbol\nu)=\sum_{v\to w,j}\binom{d_{v w,j}}2\ge0,
\end{equation}
since $d(d-1)/2$ is a nonnegative integer for every integer $d$. Finally $A\ge0$ by admissibility, and~\eqref{eq:area-cocharge} gives $A\le n$. Lemma~\ref{lem:gaussian-box} and~\eqref{eq:centered-area-identity} prove the assertions about coefficients and symmetry centers.
\end{proof}

\begin{remark}[Proof dependency]\label{rem:kirillov-dependency}
Theorem~\ref{thm:centered-kirillov} proves the Kirillov-type identity used here, including its finite configuration set, source terms, grading and admissibility conventions. The fermionic step in~\eqref{eq:kirillov-before-center} is the specialization proved in Appendices~\ref{app:kss} and~\ref{app:kss-special-grading}. Its proof combines the coefficient calculation of Section~\ref{sec:rectangular-identity}, the ungraded rectangular bijection, and the direct grading calculation. It does not require the unrestricted graded KSS theorem.
\end{remark}

\subsection{The Pak--Panova--Swanson trees}
We apply the marked-tree framework of Pak--Panova--Swanson
\cite{PPS26}, using the centered configurations above. Their
Definition~3.2 assigns to a KOH vertex a label $(\eta,x,y)$, where
$x\ge0$, $y\ge1$ and $\eta\vdash y$. A vertex with $y=1$ is a leaf
of width $x$; otherwise
its children, in increasing order of $j$, have pairs
\begin{equation}\label{eq:pps-child-pair}
 \bigl((x+2)j-2Q_j(\eta),\,m_j(\eta)\bigr),
 \qquad m_j(\eta)>0.
\end{equation}
All child widths must be nonnegative. Their Definition~3.8 constructs
a GOS tree by attaching these KOH trees to the Gaussian factors of
a principal-specialization configuration. We use the same construction
with the configurations in Definition~\ref{def:centered-configuration}.

We make two conventions explicit. Before expanding any Gaussian we
interchange its sides, if necessary, so that $x\ge y$; and we omit
width-zero factors, which equal one. The resulting recursion is a
normalized version of the PPS recursion, whose expansion
is proved directly from the same KOH identity. These conventions will
be useful for the certificate and space bounds. The leaf markings,
in contrast, are those of \cite[Definitions~4.4 and~5.1]{PPS26},
as the change of coordinates below shows.

For a partition $\theta$, put
$\nstat(\theta)=\sum_i(i-1)\theta_i
=\sum_j\binom{\theta'_j}{2}$.

\begin{theorem}[Normalized KOH identity]
\label{thm:koh-algebraic}
Let $x\geq y\geq1$.  For $\eta\vdash y$, set
\[
 p_j(\eta)=(x+2)j-2Q_j(\eta),\qquad u_j=m_j(\eta).
\]
Then
\begin{equation}
 \Gaus{x+y}{y}
 =\sum_{\substack{\eta\vdash y\\p_j(\eta)\geq0\text{ whenever }u_j>0}}
 q^{2\nstat(\eta)}
 \prod_{j:u_j>0}\Gaus{p_j(\eta)+u_j}{u_j}.
 \label{eq:koh-normalized}
\end{equation}
Every summand is a polynomial with nonnegative coefficients and symmetry
center $xy/2$.
\end{theorem}
\begin{proof}
This is the KOH identity of O'Hara and Zeilberger, in the multiplicity form used by Macdonald; see \cite{OH90,Zei89,Mac89} and \cite[Theorem~3.1]{PPS26}. A direct algebraic proof, including its zero conventions and centering, is given in Appendix~\ref{sec:koh-algebraic}.
\end{proof}
\begin{definition}[Normalized KOH trees]
\label{def:normalized-koh-tree}
For $a,b\geq0$, let $\mathcal T(a,b)$ be defined as follows.  When
$ab=0$, it consists of one empty tree.  Otherwise normalize the root
pair to $(x,y)=(\max(a,b),\min(a,b))$.
A vertex with $y=1$ is a \emph{factor leaf}, carrying the integer $x$.
At a vertex with $y\geq2$, choose a partition $\eta\vdash y$ satisfying
the inequalities in~\eqref{eq:koh-normalized}.  This is an
\emph{expansion vertex}, of shift $2\nstat(\eta)$.
For every $j$ with $u_j=m_j(\eta)>0$ and $p_j(\eta)>0$, create a child
with pair $(p_j(\eta),u_j)$, normalize that pair, and continue recursively.
Children retain the order of their indices $j$.  Factors of width zero
are omitted; in particular, an expansion vertex may have no children.
Put
\[
 S(T)=\sum_{v\text{ expansion vertex}}2\nstat(\eta(v)),
\]
and let $(d_1(T),\ldots,d_{L(T)}(T))$ be the factor-leaf integers
in left-to-right order.
For the empty tree, $S=0$ and $L=0$; an empty product is $1$.
The partition label $\eta$ at a nonterminal vertex and the pairs in
\eqref{eq:pps-child-pair} are the data of a PPS KOH vertex; the two
conventions just stated specify the normalization used here.
\end{definition}

\begin{proposition}[Finite centered tree expansion]
\label{prop:normalized-koh-expansion}
Every tree in Definition~\ref{def:normalized-koh-tree} is finite, and
there are only finitely many such trees for fixed $a,b$.  Moreover,
\begin{equation}
 \Gaus{a+b}{b}
 =\sum_{T\in\mathcal T(a,b)}q^{S(T)}
       \prod_{i=1}^{L(T)}(1+q+\cdots+q^{d_i(T)}),
 \qquad
 2S(T)+\sum_{i=1}^{L(T)}d_i(T)=ab.
 \label{eq:normalized-koh-tree-expansion}
\end{equation}
\end{proposition}

This is the normalized form of \cite[Proposition~3.4]{PPS26}.

\subsection{Forests and PPS markings}
The centered identity supplies a sum of Gaussian products with one
symmetry center. The remaining steps are exactly the two operations in
\cite[Proposition~3.9 and Lemma~4.2]{PPS26}: expand each Gaussian into
KOH trees and mark the leaves of the product. We first record the
homogeneous form of the Gaussian factors.

\begin{lemma}[Homogeneous Gaussian polynomials]\label{lem:homogeneous-gaussian}
For $u,p\ge0$,
\begin{equation}\label{eq:homogeneous-gaussian}
 h_u[h_p](x,y)=\sum_{J\subseteq(p^u)}x^{up-|J|}y^{|J|}.
\end{equation}
Consequently,
\begin{equation}\label{eq:gaussian-plethysm-product}
 (s_\lambda*s_\mu)(x,y)
 =\sum_{\boldsymbol\nu\in\C(\lambda,\mu)}
 (xy)^{e(\boldsymbol\nu)}\prod_{i,j:u_{ij}>0}h_{u_{ij}}[h_{p_{ij}}](x,y).
\end{equation}
All homogeneous identities in this subsection are identities in two variables.
\end{lemma}
The first identity is the elementary principal specialization of a
complete symmetric function, also used in \cite[Section~3.2]{PPS26}.
The rest follows by the identification $q=x/y$. 

\begin{definition}[Configuration forests and their markings]\label{def:global-forest}
Fix $\lambda,\mu\vdash n>0$. A \emph{configuration forest} $F$ consists of the following data:
\begin{enumerate}
\item an admissible configuration $\boldsymbol\nu\in\C(\lambda,\mu)$;
\item for each occupied pair $(i,j)$ with $p_{ij}>0$, a tree
      $T_{ij}\in\mathcal T(u_{ij},p_{ij})$ from Definition~\ref{def:normalized-koh-tree}.
\end{enumerate}
Write $\F(\lambda,\mu)$ for the set of these forests.
The roots are ordered lexicographically by $(i,j)$; within each tree the children have their defining order. Factors with $p_{ij}=0$ have value one and contribute no tree. List all factor-leaf widths of the resulting ordered forest as $d_1,\ldots,d_t$, and put
\begin{equation}\label{eq:forest-shift}
 r_F=e(\boldsymbol\nu)+\sum_{i,j:u_{ij}p_{ij}>0}S(T_{ij}).
\end{equation}
For $t>0$, an \emph{admissible $k$-marking} is the PPS leaf marking:
integers $c_1,\ldots,c_t$ satisfying
\begin{equation}\label{eq:forest-cumulative-marking}
 \begin{gathered}
 0=c_1\le c_2\le\cdots\le c_t=k-r_F,\\
 c_{i+1}-c_i\le
 \min\{d_1+\cdots+d_i-2c_i,\ d_{i+1}\}
 \qquad(1\le i<t).
 \end{gathered}
\end{equation}
This is \cite[Definition~4.4]{PPS26} with the total degree $n$ and
shift $r_F$ in place of the degree and shift of a single tree; the
same marking is used for GOS trees in their Definition~5.1.
Equivalently, set $c_0=0$, $z_i=c_i-c_{i-1}$, and
$H_i=d_1+\cdots+d_i-2c_i$. The marking conditions become
\begin{equation}\label{eq:forest-marking}
 H_0=0,\qquad
 0\le z_i\le\min(d_i,H_{i-1}),\qquad
 H_i=H_{i-1}+d_i-2z_i,\qquad
 H_t=n-2k.
\end{equation}
The equivalence uses the area identity~\eqref{eq:forest-area}, proved
below. In particular the $z_i$ are the successive increments of the
PPS marks, rather than a new marking rule. The empty leaf list has one
marking when $n=2k$, and no marking otherwise. For $n=0$, we separately
define one empty forest with its empty marking, for $k=0$.
\end{definition}

\begin{lemma}[{\cite[Leaf-marking Lemma~4.2]{PPS26}}]\label{lem:pps-markings}
Let $d_1,\ldots,d_t$ be nonnegative integers, and put
$D=d_1+\cdots+d_t$. For $0\le s\le D/2$,
\begin{equation}\label{eq:pps-marking-coefficient}
 [q^s](1-q)\prod_{i=1}^t(1+q+\cdots+q^{d_i})
 =\#\left\{(c_1,\ldots,c_t):
 \begin{array}{l}
 0=c_1\le\cdots\le c_t=s,\\
 0\le c_{i+1}-c_i\le
 \min\{d_1+\cdots+d_i-2c_i,d_{i+1}\}
 \end{array}\right\}.
\end{equation}
For $t=0$ the product and the number at $s=0$ are both one.
\end{lemma}

\begin{theorem}[The homogeneous forest identity]\label{thm:forest-identity}
There are finitely many configuration forests for fixed $\lambda,\mu$, and
\begin{equation}\label{eq:forest-identity}
 (s_\lambda*s_\mu)(x,y)
 =\sum_F(xy)^{r_F}\prod_{i=1}^{t(F)}h_{d_i(F)}(x,y).
\end{equation}
Every forest satisfies
\begin{equation}\label{eq:forest-area}
 2r_F+\sum_i d_i(F)=n.
\end{equation}
\end{theorem}
\begin{proof}
Apply Proposition~\ref{prop:normalized-koh-expansion} to every positive-area Gaussian factor of Theorem~\ref{thm:centered-kirillov}. Choosing one tree for each factor gives precisely a forest in Definition~\ref{def:global-forest}. The resulting polynomial identity is
\[
 F_{\lambda,\mu}(q)=\sum_F q^{r_F}\prod_i(1+q+\cdots+q^{d_i}).
\]
The configuration set is finite, and each Gaussian has finitely many trees, so the sum is finite. Adding the area identities for the trees to $2e+A=n$ gives~\eqref{eq:forest-area}. Homogenization now proves~\eqref{eq:forest-identity}.
\end{proof}

\begin{theorem}[The marked forest formula]\label{thm:pps-forest-count}
Let $\lambda,\mu\vdash n$ and $0\le k\le\lfloor n/2\rfloor$.
Then
\begin{equation}\label{eq:pps-forest-count}
 g(\lambda,\mu,(n-k,k))
 =\#\{(F,\mathbf c):F\in\F(\lambda,\mu),\ 
              \mathbf c\text{ satisfies }\eqref{eq:forest-cumulative-marking}\},
\end{equation}
with the stated convention for empty forests. Equivalently, it counts
the forests with increment labels in~\eqref{eq:forest-marking}.
\end{theorem}

\begin{proof}[Proof of Theorems~\ref{thm:main-intro} and~\ref{thm:pps-forest-count}]
Specialize Theorem~\ref{thm:forest-identity} at $(x,y)=(1,q)$ and
apply $[q^k](1-q)$. By Lemma~\ref{lem:F} the result on the left is
$g(\lambda,\mu,(n-k,k))$. A forest contributes
\[
 [q^{k-r_F}](1-q)\prod_i(1+q+\cdots+q^{d_i}).
\]
Its contribution is zero if $k<r_F$.
Otherwise $0\le k-r_F\le(n-2r_F)/2=\frac12\sum_i d_i$,
so Lemma~\ref{lem:pps-markings} shows that this coefficient
counts the markings satisfying~\eqref{eq:forest-cumulative-marking}.
The change of coordinates in
Definition~\ref{def:global-forest} gives the labels used in the
introduction. All sums are finite and each choice occurs once.
\end{proof}

{%
This can be reinterpreted on the model of crossingless matchings as follows.
Place an ordered set of points on a horizontal line.
A crossingless matching joins some pairs by cups drawn below
the line and extends each remaining point downward as a ray.
Each point belongs to exactly one cup or ray, and the curves
are pairwise disjoint. In particular, no ray lies between
the endpoints of a cup.

\begin{corollary}[Leaf markings, tableaux and crossingless matchings]
\label{cor:forest-tableaux}
Let the Kostka number $K_{\rho,\mathbf d}$ count semistandard tableaux of shape $\rho$
and content $\mathbf d$. Then
\[
 g(\lambda,\mu,(n-k,k))
 =\sum_{\substack{F\in\F(\lambda,\mu)\\ r_F\le k}}
 K_{(n-k-r_F,k-r_F),\,\mathbf d(F)}.
\]
For each forest $F$ with $r_F\le k$, its admissible $k$-markings
are in bijection with crossingless matchings on consecutive blocks
of $d_1,\ldots,d_t$ points with $k-r_F$ cups and $n-2k$ rays,
where each cup joins distinct blocks and no ray lies under a cup.
\end{corollary}
\begin{proof}
At leaf $i$ add $d_i$ boxes filled with $i$, placing $z_i$ in the
second row. The two rows previously differed in length by $H_{i-1}$,
so the new boxes form a horizontal strip when
$0\le z_i\le\min(d_i,H_{i-1})$. The second row has final length
$k-r_F$, and the number of its entries equal to $i$ recovers $z_i$.
The empty tableau is counted once.

Place $d_i$ consecutive points at leaf $i$. Use the first $z_i$
points to close open strands, most recently opened first, and the
remaining $d_i-z_i$ points to start new strands. Thus $c_i$ counts
completed cups and $H_i$ counts open strands after leaf $i$.
Draw the $n-2k$ remaining strands as rays. Conversely, crossinglessness
forces the order of closing. Opening a strand before a closing in the
same block would force a cup within that block or a ray under a cup. Hence the number of
right endpoints in each block recovers the marking.
\end{proof}%
}\par

\begin{remark}[KOH and GOS]\label{rem:pps-relation}
Theorem~\ref{thm:pps-forest-count} applies the PPS marked-tree
framework with the side-normalization convention stated above.
The extra data for general $\lambda,\mu$ are the KSS configurations
and their shifts. They replace the principal-specialization
configurations at the roots of the GOS trees in
\cite[Definition~3.8]{PPS26}. A forest may equivalently be drawn as
one rooted tree by adjoining a root labeled by $\boldsymbol\nu$ and
labeling its outgoing edges by the occupied pairs $(i,j)$.

The GOS identity is due to Goodman--O'Hara--Stanton \cite{GOS92};
its explicit form in the present notation is
\cite[Theorem~3.6]{PPS26}. The recursion for an individual Gaussian
is KOH, \cite[Theorem~3.1]{PPS26}. These two identities have different roles. For a row shape, GOS gives a single Gaussian, as observed in
\cite[Remark~3.7]{PPS26}, whereas KOH decomposes that Gaussian.
Equation~\eqref{eq:gaussian-plethysm-product} makes the relation to
two-row-output plethysm precise. The certificate and counting-space
bounds in the following sections concern the new configuration sum;
they do not follow from the rectangular-square results of
\cite{PPS26} alone.
\end{remark}

\begin{proposition}[The rectangular square specialization]\label{prop:rectangle-square}
Let $R=(p^u)$, with $p,u>0$, and $n=pu$. Then
\begin{equation}\label{eq:rectangle-square}
 F_{R,R}(q)=\qbinom{p+u}{u},\qquad
 (s_R*s_R)(x,y)=h_u[h_p](x,y).
\end{equation}
In particular the forest rule specializes to the Gaussian tree interpretation of the rectangular coefficients.
\end{proposition}
The first identity is the rectangular specialization in
\cite[proof of Lemma~3.1]{PP14}; see also
\cite[Lemma~1.3]{PPS26}. Appendix~\ref{app:pps-framework}
identifies the unique configuration.

\begin{example}[The square $(2,2)$]\label{ex:rectangle-22}
For root sides $(2,2)$, the KOH labels are $(2)$ and $(1,1)$. The first gives a factor leaf of width $4$ and shift zero. The second gives shift $2$ and no positive-area child. Thus
\[
 \qbinom42=(1+q+q^2+q^3+q^4)+q^2,
\]
and
\[
 (s_{22}*s_{22})(x,y)=h_4(x,y)+(xy)^2=s_4(x,y)+s_{22}(x,y).
\]
The missing $s_{31}$ term illustrates why the endpoint condition in the positive rule matters. It also illustrates the need to allow expansion vertices with no factor leaves.
\end{example}

\begin{example}[A nonrectangular square]\label{ex:321}
Let $\lambda=\mu=(3,2,1)$. The configuration heights are $1,2,3,2,1$, and the sizes are $1,3,6,3,1$. Thus $\nu^{1}=\nu^{5}=(1)$ and $\nu^{2}=\nu^{4}=(2,1)$. The possible central partitions of size $6$ and length $3$ are $(4,1,1)$, $(3,2,1)$ and $(2,2,2)$. The first has central vacancy $p_{3,1}=2\cdot2-2\cdot3+3=1$, but fails at the adjacent site, where $p_{2,2}=1-2\cdot3+4=-1$. The other two are admissible.

For center $(3,2,1)$ the positive factors have heights $1,1,1$, widths $1,2,3$, and shift zero. For center $(2,2,2)$ there are two factors of height and width one, and shift two. Hence, writing $[d+1]_q=1+q+\cdots+q^d$,
\[
 F_{321,321}(q)=[2]_q[3]_q[4]_q+q^2[2]_q^2
              =1+3q+6q^2+8q^3+6q^4+3q^5+q^6.
\]
The homogeneous formula and Pieri give
\[
 (s_{321}*s_{321})(x,y)
 =h_1h_2h_3+(xy)^2h_1^2
 =s_6+2s_{51}+3s_{42}+2s_{33},
\]
where every polynomial in the last line is evaluated at $(x,y)$. Thus the four two-row Kronecker coefficients are $1,2,3,2$.
\end{example}

\begin{example}[A forest for $(5,5,3,2)$ and $(4,4,4,3)$]
\label{ex:5532-4443}
Let $\lambda=(5,5,3,2)$ and $\mu=(4,4,4,3)$, so $n=15$.
Consider the admissible configuration
\[
 \boldsymbol\nu=
 \bigl((3),(4,3),(4,4,3),(4,4,4,3),(4,4,2),(3,2),(2)\bigr).
\]
The required sizes are $3,7,11,15,10,5,2$. The only positive
vacancies at occupied pairs are
\[
 (u_{4,3},p_{4,3})=(1,2),\qquad
 (u_{4,4},p_{4,4})=(3,3).
\]
Thus $A=11$, $e=2$, and this configuration contributes
$q^2\qbinom31\qbinom63$.

\par {
The first factor is a leaf of width $2$. At the root of the second
factor, with normalized sides $(3,3)$, choose $\eta=(2,1)$.
Its shift is $2\nstat(\eta)=2$, and its children indexed by $j=1,2$
have pairs $(1,1)$ and $(4,1)$, respectively. Thus $r_F=2+2=4$ and
$\mathbf d=(2,1,4)$. Take $(c_1,c_2,c_3)=(0,0,3)$.
\begin{center}
\begin{tikzpicture}[
  x=1cm,y=1cm,
  every node/.style={font=\small},
  vertex/.style={draw,rounded corners=2pt,align=center,inner sep=4pt},
  leaf/.style={align=center,inner sep=2pt},
  attachment/.style={densely dotted,line width=.65pt},
  branch/.style={line width=.5pt},
  edge label/.style={font=\footnotesize,inner sep=2pt},
  guide/.style={black!45,densely dotted,line width=.55pt},
  cup/.style={line width=.6pt}
]
  \node[vertex,fill=black!5] (config) at (1.55,0)
    {$\boldsymbol\nu,\quad e=2$};
  \node[vertex] (koh) at (2.845,-1.05)
    {$(x,y)=(3,3),\quad \eta=(2,1)$\\[-1pt]$2\nstat(\eta)=2$};
  \node[leaf] (d1) at (.23,-2.48) {$d_1=2$\\[-1pt]$z_1=0$};
  \node[leaf] (d2) at (1.82,-2.48) {$d_2=1$\\[-1pt]$z_2=0$};
  \node[leaf] (d3) at (3.87,-2.48) {$d_3=4$\\[-1pt]$z_3=3$};

  \draw[attachment] (config.south west) --
    node[edge label,left] {$(4,3)$} (d1.north);
  \draw[attachment] (config.south east) --
    node[edge label,above right] {$(4,4)$} (koh.north);
  \draw[branch] (koh.south) --
    node[edge label,pos=.56,left=11pt] {$j=1$} (d2.north);
  \draw[branch] (koh.south) --
    node[edge label,pos=.56,right=11pt] {$j=2$} (d3.north);

  \begin{scope}[shift={(0,-3.52)}]
    \foreach \i/\x in {1/0,2/.46,3/1.82,4/3.18,5/3.64,6/4.10,7/4.56}
      \coordinate (p\i) at (\x,0);
    \foreach \i/\j in {1/1,1/2,2/3,3/4,3/5,3/6,3/7}
      \draw[guide] (d\i.south) -- (p\j);
    \draw[cup] (p1) .. controls +(0,-1.16) and +(0,-1.16) .. (p6);
    \draw[cup] (p2) .. controls +(0,-.86) and +(0,-.86) .. (p5);
    \draw[cup] (p3) .. controls +(0,-.56) and +(0,-.56) .. (p4);
    \draw[cup] (p7) -- +(0,-.90);
    \foreach \i in {1,...,7} \fill (p\i) circle[radius=1.45pt];
    \node[right=2pt] at (4.56,-.54) {$H_3=1$};
  \end{scope}

  \node at (6.35,-2.48) {$\longleftrightarrow$};
  \begin{scope}[shift={(7.34,-2.48)},x=.54cm,y=.54cm]
    \draw[line width=.45pt] (0,1) -- (4,1) -- (4,0) -- (3,0)
      -- (3,-1) -- (0,-1) -- cycle (0,0) -- (3,0);
    \foreach \i in {1,2} \draw[line width=.45pt] (\i,1) -- (\i,-1);
    \draw[line width=.45pt] (3,1) -- (3,0);
    \foreach \i/\v in {0/1,1/1,2/2,3/3}
      \node at (\i+.5,.5) {$\v$};
    \foreach \i in {0,1,2} \node at (\i+.5,-.5) {$3$};
  \end{scope}
\end{tikzpicture}
\end{center}
The dotted edges of the tree attach an auxiliary configuration root to the two
trees and carry their occupied-pair labels. Solid edges carry the KOH child
indices. The light dotted lines send each leaf to its block of points.
The third leaf closes all three incoming strands and opens one,
so $(H_0,H_1,H_2,H_3)=(0,2,3,1)$. The three closings give the three
$3$'s in the second row of the tableau. The vertical ray at the last point
corresponds to the $3$ in the first row. Since $n-2k=1$,
we obtain $k=7=\lfloor n/2\rfloor$.

This forest contributes $q^4[3]_q[2]_q[5]_q$, with
$[d+1]_q=1+q+\cdots+q^d$. Its marking selects
$(xy)^4(xy)^3h_1(x,y)=s_{(8,7)}(x,y)$ and contributes one
to the Kronecker coefficient.
  }\par
\end{example}

\begin{example}[A seven-leaf forest at the largest possible $k$]
\label{ex:775543-866632}
Let
\[
 \lambda=(7,7,5,5,4,3),\qquad
 \mu=(8,6,6,6,3,2),
\]
so that $n=31$ and $a=b=6$. We construct a marked forest for
$\nu=(16,15)$, and thus for the largest possible value
$k=\lfloor31/2\rfloor=15$.
The required configuration sizes are
\[
 (n_1,\ldots,n_{11})=(2,5,11,17,23,31,24,17,12,7,3).
\]
Choose the configuration
\[
\begin{aligned}
 \boldsymbol\nu=\bigl(
 &(2),(3,2),(6,3,2),(6,6,3,2),(6,6,5,4,2),\\
 &(6,6,6,5,5,3),(6,6,5,4,3),(5,5,4,3),\\
 &(5,4,3),(4,3),(3)\bigr),
\end{aligned}
\]
with $\nu^0=\nu^{12}=\varnothing$.
Its positive vacancies at occupied pairs are exactly
\[
\begin{array}{c|rrrrrr}
 (i,j)&(5,5)&(5,6)&(6,3)&(6,5)&(6,6)&(7,5)\\ \hline
 u_{ij}&1&2&1&2&3&1\\
 p_{ij}&1&2&2&2&3&1
\end{array}
\]
and all other occupied vacancies are zero. For example,
$p_{5,6}=17-2\cdot23+31=2$ and
$p_{6,6}=23-2\cdot31+24+3\cdot6=3$.
In particular the configuration is admissible, with
\[
 A=1+4+2+4+9+1=21,\qquad e=\frac{31-21}{2}=5.
\]
Its contribution to $F_{\lambda,\mu}(q)$ is
\[
 q^5\qbinom{2}{1}^{\!2}\qbinom{3}{1}
     \qbinom{4}{2}^{\!2}\qbinom{6}{3}.
\]

The roots are ordered by their pairs $(i,j)$ in the table.
At each of the two roots with normalized pair $(2,2)$, choose
$\eta=(2)$. Its shift is $2\nstat(\eta)=0$, and its sole child,
indexed by $j=2$, has pair $(4,1)$ and is a leaf of width $4$.
At the root with normalized pair $(3,3)$, choose $\eta=(2,1)$.
Its shift is $2\nstat(\eta)=2$, and its children, indexed by
$j=1,2$, have pairs $(1,1)$ and $(4,1)$, respectively.
The other three roots are already factor leaves.
Thus the resulting forest has six roots, three expansion vertices,
and seven leaves, with
\[
 r_F=5+0+0+2=7,\qquad
 (d_1,\ldots,d_7)=(1,4,2,4,1,4,1).
\]
Writing $[d+1]_q=1+q+\cdots+q^d$, its polynomial is
\[
 q^7[2]_q^3[3]_q[5]_q^3,
 \qquad 2r_F+\sum_{i=1}^7d_i=14+17=31.
\]

\begin{center}
\begin{tikzpicture}[
  x=1cm,y=1cm,
  every node/.style={font=\small},
  configlabel/.style={draw,rounded corners=2pt,inner sep=5pt},
  expansion/.style={draw,rounded corners=2pt,align=center,
                    inner sep=4pt},
  sitelabel/.style={fill=white,inner sep=2pt},
  leaflabel/.style={inner sep=2pt},
  circledmark/.style={circle,draw,inner sep=2pt,minimum size=5mm}
]
 \node[configlabel] (config) at (0,2.3)
    {$\boldsymbol\nu,\qquad e=5$};
 \node[expansion] (root2) at (-4.25,0)
    {$(x,y)=(2,2)$\\[-1pt]$\eta=(2)$\\[-1pt]$2\nstat(\eta)=0$};
 \node[expansion] (root4) at (0,0)
    {$(x,y)=(2,2)$\\[-1pt]$\eta=(2)$\\[-1pt]$2\nstat(\eta)=0$};
 \node[expansion] (root5) at (3.2,0)
    {$(x,y)=(3,3)$\\[-1pt]$\eta=(2,1)$\\[-1pt]$2\nstat(\eta)=2$};
 \node[leaflabel] (leaf1) at (-6.4,-2.1) {$d_1=1$};
 \node[leaflabel] (leaf2) at (-4.25,-2.1) {$d_2=4$};
 \node[leaflabel] (leaf3) at (-2.1,-2.1) {$d_3=2$};
 \node[leaflabel] (leaf4) at (0,-2.1) {$d_4=4$};
 \node[leaflabel] (leaf5) at (2.1,-2.1) {$d_5=1$};
 \node[leaflabel] (leaf6) at (4.3,-2.1) {$d_6=4$};
 \node[leaflabel] (leaf7) at (6.4,-2.1) {$d_7=1$};
 \draw[densely dotted] (config.south) -- (-6.4,1.1) -- (leaf1.north);
 \draw[densely dotted] (config.south) -- (-4.25,1.1) -- (root2.north);
 \draw[densely dotted] (config.south) -- (-2.1,1.1) -- (leaf3.north);
 \draw[densely dotted] (config.south) -- (0,1.1) -- (root4.north);
 \draw[densely dotted] (config.south) -- (3.2,1.1) -- (root5.north);
 \draw[densely dotted] (config.south) -- (6.4,1.1) -- (leaf7.north);
 \node[sitelabel] at (-6.4,1.1) {$(5,5)$};
 \node[sitelabel] at (-4.25,1.1) {$(5,6)$};
 \node[sitelabel] at (-2.1,1.1) {$(6,3)$};
 \node[sitelabel] at (0,1.1) {$(6,5)$};
 \node[sitelabel] at (3.2,1.1) {$(6,6)$};
 \node[sitelabel] at (6.4,1.1) {$(7,5)$};
 \draw (root2.south) -- node[midway,left] {$j=2$} (leaf2.north);
 \draw (root4.south) -- node[midway,left] {$j=2$} (leaf4.north);
 \draw (root5.south) -- node[midway,left] {$j=1$} (leaf5.north);
 \draw (root5.south) -- node[midway,right] {$j=2$} (leaf6.north);
 \node[circledmark] at (-6.4,-2.65) {$0$};
 \node[circledmark] at (-4.25,-2.65) {$1$};
 \node[circledmark] at (-2.1,-2.65) {$3$};
 \node[circledmark] at (0,-2.65) {$4$};
 \node[circledmark] at (2.1,-2.65) {$5$};
 \node[circledmark] at (4.3,-2.65) {$7$};
 \node[circledmark] at (6.4,-2.65) {$8$};
 \node[font=\footnotesize] at (0,-3.25)
  {$c_i$ (cumulative marks)};
\end{tikzpicture}
\end{center}
The dotted edges attach an auxiliary configuration root to the six
trees and carry their occupied-pair labels. Solid edges carry the
KOH child indices. The circled entries are the cumulative marks
\[
 (c_1,\ldots,c_7)=(0,1,3,4,5,7,8).
\]
For $c_0=0$ and $z_i=c_i-c_{i-1}$, the marking can be checked from
\[
\begin{array}{c|rrrrrrr}
 i&1&2&3&4&5&6&7\\ \hline
 d_i&1&4&2&4&1&4&1\\
 z_i&0&1&2&1&1&2&1\\
 H_i&1&3&1&3&2&2&1
\end{array}
\qquad H_0=0.
\]
Here $z_i=\min\{d_i,H_{i-1}\}$ at every step, and
$H_i=H_{i-1}+d_i-2z_i$. Since $c_7=8=15-r_F$ and
$H_7=1=31-2\cdot15$, this is an admissible $15$-marking.
It selects the Schur term
\[
 (xy)^7(xy)^8h_1(x,y)=(xy)^{15}(x+y)=s_{(16,15)}(x,y),
\]
and hence contributes one to
$g((7,7,5,5,4,3),(8,6,6,6,3,2),(16,15))$.
This proves positivity at the largest possible $k=15$.
For comparison, the underlying unmarked forest admits $45$ such
markings, since
\[
 [q^8](1-q)[2]_q^3[3]_q[5]_q^3=416-371=45.
\]
\end{example}

\section{Counting complexity}\label{sec:complexity}

 We consider unary and binary inputs. In both encodings each partition is given as a list of its parts, including repetitions. Each part and $k$ is written in the specified encoding. For unary input the encoding length is $\Theta(n)$. We first compute the configuration weights in time polynomial in $n$, then bound the sizes of the marked forests in each encoding. We give exact realizations of both contingency-table counts and arbitrary Littlewood--Richardson coefficients as single two-row Kronecker coefficients. The LR realization in Theorem~\ref{thm:lr-realization} has one rectangular input and quadratic size growth. Both realizations lead to $\sharpP$-completeness under polynomial-time Turing reductions using unary hardness. The counting complexity class $\sharpP$ can be defined as the class of problems
 counting fixed-length binary witnesses checked by one polynomial-time verifier; more specifically as the class of problems
 for which there exist 
 constants $q_1,q_2$, such that the answers on inputs of length $n$ are computable as a sum of $O(2^{n^{q_1}})$ many summands, each of which is a nonnegative integer computable in time $O(n^{q_2})$. 

\begin{proposition}[Nonnegative polynomial-time summands]\label{prop:weighted-formula}
For $\boldsymbol\nu\in\C(\lambda,\mu)$, define
\begin{equation}\label{eq:nonnegative-weight}
 w_{\boldsymbol\nu}(k)
 =[q^{\,k-e(\boldsymbol\nu)}](1-q)
       \prod_{i,j:u_{ij}>0}\qbinom{u_{ij}+p_{ij}}{u_{ij}},
\end{equation}
with negative coefficient indices interpreted as zero. If $0\le k\le n/2$, then
\begin{equation}\label{eq:weighted-positive}
 g(\lambda,\mu,(n-k,k))
 =\sum_{\boldsymbol\nu\in\C(\lambda,\mu)}w_{\boldsymbol\nu}(k),
 \qquad w_{\boldsymbol\nu}(k)\in\N.
\end{equation}
Each weight is computable in time polynomial in $n$, from its configuration, and is at most $4^n$.
\end{proposition}
\begin{proof}
Equation~\eqref{eq:weighted-positive} follows from Lemma~\ref{lem:F} and Theorem~\ref{thm:centered-kirillov}. For a fixed configuration, the proof of Theorem~\ref{thm:main-intro} counts exactly its contribution by forests and their markings. Hence its weight is nonnegative. Equivalently, the centered homogeneous summand in~\eqref{eq:gaussian-plethysm-product} is a sum of two-row Schur polynomials by KOH and Pieri, and~\eqref{eq:nonnegative-weight} extracts one of their multiplicities.

The Gaussian product has degree $A\le n$. For every positive-area factor, its two sides are at most $n$, and there are at most $n$ such factors. 
{For a factor of area $d=up>0$, the recurrence in the proof of
Lemma~\ref{lem:gaussian-box} has $up$ interior states, each with
at most $d+1$ coefficients. Computing the factor therefore takes
$O(d^2)$ arithmetic operations. Multiplying it into the partial
product by ordinary convolution takes $O(nd)$ further operations.
Since the factor areas sum to $A\le n$, the total is $O(n^2)$
arithmetic operations. The integers involved have $O(n)$ bits, since}
\[
 \prod_{i,j:u_{ij}p_{ij}>0}\binom{u_{ij}+p_{ij}}{u_{ij}}
 \le\prod_{i,j:u_{ij}p_{ij}>0}2^{u_{ij}+p_{ij}}
 \le4^{\sum_{i,j}u_{ij}p_{ij}}\le4^n.
\]
We used $u+p\le2up$ for positive integers $u,p$. This proves the time and size bounds.
\end{proof}

\begin{proposition}[A bound on the number of configuration parts]\label{prop:configuration-height}
Write $a=\ell(\lambda)\le b=\ell(\mu)$. If $\C(\lambda,\mu)$ is nonempty, then $b\le2a$. Every admissible configuration has
\begin{equation}\label{eq:configuration-height-sum}
 \sum_{i=1}^{a+b-1}\ell(\nu^{i})
 = B_{a,b}:=a^2-ab+b^2.
\end{equation}
In particular it can be recorded using $O(B_{a,b}\log(2+n))$ bits as an explicit list of parts.
\end{proposition}
\begin{proof}
Let $h_i=\ell(\nu^{i})$, with $h_0=h_{a+b}=0$. Every interior height is positive, since $n_i>0$. By Lemma~\ref{lem:occupied-vacancies} with source $3j\one_{i=b}$, the vacancy at $j=1$ is nonnegative whether or not $1$ is an occupied part. Thus
\[
 h_{i-1}-2h_i+h_{i+1}\ge0\quad(i\ne b),\qquad
 (h_b-h_{b-1})+(h_b-h_{b+1})\le3.
\]
Read each arm from the center toward its empty boundary. Its successive height drops are weakly decreasing positive integers, since weak decrease is the preceding convexity inequality and the last drop is the positive last interior height. The two initial drops therefore sum to at most three. At least one arm has all drops equal to one; the other has an initial run of twos followed by ones, or has only ones.

The arm of length $b$ must have only ones. If the arm of length $a<b$ had only ones, its central height would be $a$, whereas the other arm would require central height at least $b$. When $a=b$, an initial two on either arm similarly contradicts equality of the two central heights. Hence $h_b=b$, and the arm of length $a$ has $b-a$ drops equal to two and $2a-b$ equal to one. This also proves $b\le2a$.

The heights on the length-$b$ arm, including the center, sum to $\binom{b+1}{2}$. The interior heights on the other arm, excluding the center, sum to $\binom a2+\binom{b-a}{2}$. Adding and simplifying gives~\eqref{eq:configuration-height-sum}. Every part is at most $n$, and there are $B_{a,b}$ parts, proving the encoding bound.
\end{proof}

\begin{remark}
No nesting condition between successive partitions $\nu^{i}$ is imposed. The proof of~\eqref{eq:nonnegative-shift} remains valid when individual column differences are negative. For arbitrary input order one may interchange $\lambda$ and $\mu$ before constructing the configurations, since the internal product is commutative.
\end{remark}

\begin{lemma}[Size of an uncompressed forest]\label{lem:uncompressed-size}
Let $F$ be a configuration forest, and write
\[
 A=\sum_{i,j}m_j(\nu^i)p_{ij}.
\]
The total number of vertices in its uncompressed KOH trees is at most
$2A\le2n$.
\end{lemma}
\begin{proof}
Let $E_0$ be the number of expansion vertices whose partition label
$\theta$ satisfies $\nstat(\theta)=0$, let $E_+$ be the number of the other
expansion vertices, and let $L$ be the number of factor leaves.
Summing the local area identities over the forest gives
\[
 A=4\sum_{v\text{ expansion vertex}}\nstat(\theta(v))
      +\sum_{v\text{ factor leaf}}d(v).
\]
Every positive-area factor leaf has $d(v)\ge1$, and every expansion
counted by $E_+$ has $\nstat(\theta(v))\ge1$. Thus $A\ge4E_++L$.

At an expansion vertex with normalized sides $(x,y)$, $y\ge2$, the
condition $\nstat(\theta)=0$ means $\theta=(y)$. Its unique child has sides
$(xy,1)$ and is consequently a factor leaf. Distinct such vertices
have distinct children, so $E_0\le L$. The number of vertices is therefore
\[
 E_++E_0+L\le E_++2L\le2A\le2n.
\]
The last inequality is the centered configuration area bound. When
$A=0$, there are no positive-area roots and the assertion holds as well.
\end{proof}

\begin{proposition}[Unary certificates]\label{prop:unary-certificates}
When $\lambda,\mu\vdash n$ and $k$ are given in unary, marked
configuration forests have canonical encodings of length
$O(n^2\log(2+n))$. A deterministic verifier can recognize these encodings
in polynomial time and $O(\log(2+n))$ work space, provided that it has
two-way read-only access to the complete certificate. In particular,
computing $g(\lambda,\mu,(n-k,k))$ with unary input belongs to $\sharpP$,
and its positivity problem belongs to $\NP$.
\end{proposition}
\begin{proof}
There are $a+b-1\le2n-1$ configuration partitions, each of size at most
$n$. Record each $\nu^i$ as a weakly decreasing list of exactly $n$
nonnegative integers, padding with zeros. This is a unique description
of the configuration, using $O(n^2\log(2+n))$ bits. Lemma~\ref{lem:uncompressed-size}
gives at most $2n$ tree vertices. At each vertex, both normalized sides
and every part of its partition label are at most $n$. Record the label
as a list of $n$ nonnegative integers, again with zero padding, and use
the zero list at a factor leaf. A factor leaf also carries its mark;
nonleaf records carry the forced value zero in this field. These data
also occupy $O(n^2\log(2+n))$ bits.

For definiteness, number the vertices in breadth-first order, starting
with the roots in their fixed order. Each record contains its parent
number, with zero for a root, and its incoming edge label; roots carry
their defining pair $(i,j)$ instead. Children are ordered by their edge
labels. Parent numbers are nondecreasing along the list of records,
and each nonzero parent number is smaller than its child's number.
Root labels and, within each parent group, child labels are strictly
increasing in their defining order. These conventions give one
numbering for every ordered forest. Store the vertex count and require
every unused record, up to the bound $2n$, to be zero. Use fixed-width
binary fields throughout. Thus neither numbering nor padding introduces
additional witnesses.

All checks can be performed with a fixed number of counters and
repeated scans of the input and certificate. For a configuration,
check weak decrease and the prescribed sizes. For each occupied pair
$(i,j)$, compute $m_j(\nu^i)$ and the three quantities $Q_j(\nu^{i-1})$,
$Q_j(\nu^i)$ and $Q_j(\nu^{i+1})$ by scans. This computes its vacancy,
checks admissibility, and identifies the required Gaussian root.
Check that each required positive-area root occurs exactly once, and
that every root record is required. The sum $A$ and the shift
$e=(n-A)/2$ are also computed by scans; the bounds and parity can be
checked explicitly.

At a tree vertex with sides $(x,y)$, verify that its label is a partition
of $y$ if $y\ge2$, and that it is a factor leaf if $y=1$. For each
occupied part size $j$ of an expansion label $\theta$, compute
\[
 u_j=m_j(\theta),\qquad
 p_j=(x+2)j-2Q_j(\theta).
\]
Check $p_j\ge0$. If $p_j>0$, exactly one record must have this vertex
as parent and $j$ as edge label, and its sides must be the normalization
of $(p_j,u_j)$. If $p_j=0$, no such child is allowed. Check that there
are no other children. The parent-number conditions prevent cycles
and make every vertex belong to one of the required roots.

Finally traverse the ordered forest in depth-first order to read its
factor leaves in the order used in the marking rule. This requires no stack. Locate the first child by a scan; when there is no child, follow
parent numbers until finding the next sibling, or pass to the next
root. Only the current vertex and a bounded number of scan counters
are retained. Update the single counter $H$ at each factor leaf and
check the inequalities and endpoint in the definition of a marking.
All loops have polynomial bounds. Every integer used, including
intermediate products on a malformed but length-bounded certificate,
is polynomially bounded in $n$, so the work space is $O(\log(2+n))$.

A polynomial-time nondeterministic machine may guess the entire
canonical certificate and run this verifier. Theorem~\ref{thm:main-intro}
identifies its number of accepting witnesses with the desired
coefficient. This proves the counting and positivity assertions.
\end{proof}

\begin{remark}[Read-only certificates and counting space]\label{rem:certificate-space}
The log-space statement in Proposition~\ref{prop:unary-certificates}
allows the verifier to reread the complete certificate. It does not
assert membership in $\sharpL$, where past nondeterministic choices
are not available on a two-way read-only tape. A read-once counting
algorithm requires a separate argument.
\end{remark}

\begin{proposition}[Compression of constant-height runs]
\label{prop:koh-compression}
There is a lossless encoding of each tree in $\mathcal T(a,b)$ using at
most $\min(a,b)$ vertices, together with nonnegative binary integers.
When $ab>0$, its bit length is
$O(\min(a,b)^2\log(2+ab))$. Hence computing $g(\lambda,\mu,(n-k,k))$ when the part sizes $\lambda_1,\lambda_2,\ldots,\lambda_a,\mu_1,\ldots,\mu_b$ are encoded as binary integers is in $\sharpP$.
\end{proposition}

\begin{proof}
At a vertex of height $y\geq2$, contract the maximal initial run of
all-ones expansion labels that preserve normalized height.  Retain its
length $t\geq0$ in binary.  Starting at $(x,y)$, this run ends at
\[
 x'=x-2t(y-1)\geq y.
\]
Retain the next partition label $\mu\vdash y$; if this label is also
all-ones, its child must have strictly smaller normalized height, or
have zero area and be omitted.  This maximality condition makes the
encoding unique and reversible.  Factor leaves have no run to contract.
The shift of the retained vertex is
\[
 t\,y(y-1)+2\nstat(\mu),
\]
which accounts for every removed label.

At each retained expansion vertex, the sum of child heights is at most
$y-1$.  Induction on the encoded tree gives at most $y$ vertices below
and including a vertex of height $y$; a factor leaf has height $1$ and
one vertex.  All positive widths, areas, and run lengths are bounded
by $ab$.  A partition at a vertex of height $y$ has at most $y$ parts,
each at most $y$.  Since there are at most $\min(a,b)$ vertices and all
heights are at most $\min(a,b)$, recording the pairs, run lengths,
partition labels, and child order has the stated bit bound.
The encoding can be verified without unfolding a contracted run. Compute $x'=x-2t(y-1)$ by binary arithmetic, check $x'\geq y$, and
test the retained partition and its children.  The endpoint inequality
ensures that every omitted step preserves height and has nonnegative
width.  The additional condition on a retained all-ones label ensures
maximality of the run.  Thus verification also takes time polynomial
in $\min(a,b)$ and $\log(2+ab)$.

Suppose that $\lambda$ and $\mu$ are given as lists of binary-encoded parts and $k$ is in binary.
The empty case is immediate. By symmetry take $a=\ell(\lambda)\le b=\ell(\mu)$.
By Proposition~\ref{prop:configuration-height}, an admissible configuration has
$B=a^2-ab+b^2$ parts in total, each at most $n$.
At a positive-area root with multiplicity $u$ and vacancy $p$, put $y=\min(u,p)$.
Summing over the roots gives $\sum y\le\sum u\le B$, hence $\sum y^2\le B^2$.
Every root has area at most $n$, so Proposition~\ref{prop:koh-compression}
bounds the total length of the compressed trees by $O(B^2\log(2+n))$ bits.
The ordered configuration lists and the at most $B$ leaf marks fit in this bound.
The verifier checks the prescribed sizes and tests vacancies at occupied lengths
by Lemma~\ref{lem:occupied-vacancies}, computing $Q_j(\rho)=\sum_t\min(j,\rho_t)$
directly from the part lists. It verifies each maximal run using its binary
length as in Proposition~\ref{prop:koh-compression}, accumulates the shifts,
and checks the ballot recurrence and terminal height. Since $a+b$ and
$\log(2+n)$ are bounded by the binary input length up to constants, these
checks take polynomial time in that length. The prescribed root and child
orders, canonical integer fields, and forced zero padding give one accepting
certificate per marked forest. Theorem~\ref{thm:main-intro} therefore gives
membership in $\sharpP$ for binary input.\end{proof}

\subsection{A contingency-table realization}

For positive integer vectors $\mathbf a=(a_1,\ldots,a_r)$ and
$\mathbf b=(b_1,\ldots,b_s)$ of common total $M$, let
\[
 T(\mathbf a,\mathbf b)
 =\#\left\{(t_{ij})\in\N^{r\times s}:
       \sum_jt_{ij}=a_i,\quad \sum_it_{ij}=b_j\right\}.
\]
Rows and columns are labeled, including those with equal margins.
Zero margins can be deleted, and the case of total zero has one table.

\begin{theorem}[\cite{Pan26CT}]\label{thm:panova-unary}
Computing $T(\mathbf a,\mathbf b)$ with unary margins is
$\sharpP$-complete under deterministic polynomial-time Turing
reductions. The same is true for counts of $0$--$1$ tables and for
rectangular Kostka numbers and Littlewood--Richardson coefficients
with unary input.
\end{theorem}

The table statements are \cite[Theorem~1.1]{Pan26CT}, the Kostka
statement is \cite[Theorem~5.2]{Pan26CT}, and the LR statement is
\cite[Theorem~6.2]{Pan26CT}. We give separate exact reductions from
nonnegative tables and from LR coefficients. The restriction of
the table problem to two table rows is computable in
polynomial time with unary margins, so binary hardness for that
restriction would not prove the unary assertion needed here.

\begin{lemma}[The first possible two-row term]\label{lem:boundary-lr}
Let $\lambda,\mu\vdash n$, let $\gamma=\lambda\cap\mu$ be their
diagram intersection, and put $\kappa=n-|\gamma|$. If $0\le \kappa\le n/2$,
then
\begin{equation}\label{eq:boundary-lr}
 g(\lambda,\mu,(|\gamma|,\kappa))
 =\ip{s_{\lambda/\gamma}}{s_{\mu/\gamma}}.
\end{equation}
\end{lemma}
\begin{proof}
By Lemma~\ref{lem:F}, write
\[
 A_j=[q^j]F_{\lambda,\mu}(q)
 =\sum_{\substack{\alpha\vdash n-j\\\beta\vdash j}}
       c^\lambda_{\alpha,\beta}c^\mu_{\alpha,\beta},
 \qquad g(\lambda,\mu,(n-\kappa,\kappa))=A_\kappa-A_{\kappa-1},
\]
with $A_{-1}=0$. A nonzero summand requires
$\alpha\subseteq\lambda\cap\mu=\gamma$.
For $j=\kappa-1$ this is impossible, because $|\alpha|=|\gamma|+1$.
For $j=\kappa$ it forces $\alpha=\gamma$. Hence
\[
 A_{\kappa-1}=0,\qquad
 A_\kappa=\sum_{\beta\vdash \kappa}
       c^\lambda_{\gamma,\beta}c^\mu_{\gamma,\beta}
     =\ip{s_{\lambda/\gamma}}{s_{\mu/\gamma}},
\]
by the skew Schur expansions and Schur orthonormality.
\end{proof}

\begin{theorem}[One table count, one two-row Kronecker coefficient]
\label{thm:ct-realization}
Let $\mathbf a,\mathbf b$ have positive margins and common total
$M>0$, and put $L=r+s$. Define
\begin{align}
 \gamma_i&=(L-i+1)M\quad(1\le i\le L),\notag\\
 \lambda&=\gamma+(a_1,\ldots,a_r,0^s),\qquad
 \mu=\gamma+(0^r,b_1,\ldots,b_s),\label{eq:ct-partitions}\\
 G&=|\gamma|=\frac{ML(L+1)}2,\qquad n=G+M.\notag
\end{align}
Then $\lambda,\mu\vdash n$, and
\begin{equation}\label{eq:ct-kronecker}
 \boxed{\quad g(\lambda,\mu,(G,M))=T(\mathbf a,\mathbf b).\quad}
\end{equation}
The construction is a parsimonious polynomial-time reduction for
unary input. No ordering assumption on the two margin vectors is
needed.
\end{theorem}
\begin{proof}
Every margin is at most $M$, while consecutive parts of $\gamma$
differ by $M$. Adding the displayed vectors therefore gives
partitions, each of size $G+M$. The nonzero additions occur in
disjoint sets of rows, so $\lambda\cap\mu=\gamma$.

In each of the two skew diagrams, distinct nonempty rows occupy
disjoint columns. For rows $i<i'$ the last added column in
row $i'$ is at most $\gamma_{i'}+M\le\gamma_i$, while the first
added column in row $i$ is $\gamma_i+1$. Thus the rows impose
independent semistandard conditions, and
\[
 s_{\lambda/\gamma}=h_{a_1}\cdots h_{a_r},\qquad
 s_{\mu/\gamma}=h_{b_1}\cdots h_{b_s}.
\]
Since $G\ge M$, Lemma~\ref{lem:boundary-lr} applies with $\kappa=M$.
It remains to identify the scalar product.

For every symmetric function $f$ homogeneous of degree $M$,
the reproducing Cauchy kernel gives
\[
 \ip{f(X)}{\prod_{j=1}^s\left(\sum_{t\ge0}h_t(X)y_j^t\right)}_X
 =f(y_1,\ldots,y_s).
\]
Taking $[y_1^{b_1}\cdots y_s^{b_s}]$ proves
\[
 \ip{h_{a_1}\cdots h_{a_r}}{h_{b_1}\cdots h_{b_s}}
 =[y_1^{b_1}\cdots y_s^{b_s}]
        \prod_{i=1}^r h_{a_i}(y_1,\ldots,y_s)
 =T(\mathbf a,\mathbf b).
\]
For the last equality, a monomial of $h_{a_i}$ specifies the
nonnegative entries in row $i$, and extraction imposes the column
sums. This proves~\eqref{eq:ct-kronecker} directly with symmetric
functions.

Finally, positive margins imply $r,s\le M$. Therefore
$L\le2M$ and $n=M+ML(L+1)/2=O(M^3)$. Writing the resulting
partitions in unary takes polynomial time in the unary margin
length. The equality preserves the count exactly.
\end{proof}

\begin{example}
For $\mathbf a=\mathbf b=(1,1)$, the construction has $M=2$,
$L=4$, $\gamma=(8,6,4,2)$ and $G=20$. Thus
\[
 g\bigl((9,7,4,2),(8,6,5,3),(20,2)\bigr)
 =T((1,1),(1,1))=2.
\]
The two tables are the two $2\times2$ permutation matrices.
\end{example}

\subsection{An explicit reduction from Littlewood--Richardson coefficients}
\label{subsec:lr-hardness}

The next construction preserves an arbitrary LR coefficient exactly.
It also shows that counting hardness persists when one of the two
unrestricted Kronecker arguments is a rectangle. Only the third
argument is required to have two rows; the rectangle can have an
unbounded number of rows.

\begin{theorem}[One LR coefficient, one rectangular-input Kronecker coefficient]
\label{thm:lr-realization}
Let $\alpha,\beta,\rho$ be partitions with
$|\alpha|+|\beta|=|\rho|=s>0$. Put
\[
 a=\ell(\alpha),\qquad b=\ell(\beta),\qquad c=\ell(\rho),
 \qquad R=2s,\qquad L=a+c,\qquad N=RL.
\]
Empty blocks are omitted. Define
\begin{align}
 \lambda&=(R^L),\notag\\
 \mu&=(R+\alpha_1,\ldots,R+\alpha_a,
       R-\rho_c,\ldots,R-\rho_1,
       \beta_1,\ldots,\beta_b),\label{eq:lr-padding}\\
 \tau&=(N-s,s).\notag
\end{align}
Then $\lambda,\mu,\tau\vdash N$, $\tau$ has exactly two rows, and
\begin{equation}\label{eq:lr-kronecker}
 \boxed{\quad
 c^\rho_{\alpha,\beta}
 =g\bigl((R^L),\mu,(N-s,s)\bigr).
 \quad}
\end{equation}
This is a parsimonious polynomial-time reduction for unary input,
with $N\le4s^2$. In addition, $s=N-|\lambda\cap\mu|$, so the
coefficient lies in the first possible two-row layer.
\end{theorem}
\begin{proof}
All parts of $\alpha,\beta,\rho$ are at most $s$. The first block of
$\mu$ is weakly decreasing and has parts larger than $R$. The second
block is weakly decreasing, because the parts of $\rho$ are listed
in reverse order before subtraction; its parts belong to $[s,R-1]$.
The last block is weakly decreasing and has parts at most $s$.
Thus $\mu$ is a partition. Its size is
\[
 |\mu|=aR+|\alpha|+cR-|\rho|+|\beta|=RL=N.
\]
Since $c\ge1$, we have $L\ge1$ and $N=2sL\ge2s$, so
$\tau=(N-s,s)$ is a two-row partition of $N$.

The intersection is
\begin{equation}\label{eq:lr-padding-intersection}
 \gamma=\lambda\cap\mu
 =(R^a,R-\rho_c,\ldots,R-\rho_1),
 \qquad |\gamma|=N-s.
\end{equation}
The skew diagram $\lambda/\gamma$ is the $180^\circ$ rotation of
$\rho$, translated into the final $c$ rows of the rectangle.
Lemma~\ref{lem:rotation} therefore gives
\[
 s_{\lambda/\gamma}=s_\rho.
\]
The skew diagram $\mu/\gamma$ has two components. One is a translated copy of $\alpha$ to the right of the first $a$ rows of the rectangle, and the other is a copy of $\beta$ below the rectangle. The first
component uses only columns greater than $R$, while the second
uses only columns at most $\beta_1\le s<R$. Their rows are also
disjoint. Hence Lemma~\ref{lem:rotation} gives
\[
 s_{\mu/\gamma}=s_\alpha s_\beta.
\]
Applying Lemma~\ref{lem:boundary-lr} with $\kappa=s$ now yields
\[
 g(\lambda,\mu,(N-s,s))
 =\ip{s_{\lambda/\gamma}}{s_{\mu/\gamma}}
 =\ip{s_\rho}{s_\alpha s_\beta}
 =c^\rho_{\alpha,\beta}.
\]
This is a direct symmetric-function proof of the count-preserving
identity; no cancellation remains because the preceding coefficient
$A_{s-1}$ is zero.

Finally, $a,c\le s$, so $L\le2s$ and $N=2sL\le4s^2$.
The three output partitions have total unary size $O(s^2)$,
whereas the input partitions have total size $2s$. Thus the map
can be written in polynomial time. The empty instance $s=0$ has
value one and can be mapped to the fixed triple
$((2),(1,1),(1,1))$, whose Kronecker coefficient is one.
\end{proof}

\begin{example}
Take $\alpha=\beta=(2,1)$ and $\rho=(3,2,1)$. Then $s=6$,
$R=12$, $L=5$ and $N=60$, giving
\[
 g\bigl((12^5),(14,13,11,10,9,2,1),(54,6)\bigr)
 =c^{(3,2,1)}_{(2,1),(2,1)}=2.
\]
The intersection is $(12,12,11,10,9)$, of size $54$.
\end{example}

\begin{corollary}[{Counting complexity}]\label{cor:counting-complete}
Computing $g(\lambda,\mu,(n-k,k))$, with $\lambda,\mu$ and $k$
{given in unary or in binary}, is $\sharpP$-complete under deterministic
polynomial-time Turing reductions. Hardness already holds when
$\lambda$ is a rectangle, with $\mu$ and $k$ given by
\eqref{eq:lr-padding}. It also holds for the separate
contingency-table family~\eqref{eq:ct-partitions}.
\end{corollary}
\begin{proof}
Unary membership follows from Proposition~\ref{prop:unary-certificates}, and binary membership follows from the compressed certificates in Proposition~\ref{prop:koh-compression} above.
By \cite[Theorem~6.2]{Pan26CT}, computing unary LR coefficients is
$\sharpP$-complete under deterministic polynomial-time Turing
reductions. Replace every LR-oracle query by the single query
constructed in Theorem~\ref{thm:lr-realization}. Its value is
unchanged, and its unary size is polynomial. This proves hardness
even with the indicated rectangular restriction.

Alternatively, Theorem~\ref{thm:panova-unary} and the exact
realization in Theorem~\ref{thm:ct-realization} prove hardness for
\eqref{eq:ct-partitions}. On that family, membership also follows
immediately by counting the corresponding contingency tables.
For a binary oracle, hardness also follows since counting contingency tables even of size $2\times m$ with binary marginals is $\sharpP$-complete by~\cite{DKM97}.
\end{proof}

\begin{remark}[Reduction convention and positivity]
\label{rem:complexity-scope}
The reductions from a table instance to~\eqref{eq:ct-partitions}
and from an LR instance to~\eqref{eq:lr-padding} are parsimonious.
The stated completeness convention remains
deterministic polynomial-time Turing reducibility, because this is
the convention in Panova's unary hardness theorem. The last reduction step does not give a stronger completeness convention.

Neither counting reduction proves $\NP$-hardness of positivity.
Every pair of nonnegative integer margin vectors with equal totals
admits a nonnegative integer table. Successively assign the minimum
of the remaining first row and first column margins, and delete
any exhausted margin. Hence all balanced instances in the
contingency-table family~\eqref{eq:ct-partitions} have positive
Kronecker coefficient. The LR family~\eqref{eq:lr-padding}
preserves both the positive and the zero LR coefficients, and LR
positivity is decidable in polynomial time \cite{BI13}. The hardness
conclusion concerns exact counting. For arbitrary two-row Kronecker
inputs, the marked forest certificates give membership of positivity in $\NP$ for either encoding.
\end{remark}

\section{Exact inequalities for positivity}\label{sec:positivity-inequalities}

The centered expansion gives an exact positivity criterion with a number of
integer variables of ${\rm poly}(n)$ size. We state every constraint, including the cases with
zero, one or two nonconstant Gaussian factors. The result is an existential
integer criterion; it is not a polynomial-time feasibility algorithm.

\subsection{Highest-weight supports of Gaussian polynomials}

Write $[d+1]_q=1+q+\cdots+q^d$ for $d\ge0$. If $P(q)$ is a symmetric
unimodal polynomial of degree $D$, its unique expansion into centered
$q$-integers is
\begin{equation}\label{eq:positivity-centered-strings}
 P(q)=\sum_{\substack{0\le v\le D\\v\equiv D\pmod2}}
 b_vq^{(D-v)/2}[v+1]_q,\qquad b_v\ge0.
\end{equation}
If $P(q)=\sum_t c_tq^t$ and $c_{-1}=0$, then
$b_{D-2t}=c_t-c_{t-1}$ for $0\le t\le D/2$. We call
$S(P)=\{v:b_v>0\}$ its \emph{highest-weight support}. This terminology refers
equivalently to the two-variable Schur expansion obtained by homogenizing
\eqref{eq:positivity-centered-strings}.

For integers $1\le m\le l$, put
\[
 S(m,l)=S\!\left(\qbinom{m+l}{m}\right),\qquad D=ml.
\]
For $a\le b$ of the same parity, write
$[a,b]_2=\{a,a+2,\ldots,b\}$, and interpret this set as empty when $a>b$.

\begin{externaltheorem}[Gaussian support classification]\label{thm:gaussian-support-table}
The sets $S(m,l)$ are given by Table~\ref{tab:gaussian-support}. In its last
row put
\[
 S_0(D)=\{D\}\cup[D\bmod2,D-4]_2
\]
and define the deletion set by
\begin{equation}\label{eq:gaussian-support-deletions}
 \mathcal E(m,l)=
 \begin{cases}
 \{0\},&(m,l)\in\{(5,6),(5,10),(5,14),(6,7),\\
 &\hspace{47mm}(6,9),(6,11),(6,13),(7,10)\},\\
 \{2\},&(m,l)=(6,6),\\
 \varnothing,&\text{otherwise}.
 \end{cases}
\end{equation}
\end{externaltheorem}

\begin{table}[htbp]
\centering
\small
\renewcommand{\arraystretch}{1.25}
\begin{tabular}{@{}ll@{}}
\toprule
Parameters, with $1\le m\le l$ & $S(m,l)$\\
\midrule
$m=1$ & $\{D\}$\\
$m=2$ & $\{D-4t:0\le t\le\lfloor l/2\rfloor\}$\\
$m=3$, $l$ odd & $\{D\}\cup[3,D-4]_2$\\
$m=3$, $l\equiv0\pmod4$ & $\{D,0\}\cup[4,D-4]_2$\\
$m=3$, $l\equiv2\pmod4$ & $\{D,2\}\cup[6,D-4]_2$\\
$(m,l)=(4,4)$ & $\{16,12,10,8,4,0\}$\\
$m=4$, $l\ge5$ & $\{D,0\}\cup[4,D-4]_2$\\
$5\le m\le l$ & $S_0(D)\setminus\mathcal E(m,l)$\\
\bottomrule
\end{tabular}
\caption{The full support of a single nonconstant Gaussian. Each progression
means a pair of inequalities and one congruence.}\label{tab:gaussian-support}
\end{table}

\paragraph{Sources and scope.}
The large-parameter assertion uses Pak--Panova's strict-unimodality theorem
\cite[Theorem~6]{PP13strict}. The exceptional shapes and the cases with
smaller side $3$ or $4$ are given in
\cite[Theorem~1.4 and Lemmas~3.1, 3.4]{CMPWY16}. In particular,
the $(6,6)$ exception omits weight $2$, not weight $0$.
For $m=1$ the assertion follows from the definition. For $m=2$ and
$0\le t\le l$, the coefficient of $q^t$ counts partitions of $t$ into
at most two parts and equals $\lfloor t/2\rfloor+1$; its consecutive
difference is one exactly when $t$ is even. These observations prove
the first two rows. The remaining rows are the cited external
classification translated by $v=D-2t$.

Thus no evaluation of a Gaussian coefficient is hidden in
Table~\ref{tab:gaussian-support}: for example,
$v\in[a,b]_2$ means $a\le v\le b$ and $v\equiv a\pmod2$, while
$v=D-4t$ means $0\le t\le\lfloor l/2\rfloor$ for an integer $t$.
The finite unions and the explicitly listed exclusions are part of
the criterion.

\begin{lemma}[Polygon inequalities]\label{lem:positivity-polygon}
Let $v_1,\ldots,v_r$ be nonnegative integers, put $W=\sum_i v_i$, and
let $H\ge0$. The highest weight $H$ occurs in
$\prod_i h_{v_i}(x,y)$ if and only if
\begin{equation}\label{eq:positivity-polygon}
 H\le W,\qquad
 2v_i\le W+H\quad(1\le i\le r),\qquad
 W\equiv H\pmod2.
\end{equation}
For the empty product the condition is $H=0$.
\end{lemma}

\begin{proof}  
Every highest weight in a product of degree $W$ is at most $W$ and
congruent to $W$ modulo $2$, so assume both. Since
$\prod_i h_{v_i}=\sum_\rho K_{\rho,\mathbf v}s_\rho$ \cite[Ch.~I]{Mac95},
the multiplicity of $H$ is
\[
 K_{((W+H)/2,(W-H)/2),\,\mathbf v}.
\]
This is positive exactly when $((W+H)/2,(W-H)/2)$ dominates the
decreasing rearrangement of $\mathbf v$ \cite[Ch.~I]{Mac95}. The first
dominance inequality is $\max_i v_i\le(W+H)/2$, and the others hold
because the two parts of the shape sum to $W$. For the empty product,
$W=0$ and the conditions give $H=0$.
\end{proof}

\subsection{A complete integer feasibility criterion}

We now eliminate the trees from the positivity certificate. This does not
eliminate the need to choose an admissible partition configuration.
Assume $n>0$ and $0\le k\le\lfloor n/2\rfloor$, and put
\[
 a=\ell(\lambda),\qquad b=\ell(\mu),\qquad s=a+b-1,\qquad H=n-2k.
\]
The integers $n_i$ are those in \eqref{eq:centered-size-list}. More explicitly,
\[
 n_i=\sum_{t=b-i+1}^{b}\mu_t\quad(1\le i\le b),\qquad
 n_{b+t}=n-\sum_{v=1}^{t}\lambda_v\quad(1\le t<a).
\]

\begin{theorem}[Full positivity constraints]\label{thm:full-positivity-constraints}
The coefficient $g(\lambda,\mu,(n-k,k))$ is positive if and only if the
following finite system has a solution. All the variables specified as
integers must remain integral.
\begin{enumerate}[label=\textup{(P\arabic*)},ref=P\arabic*]
\item\label{cond:positive-columns}
Choose integers $h_{ij}$, $1\le i\le s$, $1\le j\le n$, satisfying
\begin{equation}\label{eq:positive-column-constraints}
 h_{i1}\ge h_{i2}\ge\cdots\ge h_{in}\ge0,\qquad
 \sum_{j=1}^{n}h_{ij}=n_i.
\end{equation}
Set $h_{0j}=h_{s+1,j}=0$ and $h_{i,n+1}=0$.

\item\label{cond:positive-vacancies}
For $1\le i\le s$, $1\le j\le n$, define the integers
\begin{align}
 u_{ij}&=h_{ij}-h_{i,j+1},\label{eq:positive-u}\\
 p_{ij}&=\sum_{t=1}^{j}
 (h_{i-1,t}-2h_{it}+h_{i+1,t})+3j\,\one_{i=b},\label{eq:positive-p}
\end{align}
and impose all the inequalities
\begin{equation}\label{eq:positive-vacancy-constraints}
 p_{ij}\ge0\qquad(1\le i\le s,\ 1\le j\le n).
\end{equation}

\item\label{cond:positive-energy}
Define
\begin{equation}\label{eq:positive-energy}
 E=\sum_{i=1}^{s}\sum_{j=1}^{n}
        h_{ij}(h_{ij}-h_{i+1,j}),\qquad e=E-n,
 \qquad A=\sum_{i=1}^{s}\sum_{j=1}^{n}u_{ij}p_{ij}.
\end{equation}
Impose $0\le e\le k$. These conditions imply, and one may also record,
\begin{equation}\label{eq:positive-area-identities}
 A=3n-2E,\qquad 2e+A=n,\qquad 0\le A\le n.
\end{equation}

\item\label{cond:positive-single-support}
Let
$I=\{(i,j):u_{ij}>0,\ p_{ij}>0\}$. For every $(i,j)\in I$, choose an
integer $\omega_{ij}$ in the set
\begin{equation}\label{eq:positive-support-constraint}
 \omega_{ij}\in S\bigl(\min(u_{ij},p_{ij}),
                        \max(u_{ij},p_{ij})\bigr),
\end{equation}
using exactly the cases, inequalities, congruences and exclusions in
Table~\ref{tab:gaussian-support} and
\eqref{eq:gaussian-support-deletions}.

\item\label{cond:positive-polygon}
Set $W:=\sum_{(i,j)\in I}\omega_{ij}$ and impose
\begin{equation}\label{eq:positive-final-constraints}
 H\le W,\qquad
 2\omega_{ij}\le W+H\quad((i,j)\in I),\qquad
 W\equiv H\pmod2.
\end{equation}
If $I=\varnothing$, take $W=0$, so this condition means $H=0$.
\end{enumerate}
There are $O((a+b)n)$ integer variables and vacancy inequalities.
The parity condition in \eqref{eq:positive-final-constraints} is redundant
for valid configurations, but is included to make the support test explicit.
\end{theorem}
\begin{proof}
The variables in \ref{cond:positive-columns} are exactly the column lengths
of partitions $\nu^i\vdash n_i$. The differences $u_{ij}$ give their part
multiplicities, and \eqref{eq:positive-p} gives their vacancies. For $j>n$,
the vacancy is $p_{i,n}+3(j-n)\one_{i=b}$, so no further tests are needed.
By Lemma~\ref{lem:occupied-vacancies}, imposing every vacancy inequality
is equivalent to the occupied-length convention in
Definition~\ref{def:centered-configuration}.

The identity \eqref{eq:area-cocharge} gives
\eqref{eq:positive-area-identities}, with
$E=\cc(\boldsymbol\nu)$. Theorem~\ref{thm:centered-kirillov} proves
$e\ge0$. The contribution of this configuration is
\[
 w_{\boldsymbol\nu}(k)
 =[q^{k-e}](1-q)
   \prod_{(i,j)\in I}\qbinom{u_{ij}+p_{ij}}{u_{ij}}.
\]
All discarded factors equal one. Expand each remaining factor as in
\eqref{eq:positivity-centered-strings}. A choice of supported weights
$\omega_{ij}$ has a positive coefficient. Its total determinant shift is
$(A-W)/2$, before multiplication of the $h_{\omega_{ij}}$.
The target highest weight after restoring the shift $e$ is
$n-2k=H$, independently of the chosen $W$.
Lemma~\ref{lem:positivity-polygon} proves that this choice contributes
if and only if \eqref{eq:positive-final-constraints} holds.
This proves the equivalence for one configuration.

All configuration contributions are nonnegative. Their sum is the
Kronecker coefficient by Theorem~\ref{thm:centered-kirillov} and
Lemma~\ref{lem:F}. Hence the coefficient is positive exactly when some configuration and some supported weight choice satisfy the listed conditions. The bound $e\le k$ also follows from $H\le W\le A$, so
its explicit inclusion changes no solutions. Finally,
$\omega_{ij}\equiv u_{ij}p_{ij}\pmod2$, giving
$W\equiv A\equiv n\equiv H\pmod2$.
\end{proof}

\begin{remark}[The zero-, one- and two-factor cases]\label{rem:positivity-small-products}
No small case is excluded from Theorem~\ref{thm:full-positivity-constraints}.
If $|I|=0$, its condition is $k=n/2$. If $|I|=1$, it is simply
$H\in S(\min(u,p),\max(u,p))$. If $|I|=2$, it says that supported integers $v,w$ exist with
\[
 |v-w|\le H\le v+w,\qquad H\equiv v+w\pmod2.
\]
Thus the complete single-Gaussian table already handles every two-factor
exception, without a second exception list. In particular, a product of
two $q$-integers of degrees $c,d$ has support $[|c-d|,c+d]_2$.
\end{remark}

\subsection{The two-inequality simplification for three or more factors}

For a product of nonconstant Gaussians
\[
 P(q)=\prod_{\ell=1}^{r}\qbinom{u_\ell+p_\ell}{u_\ell},
 \qquad A=\sum_{\ell=1}^{r}u_\ell p_\ell,
\]
define
\begin{equation}\label{eq:positive-largest-integer}
 M=\max\bigl(\{u_\ell p_\ell:\min(u_\ell,p_\ell)=1\}\cup\{0\}\bigr).
\end{equation}
Thus $M$ is the largest degree of a $q$-integer factor; if there are no
such factors it is zero. Factors with $u_\ell p_\ell=0$ must first be
discarded.

\begin{theorem}[Local support with at least three factors]\label{thm:positive-three-factors}
If $r\ge3$, then
\begin{equation}\label{eq:positive-three-support}
 S(P)=[\max\{2M-A,A\bmod2\},A]_2.
\end{equation}
Consequently, when $2e+A=n$ and $0\le k\le n/2$,
\begin{equation}\label{eq:positive-two-inequalities}
 [q^{k-e}](1-q)P(q)>0
 \quad\Longleftrightarrow\quad
 e\le k,\qquad M\le n-e-k.
\end{equation}
For a configuration with at least three nonconstant factors, conditions
\ref{cond:positive-single-support}--\ref{cond:positive-polygon}
may therefore be replaced by
\begin{equation}\label{eq:positive-cocharge-inequalities}
 E\le n+k,\qquad E+M\le2n-k.
\end{equation}
If there are no $q$-integer factors, only $E\le n+k$ is needed.
\end{theorem}
\begin{proof}
The support of a product is obtained by the operation
\[
 S*T=\bigcup_{s\in S,t\in T}[|s-t|,s+t]_2,
\]
by two-variable Pieri. Call a Gaussian \emph{proper} when both its
parameters are at least two. Table~\ref{tab:gaussian-support} shows that
the support of every proper Gaussian has maximum its degree, minimum
at most three, and successive gaps at most four.

We use two elementary interval observations. If $S$ has one parity and
successive gaps at most four, and $I=[J,Q]_2$ with $Q\ge1$, then $S*I$
is an interval. For fixed $s$, the intervals obtained by varying $t\in I$ join, and the intervals $[|s-Q|,s+Q]_2$ join as $s$ varies, since
successive $s$ differ by at most four. If $Q-J\ge2$, its lower endpoint is
\begin{equation}\label{eq:positive-support-distance}
 \max\{\min S-Q,\ J-\max S,\ (\max S+Q)\bmod2\}.
\end{equation}
For disjoint numerical ranges this is their distance. For overlapping
ranges the gap bound and the two consecutive parity-lattice points of
$I$ give distance zero or one according to parity.

The product of two proper supports is an interval with lower endpoint
at most two. To see the interval assertion, first restrict to positive
weights. Moving between successive values in either coordinate preserves
overlap or adjacency of the Pieri intervals. The smallest positive weights
lie in $\{1,2,3,4\}$ and can be chosen at distance at most two. The only
apparent exception is $1$ versus $4$; the next value in the odd support is
$3$ or $5$ and resolves it. Adding zero weights cannot introduce a gap.
The upper endpoint is at least eight. Applying
\eqref{eq:positive-support-distance} to a third proper support therefore
gives lower endpoint equal to parity. This remains true on adding more
proper factors.

Now let $B$ be the sum of the degrees of the proper factors. For the
$q$-integer factors, let $Q$ be their total degree. Their support is
$[J,Q]_2$, where
$J=\max\{2M-Q,Q\bmod2\}$, by Lemma~\ref{lem:positivity-polygon}.
If there is exactly one proper factor, there are at least two
$q$-integers, so $Q\ge2$ and $Q-J\ge2$.
Formula~\eqref{eq:positive-support-distance} gives lower endpoint
\[
 \max\{\min S-Q,J-B,A\bmod2\}
 =\max\{2M-A,A\bmod2\};
\]
here $\min S-Q\le1$, has parity $A$, and is absorbed by $A\bmod2$.
If there are at least two proper factors and at least one $q$-integer,
the proper block has interval support $[L,B]_2$ with $L\le2$.
Multiplying two parity intervals gives lower endpoint
$\max\{L-Q,J-B,A\bmod2\}$, which is the same expression since $Q\ge1$.
If all factors are proper, there are at least three, and the earlier
argument applies. If there are no proper factors, the polygon lemma
applies directly. These cases prove \eqref{eq:positive-three-support},
including factors $1+q$.

The desired weight is $H=n-2k$. Its parity is automatic, and membership
in \eqref{eq:positive-three-support} is equivalent to $H\le A$ and
$H\ge2M-A$. Substituting $A=n-2e$ gives
\eqref{eq:positive-two-inequalities}; substituting $e=E-n$ gives
\eqref{eq:positive-cocharge-inequalities}.
\end{proof}

\subsection{Integral feasibility and decision complexity}

Theorem~\ref{thm:full-positivity-constraints} is an exact characterization
using integer auxiliary variables, finite case distinctions and congruences.
It is not a system of inequalities in $\lambda,\mu,k$ alone. The natural
real relaxation of its configuration constraints is not integral.

\begin{example}[A fractional false positive]\label{ex:positive-fractional-obstruction}
Take $\lambda=(5,1)$ and $\mu=(2,2,2)$, so $n=6$, $a=2$, $b=3$ and
$(n_1,n_2,n_3,n_4)=(2,4,6,1)$. There is no integral admissible configuration.
If $t_i=\ell(\nu^i)$, the first-column vacancy inequalities give
\[
 t_4=1,\qquad t_2\ge2t_1,\qquad
 t_3\ge2t_2-t_1,\qquad 2t_3\le t_2+4.
\]
They force $(t_1,t_2,t_3,t_4)=(1,2,3,1)$. Hence $\nu^1=(2)$ and
$\nu^4=(1)$. The condition $p_{1,2}\ge0$ forces $\nu^2=(2,2)$;
then $p_{2,2}\ge0$ forces $\nu^3=(2,2,2)$. But
\[
 p_{3,2}=4-12+1+6=-1.
\]
Thus every two-row Kronecker coefficient for this pair is zero.

Nevertheless, let
\[
 h=(1,\tfrac13,\tfrac13,\tfrac13,0,\ldots),\qquad
 h^1=h,\quad h^2=2h,\quad h^3=3h,\quad h^4=(1,0,\ldots).
\]
These real column vectors have the required sizes and monotonicity.
Writing $x_j=\sum_{t\le j}h_t$, their vacancies are
\[
 p_{1,j}=p_{2,j}=0,\qquad
 p_{3,j}=3j+1-4x_j\ge0,\qquad p_{4,j}=3x_j-2\ge0.
\]
Their energy is
\[
 E=6\|h\|^2-2=6,\qquad e=0,\qquad A=6.
\]
The only positions with positive multiplicity and positive vacancy have
parameter pairs $(1,5)$ and $(1,1)$. If one kept only these product data,
one would obtain $[6]_q[2]_q$, whose difference at $k=1$ is one.
All nonintegral multiplicities occur at vacancy zero.
The array is not a partition configuration and supplies no valid summand.
Thus even the size, vacancy, nonnegative integral energy-shift and target
support checks do not justify replacing integer feasibility by this real
relaxation.
\end{example}

For valid {unary or binary} inputs, write
\[
 \mathsf{Pos}_2=\{(\lambda,\mu,k):g(\lambda,\mu,(n-k,k))>0\},\qquad
 \mathsf{Zero}_2=\{(\lambda,\mu,k):g(\lambda,\mu,(n-k,k))=0\}.
\]
Invalid encodings can be recognized in polynomial time and do not affect
the following assertions.

\begin{corollary}[Decision-class consequence]\label{cor:positive-NP}
For {either unary or binary} input, $\mathsf{Pos}_2\in\NP$ and
$\mathsf{Zero}_2\in\coNP$.
\end{corollary}
\begin{proof}
{A positive instance has an accepting marked forest. Proposition~\ref{prop:unary-certificates} gives a polynomial-size certificate in unary, and the compressed encoding in Section~\ref{sec:complexity} gives one in binary. Each verifier takes polynomial time in the respective input length. Vanishing is the complementary decision problem.}
\end{proof}

The assertion $\mathsf{Pos}_2\in\coNP$ would require a different certificate, namely a polynomial-size witness for \emph{vanishing}. The criterion
above gives
\[
 g(\lambda,\mu,(n-k,k))=0
 \quad\Longleftrightarrow\quad
 \text{every admissible configuration fails its local support test}.
\]
An exhaustive list of these failures need not have polynomial length.
Nonnegativity removes cancellation, but it does not replace this universal
condition by a short certificate.

\begin{proposition}[What the counting reductions decide]\label{prop:counting-versus-positivity}
Positivity on the image of the LR embedding in
Theorem~\ref{thm:lr-realization} is decidable in polynomial time.
For valid nonnegative row and column margins with equal total,
every instance in the image of the contingency-table embedding in
Theorem~\ref{thm:ct-realization} is positive.
\end{proposition}
\begin{proof}
The first embedding preserves the LR coefficient exactly, and ordinary
LR positivity is in $\PP$ \cite{BI13}. For the second assertion,
nonnegative integer margins with the same total always admit a table. Fill the first available row and column with the smaller of their
remaining margins and continue. The construction terminates with all
margins exhausted. The coefficient embedding preserves this nonzero count.
\end{proof}

Thus Corollary~\ref{cor:counting-complete} is not an $\NP$-hardness proof for
$\mathsf{Pos}_2$. The unary $\NP$-hardness theorem for unrestricted Kronecker
positivity \cite[Theorem~1.3]{IMW17} does not apply for a two-row partition.
A reduction proving hardness here must preserve that shape restriction.
Conversely, membership in $\coNP$ would require a certificate for
every zero, including zeros for which admissible configurations exist.
Neither conclusion follows from the present formula. 

\subsection{Moment-cone certificates and saturation holes}

Membership in the Kronecker moment polytope is in
$\NP\cap\coNP$ \cite[Theorem~1]{BCMW17}. This decides whether
\[
 g(t\lambda,t\mu,t(n-k,k))>0\qquad\text{for some integer }t\ge1.
\]
A separating moment-cone inequality therefore certifies certain zeros.
It cannot certify a zero which becomes positive after stretching.
Such zeros occur already in the two-row restriction.

\begin{example}[A two-row saturation hole]\label{ex:two-row-saturation-hole}
One has
\[
 g((1,1),(1,1),(1,1))=0,
 \qquad
 g((2,2),(2,2),(2,2))=1.
\]
The first holds because the tensor square of the sign representation of $S_2$ is trivial.
For the stretched triple, Proposition~\ref{prop:rectangle-square} gives
\[
 g((2,2),(2,2),(2,2))
 =[q^2](1-q)\qbinom{4}{2}=2-1=1.
\]
The original triple is consequently in the Kronecker moment cone, despite
having zero coefficient. This example rules out identifying exact two-row
positivity with moment-cone membership. It does not rule out a different
polynomial-time algorithm or a different $\coNP$ certificate.
\end{example}

\subsection{Boundary and near-boundary positivity}

There is a polynomial-time decision algorithm at the first index allowed
by the intersection of the input diagrams. We first record a reduction
which also applies to the next index.

\begin{lemma}[Skew scalar products as LR coefficients]\label{lem:skew-inner-LR}
Let $\alpha\subseteq\lambda$ and $\beta\subseteq\mu$, where
$|\lambda|,|\mu|\le n$ and
$|\lambda|-|\alpha|=|\mu|-|\beta|$.
Then $\ip{s_{\lambda/\alpha}}{s_{\mu/\beta}}$ is equal to an ordinary
LR coefficient whose three partitions have unary size $O(n^2)$.
In particular, its positivity can be decided in polynomial time.
\end{lemma}
\begin{proof}
Assume $n>0$; the empty case is immediate. Choose
$h=\max(\ell(\lambda),\ell(\mu))$, $w=n$, and $R=(w^h)$.
Pad $\mu$ to length $h$ and let
\[
 \mu^c=(w-\mu_h,\ldots,w-\mu_1).
\]
Since $s_{R/\mu^c}=s_\mu$ by rotation, for every homogeneous $f$ of
degree $|\mu|$ one has
\[
 [s_R](s_{\mu^c}f)=[s_\mu]f.
\]
Apply this to $f=s_\beta s_{\lambda/\alpha}$ and use skew adjointness:
\begin{equation}\label{eq:skew-inner-LR}
 \ip{s_{\lambda/\alpha}}{s_{\mu/\beta}}
 =[s_R]\bigl(s_{\lambda/\alpha}s_\beta s_{\mu^c}\bigr).
\end{equation}
Place the diagrams $\lambda/\alpha$, $\beta$, and $\mu^c$ successively
from northeast to southwest, with disjoint rows and columns. They form a
skew diagram $\Theta/\Xi$ whose Schur function is the product in
\eqref{eq:skew-inner-LR}. Explicitly, shift each component to the right
by the sum of the widths of the components below it. The outer and inner
row lengths remain weakly decreasing, so this construction gives valid
partitions. All three components have height at most $h$ and width at
most $w$, so $\Theta$ and $\Xi$ lie in a $3w\times3h$ rectangle. Thus
\[
 \ip{s_{\lambda/\alpha}}{s_{\mu/\beta}}=c^\Theta_{\Xi,R},
\]
with unary size $O(n^2)$. Apply the polynomial-time algorithm for LR
positivity \cite{BI13}.
\end{proof}

\begin{proposition}[Boundary positivity]\label{prop:boundary-positivity-P}
Let $\gamma=\lambda\cap\mu$ and $\kappa=n-|\gamma|$.
If $k<\kappa$, then $g(\lambda,\mu,(n-k,k))=0$.
If $\kappa\le n/2$, positivity at $k=\kappa$ reduces to positivity of one ordinary
LR coefficient with unary size $O(n^2)$, and is therefore in $\PP$.
\end{proposition}
\begin{proof}
For $k<\kappa$, a common subpartition of $\lambda$ and $\mu$ of size $n-k$
would be larger than $\gamma$. Thus $A_k=A_{k-1}=0$, with the usual
convention $A_{-1}=0$, and the difference formula gives the first
assertion. At $k=\kappa$, Lemma~\ref{lem:boundary-lr} gives
\[
 g(\lambda,\mu,(n-\kappa,\kappa))
 =\ip{s_{\lambda/\gamma}}{s_{\mu/\gamma}}.
\]
Lemma~\ref{lem:skew-inner-LR} completes the proof.
\end{proof}

The LR and contingency-table embeddings of Section~\ref{sec:complexity}
occur at this boundary. Their counting hardness is therefore compatible
with polynomial-time positivity on those images.

The same reduction gives a nonnegative cancellation formula one step
beyond the boundary whenever a suitable removable corner is present.
Write $\eta\lessdot\gamma$ if $\gamma/\eta$ is one box, and
$\rho\gtrdot\eta$ for the reverse relation.

\begin{theorem}[A cancellation at $k=\kappa+1$]\label{thm:near-boundary-cancellation}
Let $\gamma=\lambda\cap\mu$, $\kappa=n-|\gamma|$, and suppose that
$\kappa+1\le\lfloor n/2\rfloor$.
Assume there is a removable corner $c$ of $\gamma$ which is also a
removable corner of $\lambda$, and put $\eta=\gamma\setminus\{c\}$.
Then
\begin{align}
 g(\lambda,\mu,(n-\kappa-1,\kappa+1))
 &=\sum_{\substack{\zeta\lessdot\gamma\\\zeta\ne\eta}}
    \ip{s_{\lambda/\zeta}}{s_{\mu/\zeta}}
   +\sum_{\substack{\rho\gtrdot\eta,\ \rho\subseteq\mu\\
                    \rho\ne\gamma}}
    \ip{s_{\lambda/\gamma}}{s_{\mu/\rho}}.
    \label{eq:near-boundary-cancellation}
\end{align}
Both sums have $O(n)$ terms. Each term is one LR coefficient of unary
size $O(n^2)$, so positivity in this regime is in $\PP$.
The same conclusion holds with $\lambda$ and $\mu$ interchanged.
\end{theorem}
\begin{proof}
Write $c=(r,t)$ in row and column coordinates. The assumptions say
$\lambda_r=\gamma_r=t$ and $\lambda_{r+1}<t$, with missing parts set
to zero. The new box $c$ in $\lambda/\eta$ shares no row or column with
$\lambda/\gamma$: row $r$ has no other skew box; boxes in column $t$
above $r$ are already in $\gamma$; and boxes in that column below $r$
are absent from $\lambda$. Semistandard fillings therefore separate,
giving
\begin{equation}\label{eq:near-boundary-isolated-box}
 s_{\lambda/\eta}=s_1s_{\lambda/\gamma}.
\end{equation}
Skew adjoints commute, and the one-box Pieri identity is
$s_1s_\eta=\sum_{\rho\gtrdot\eta}s_\rho$. Consequently
\[
 s_1^\perp s_{\mu/\eta}
 =(s_1s_\eta)^\perp s_\mu
 =\sum_{\substack{\rho\gtrdot\eta\\\rho\subseteq\mu}}
    s_{\mu/\rho}.
\]
The partition $\rho=\gamma$ occurs exactly once. Applying adjointness
to \eqref{eq:near-boundary-isolated-box} thus gives
\[
 \ip{s_{\lambda/\eta}}{s_{\mu/\eta}}
 =\ip{s_{\lambda/\gamma}}{s_{\mu/\gamma}}
  +\sum_{\substack{\rho\gtrdot\eta,\ \rho\subseteq\mu\\
                   \rho\ne\gamma}}
    \ip{s_{\lambda/\gamma}}{s_{\mu/\rho}}.
\]
Every common subpartition of $\lambda,\mu$ of size $|\gamma|-1$ is
$\zeta\lessdot\gamma$, while the only common subpartition of size
$|\gamma|$ is $\gamma$. Thus
\[
 A_{\kappa+1}=\sum_{\zeta\lessdot\gamma}
     \ip{s_{\lambda/\zeta}}{s_{\mu/\zeta}},\qquad
 A_\kappa=\ip{s_{\lambda/\gamma}}{s_{\mu/\gamma}}.
\]
Subtracting cancels exactly the distinguished $\rho=\gamma$ term
and proves \eqref{eq:near-boundary-cancellation}.
There are at most $n$ removable corners and at most $n+1$ addable
corners, so the total number of terms is $O(n)$. The degrees in every scalar product agree, equal to $\kappa+1$ in the first sum and $\kappa$ in the second. All outer partitions have size $n$. Lemma~\ref{lem:skew-inner-LR}
therefore applies to every term. The coefficient is positive exactly
when at least one of these polynomially many nonnegative LR coefficients
is positive.
\end{proof}

The corner hypothesis is a directly checkable sufficient condition for
this cancellation, not an automatic property of the intersection.
For example, $\lambda=(2,2,2)$ and $\mu=(3,3)$ have
$\gamma=(2,2)$, whose only removable corner is removable from neither
outer diagram; here $\kappa=2$ and $\kappa+1=n/2=3$.
Thus the general prescribed-index problem remains unresolved by these
arguments for $k>\kappa$, including the remaining instances with $k=\kappa+1$.

\subsection{Existence without a prescribed second row}

There is a weaker existence question which does reduce to ordinary LR
positivity.

\begin{proposition}[Some two-row constituent]\label{prop:any-two-row-P}
Given unary partitions $\lambda,\mu\vdash n$, one can decide in polynomial
time whether
\[
 g(\lambda,\mu,(n-j,j))>0
 \quad\text{for some }0\le j\le\lfloor n/2\rfloor.
\]
\end{proposition}
\begin{proof}
The case $n=0$ is immediate, so assume $n>0$.
Choose $r=n$, $D=(r^b)$ and
$\Lambda=(3r-\mu_b,\ldots,3r-\mu_1,\lambda)$.
Proposition~\ref{prop:K-one} and Corollary~\ref{cor:transpose-bridge},
together with conjugation of all Schur shapes, give
\[
 F_{\lambda,\mu}(1)=[s_\Lambda]s_D^3.
\]
Set
\[
 \Omega=((3r)^b,(2r)^b,r^b),\qquad
 \delta=((2r)^b,r^b).
\]
The skew diagram $\Omega/\delta$ consists of three copies of $D$ in
disjoint rows and columns. Therefore
\[
 F_{\lambda,\mu}(1)
 =[s_\Lambda]s_{\Omega/\delta}
 =c^\Omega_{\delta,\Lambda}.
\]
The constructed partitions have unary size $O(n^2)$.
Ordinary LR positivity is decidable in polynomial time \cite{BI13}.
Finally,
\[
 F_{\lambda,\mu}(1)=
 \sum_{j=0}^{\lfloor n/2\rfloor}
 (n-2j+1)g(\lambda,\mu,(n-j,j)),
\]
so the LR coefficient is positive exactly when such a constituent exists.
\end{proof}

\begin{remark}[A prescribed index is a stricter question]
For $k\le n/2$, $A_k=[q^k]F_{\lambda,\mu}(q)
=\sum_{j\le k}g(\lambda,\mu,(n-j,j))$.
Deciding $A_k>0$, or finding its first nonzero index, would not decide
the strict increase $A_k>A_{k-1}$ at every later index.
For $\lambda=\mu=(2,2)$ the rectangular identity gives
$F(q)=1+q+2q^2+q^3+q^4$, and the two-row multiplicities at $k=0,1,2$
are $1,0,1$. Thus the required Schur support can have holes.
\end{remark}

\section{Counting forests in small space}\label{sec:logspace}

Throughout this section the partition parts and $k$ are written in unary.
For valid inputs with $\lambda,\mu\vdash n$, the input length is
$\Theta(n)$, up to the harmless choice of separators.  We write
$\sharpTISP(t(n),s(n))$ for functions counting the accepting computation
paths of nondeterministic machines with time bound $t(n)$ and work-space
bound $s(n)$.  In particular, $\sharpL$ uses logarithmic work space and
polynomial time.  A machine may reread its input.  Its nondeterministic
choices, however, are not available afterwards unless they have been
stored in its work space.  Equivalently, a counting verifier has a
\emph{read-once, left-to-right} witness tape.  This distinction is central
to the comparison below; see Guti\'errez--Ikenmeyer--Panova
\cite[\S\S2.2--2.5]{GIP26}.

\begin{externaltheorem}[Guti\'errez--Ikenmeyer--Panova]\label{thm:gip-input}
For $u,p\ge1$ and $0\le r\le up/2$, put
\[
 \mathsf H(u,p;r)
 =[s_{(up-r,r)}]h_u[h_p](x,y).
\]
As a function of unary $u,p,r$, this belongs to
\[
 \sharpTISP\bigl(\operatorname{poly}(M),\log^2(2+M)\bigr)
 \cap\GapL,
 \qquad M=u+p+r.
\]
More generally, their Theorem~1.1 gives the same two containments for
$[s_{(|\alpha|p-r,r)}]s_\alpha[h_p](x,y)$ when the length of the outer
partition $\alpha$ is bounded by a fixed constant and all inputs are
unary, with $M$ then denoting the corresponding input length.
\end{externaltheorem}

The first assertion is \cite[Theorem~6.3]{GIP26}.  Its positive
counting bound uses small KOH witnesses, checked in polynomial time and
$O(\log^2 M)$ work space by their Propositions~6.18--6.19.
Membership of these Hermite coefficients in $\sharpL$ is posed as a question in \cite[Question~6.4]{GIP26}.
For general two-row-output plethysm the
positive argument streams a Kirillov--Reshetikhin configuration and
invokes the Hermite verifier on successive Gaussian factors
\cite[Theorem~6.28 and proof of Theorem~1.1]{GIP26}.  The configuration
requires a number of counters proportional to the outer partition's
length.  The bounded-length hypothesis is therefore relevant to that
direct streaming argument; compare \cite[Question~6.29]{GIP26}.

\subsection{A counting machine with row-dependent space}

\begin{theorem}[Space bound from streamed configurations]\label{thm:streamed-counting}
Let $a=\ell(\lambda)$ and $b=\ell(\mu)$. There is a nondeterministic machine with exactly $g(\lambda,\mu,(n-k,k))$ accepting paths, polynomial running time in $n$, and work-space bound
\begin{equation}\label{eq:streamed-space}
 O\bigl((a+b)\log(2+n)+\log^2(2+n)\bigr).
\end{equation}
Consequently, when $a+b=O(\log(2+n))$, the unary counting function belongs to
\[
 \sharpTISP\bigl(\operatorname{poly}(n),\log^2(2+n)\bigr).
\]
\end{theorem}
\begin{proof}
Reject invalid inputs and handle $n=0$ separately. By symmetry assume $a\le b$. Put $L=a+b-1$ and write
\[
 c_j^i=(\nu^i)'_j,\qquad Q_j^i=\sum_{t\le j}c_t^i,
 \qquad 1\le i\le L,\quad1\le j\le n.
\]
The machine guesses the vectors $c_j=(c_j^1,\ldots,c_j^L)$ in increasing order of $j$. It retains only $c_j,c_{j+1}$ and $Q_j$, with zero boundary coordinates and $c_{n+1}=0$. Proposition~\ref{prop:configuration-height} permits the height bound $c_j^i\le b$. The conditions
\[
 0\le c_{j+1}^i\le c_j^i\le b,\qquad Q_j^i\le n_i,
 \qquad Q_n^i=n_i
\]
verify that the guessed columns form partitions of the required sizes. The values $n_i$ can be recomputed by scanning the unary input.
Every guessed integer, here and below, uses a prescribed fixed-width binary block; out-of-range codes are rejected. The terminal zero column is supplied deterministically. Thus no choice of encoding multiplies the number of paths.

At column $j$, compute
\begin{equation}\label{eq:streamed-vacancy}
 u_{ij}=c_j^i-c_{j+1}^i,\qquad
 p_{ij}=Q_j^{i-1}-2Q_j^i+Q_j^{i+1}+3j\one_{i=b}.
\end{equation}
Check $p_{ij}\ge0$ whenever $u_{ij}>0$. Process all positive-area factors in increasing order of $i$, then add $c_{j+1}$ to $Q_j$ and advance the column. This processes the factors column by column, which differs from the order in Definition~\ref{def:global-forest}. The count does not depend on the order, since the factors $h_{d_i}(x,y)$ commute.

Maintain the running area $\sum up$ and reject before processing a factor if its inclusion would make this sum exceed $n$. In particular, every local call has $up\le n$, including on branches that will later fail a configuration check. For a factor of sides $(u,p)$, use the two-variable Schur expansion
\begin{equation}\label{eq:streamed-product}
 h_u[h_p](x,y)=\sum_{r=0}^{\lfloor up/2\rfloor}
 \mathsf H(u,p;r)(xy)^r h_{up-2r}(x,y).
\end{equation}
Guess $r$, run the machine of External Theorem~\ref{thm:gip-input}, and reject if that local branch rejects. Its unary input is simulated from the stored parameters $u,p,r$ using a position counter; since $up\le n$, this input has length $O(n)$. Maintain a counter $H$, initially zero. On an accepting local branch put $d=up-2r$, guess
\[
 0\le z\le\min(H,d),\qquad H\leftarrow H+d-2z.
\]
At the end accept exactly when $H=n-2k$.

Each configuration has a unique column encoding. For fixed $r$ the local machine contributes exactly $\mathsf H(u,p;r)$ paths, and the choices of $z$ are the binary Pieri rule. Multiplying the local path counts and summing the choices gives the Schur coefficient in the homogeneous configuration identity. Every term has degree $n$. Hence its final $SL_2$ weight $H=n-2k$ determines its determinant twist and selects exactly $s_{(n-k,k)}$. The configuration shift and the sum of determinant exponents need not be stored. This proves the required accepting-path count.

The vectors use $O(L\log(2+n))$ bits. All local counters and the local counting machine use $O(\log^2(2+n))$ additional bits. Reject also if $H>n$; neither this check nor the running-area bound excludes a valid branch. There are $Ln$ candidate factors, each local procedure has polynomial running time, and every integer remains polynomially bounded. This proves the time and space bounds even on rejecting branches.
\end{proof}

\begin{remark}[Comparison with the GIP construction]\label{rem:gip-comparison}
The configuration stream is the same principle as in the proof of \cite[Theorem~1.1]{GIP26}: maintain adjacent columns and their partial sums, then process one Gaussian at a time. The cited GIP Hermite machine gives the bound
\[
 O\bigl((a+b)\log(2+n)+\log^2(2+n)\bigr).
\]
\end{remark}

\subsection{Why unrestricted \texorpdfstring{$\sharpL$}{\#L} membership is a stronger claim}

A log-space verifier with two-way access to an entire polynomial-length certificate is not a nondeterministic log-space counting machine, since the latter cannot reread a past nondeterministic choice unless it stored it. In fact, counting polynomial-length witnesses of arbitrary log-space relations with two-way witness access gives all of $\sharpP$. To see this, append the uniquely determined computation tableau of a polynomial-time verifier to its witness, and check local transitions with logarithmic-space counters. Our space bounds use actual nondeterministic workspace, or equivalently a one-way witness tape.

For arbitrary row counts, the configuration vectors in Theorem~\ref{thm:streamed-counting} need $O((a+b)\log n)$ space. The theorem does not put the unrestricted sum in $\sharpL$ or $\GapL$. Since $\sharpL\subseteq\FP$ and $\GapL\subseteq\FP$, either unrestricted containment, together with Corollary~\ref{cor:counting-complete}, would imply $\sharpP\subseteq\FP$. In particular it would imply $\PP=\NP$ and collapse the polynomial hierarchy. The parameter-dependent bound makes no such assertion.

\section{Representation-theoretic meaning}\label{sec:rep_theory}

The common-center identity has a direct meaning in rank one. For a
two-dimensional complex vector space $V$, set
\[
 M_{\lambda,\mu}(V)
 =\operatorname{Hom}_{S_n}\bigl([\lambda]\otimes[\mu],V^{\otimes n}\bigr),
\]
where $[\rho]$ denotes the irreducible $S_n$-module indexed by $\rho$.
The commuting actions on $V^{\otimes n}$ give
\[
 M_{\lambda,\mu}(V)
 \cong\bigoplus_{\substack{\tau\vdash n\\\ell(\tau)\le2}}
       \bigl(S_\tau V\bigr)^{\oplus g(\lambda,\mu,\tau)}
\]
by Schur--Weyl duality; see \cite[Ch.~I, \S7 and Appendix~A]{Mac95}.
Its character is therefore $(s_\lambda*s_\mu)(x,y)$.

\begin{proposition}[The representation attached to a forest]\label{prop:forest-module}
There is an isomorphism of polynomial $\mathrm{GL}(V)$-modules
\[
 M_{\lambda,\mu}(V)
 \cong\bigoplus_{F\in\F(\lambda,\mu)}
       (\det V)^{r_F}\otimes
       \bigotimes_{i=1}^{t(F)}\operatorname{Sym}^{d_i(F)}V.
\]
The multiplicity of $S_{(n-k,k)}V$ in the summand indexed by $F$ is
the number of admissible $k$-markings of $F$.
\end{proposition}
\begin{proof}
The character of the displayed summand is
$(xy)^{r_F}\prod_i h_{d_i(F)}(x,y)$. Theorem~\ref{thm:forest-identity}
identifies the sum of these characters with that of $M_{\lambda,\mu}(V)$.
Finite-dimensional polynomial representations of $\mathrm{GL}_2$
over $\mathbb C$ are semisimple and determined by their characters,
which proves the existence of the isomorphism. Repeated
Clebsch--Gordan, in the form proved in Lemma~\ref{lem:binary-pieri},
gives exactly the markings.
\end{proof}

\par\medskip\noindent{%
\emph{A Springer interpretation.}
Let $M_F(V)$ denote the summand indexed by $F$ in
Proposition~\ref{prop:forest-module}. Put $D=\sum_i d_i=n-2r_F$
and $S_{\mathbf d}=S_{d_1}\times\cdots\times S_{d_t}$.
Since $M_F(V)\cong(\det V)^{r_F}\otimes(V^{\otimes D})^{S_{\mathbf d}}$,
Schur--Weyl duality gives, for $j=k-r_F$ with $0\le j\le\lfloor D/2\rfloor$,
\[
 \operatorname{Hom}_{\mathrm{GL}(V)}(S_{(n-k,k)}V,M_F(V))
 \cong [(D-j,j)]^{S_{\mathbf d}}.
\]

Let $N$ be nilpotent of Jordan type
$(\lceil D/2\rceil,\lfloor D/2\rfloor)$. The fiber over $N$ of the partial resolution of the nilpotent cone
for block sizes $\mathbf d$ is the variety of $N$-stable flags
\[
 Y_F=\{0=L_0\subset\cdots\subset L_t=\mathbb C^D:
       \dim(L_i/L_{i-1})=d_i,\quad NL_i\subseteq L_i\}.
\]
For $D=0$ take $Y_F$ to be a point. By Borho--MacPherson
\cite[Cor.~2.8]{BM83} and duality, $H_{2j}(Y_F;\mathbb C)$ is
isomorphic to the $S_{\mathbf d}$-invariants in the homology
of the complete Springer fiber in degree $2j$, hence to
$[(D-j,j)]^{S_{\mathbf d}}$ by \cite[Prop.~4.6]{Rus11}. Thus
\[
 \sum_{k=0}^{\lfloor n/2\rfloor}g(\lambda,\mu,(n-k,k))q^k
 =\sum_{F\in\F(\lambda,\mu)}q^{r_F}
    \sum_{j\ge0}\dim H_{2j}(Y_F;\mathbb C)\,q^j .
\]

The matchings in Corollary~\ref{cor:forest-tableaux} index a basis
of this multiplicity space. To obtain Russell's standard diagrams,
leave the leftmost ray unpaired if $D$ is odd and pair the remaining
rays consecutively by dotted cups, keeping the original cups undotted
\cite[Lemma~4.7 and Cor.~4.8]{Rus11}. In Russell's matching module, exchanging the endpoints of an undotted
cup acts on that diagram by $-1$ \cite[Definition~5.4 and Theorem~5.9, pp.~247--249]{Rus11}.
Averaging over $S_{\mathbf d}$ therefore kills every diagram with
an undotted cup inside a block. The remaining averages span the
invariants and form a basis, since their number is
$K_{(D-j,j),\mathbf d}$ by Corollary~\ref{cor:forest-tableaux} and this is the dimension
of the invariant space by Young's rule.

Proposition~\ref{prop:forest-module} follows by comparison of characters.
It would be interesting to construct an explicit intertwiner identifying
these diagram labels with a highest-weight basis of $M_{\lambda,\mu}(V)$
compatible with the KSS correspondence.
}\par

The two-variable restriction cannot simply be removed. For example,
the power-sum definition of the internal product gives the
symmetric-function identity
\[
 s_{21}*s_{21}=h_1h_2+e_3.
\]
Here $s_{21}=(p_1^3-p_3)/3$, so its internal square is
$(2p_1^3+p_3)/3$, which is also $h_1h_2+e_3$. In two variables $e_3$
vanishes, leaving the positive product $h_1h_2$. In three variables
the missing term is $x_1x_2x_3$. Thus a two-variable forest identity
does not determine the higher-row Schur coefficients. A higher-rank
rule would require additional data and compatible highest-weight
conditions, beyond the single sequence of Clebsch--Gordan labels.

\section{Additional remarks}\label{sec:additional}

The centered configuration identity~\eqref{eq:centered-kirillov} is proved here through the rectangular correspondence and its grading. 
The Vandermonde calculation in
Section~\ref{sec:rectangular-identity} is independent of the fermionic
theorem. Appendix~\ref{app:kss-special-grading} supplies the needed
grading directly, while Appendix~\ref{app:kss} proves the ungraded
rectangular correspondence. It would still be useful to find a proof
of the admissible configuration sum~\eqref{eq:centered-kirillov}
using symmetric functions alone, without this tableau correspondence.
Such a proof must explain why inadmissible configurations contribute
nothing. The present local grading calculation also raises the question
of how far the special-shape hypothesis can be weakened before strings
longer than the auxiliary rectangle height require a different statistic.

Theorem~\ref{thm:full-positivity-constraints} gives a complete
existential characterization by \textup{(P1)--(P5)}.
For at least three nonconstant Gaussian factors the support conditions
reduce to
\[
 E\le n+k,\qquad E+M\le2n-k,
\]
in addition to the integral partition-size and vacancy constraints.
The zero-, one-, and two-factor cases retain the explicitly listed
support conditions. A discrete optimization or integral-flow
description deciding their joint feasibility would give a
polynomial-time positivity algorithm. The fractional false positive
in Example~\ref{ex:positive-fractional-obstruction} rules out the
immediate real relaxation.

The boundary result and the cancellation at $k=\kappa+1$ suggest seeking
further algebraic cancellations before addressing arbitrary $k$.
Theorem~\ref{thm:near-boundary-cancellation} requires an isolated box
in one skew shape. When this condition fails, the same multiplication
by $s_1$ introduces additional terms, and the proof no longer gives
a nonnegative difference. A reduction proving $\NP$-hardness must
therefore encode harder decision instances than the LR and
contingency-table families used here. On the other hand, proving
positivity in $\coNP$ requires short certificates for all vanishing
instances, including saturation holes.

Theorem~\ref{thm:streamed-counting} retains one set of column counters
for each configuration site. Reducing this dependence while
preserving read-once counting is a separate problem.
An unrestricted $\sharpL$ or $\GapL$ algorithm would imply
$\sharpP\subseteq\FP$ by Corollary~\ref{cor:counting-complete}.
The possibility of a polynomial-time nondeterministic counting
algorithm using $O(\log^2 n)$ space for arbitrary row counts is not
settled by the present construction.

\appendix

\section{Proofs of the symmetric-function identities}
\label{app:symmetric-proofs}

This appendix gives the elementary proofs of the identities recorded in Section~\ref{sec:preliminaries}, with the conventions used throughout the paper. The identities themselves are classical; their attributions are given where they are stated.

\subsection{Proof of Lemma~\ref{lem:cauchy-coproduct}}
\begin{proof}
Take first $d$ variables in each alphabet. Cauchy's determinant evaluation is
\[
 \det\bigl((1-x_i y_j)^{-1}\bigr)_{i,j=1}^d
   =\frac{\Delta_d(X)\Delta_d(Y)}{\prod_{i,j}(1-x_i y_j)}.
\]
For completeness, multiply the determinant by the denominator. The result is alternating in each alphabet and has degree at most $d-1$ in each individual variable, so it is a constant times $\Delta_d(X)\Delta_d(Y)$. The terms of least total $X$-degree in the determinant come from the distinct exponents $0,1,\ldots,d-1$; they give $\Delta_d(X)\Delta_d(Y)$, and determine the constant to be one. Expanding each matrix entry as a geometric series and applying the determinant expansion gives
\[
 \det\bigl((1-x_i y_j)^{-1}\bigr)
 =\sum_{r_1>\cdots>r_d\ge0}\A_r(X)\A_r(Y).
\]
Every decreasing $r$ is uniquely $\rho+\delta_d$. Division by the two Vandermondes proves \eqref{eq:cauchy-background}; stability gives the identity for arbitrary alphabets.

Write the left side of \eqref{eq:cauchy-background} as $C(X,Y)$. Its logarithm is $\sum_{r\ge1}p_r[X]p_r[Y]/r$, so
\[
 C(X,Y)=\sum_\rho z_\rho^{-1}p_\rho[X]p_\rho[Y].
\]
Comparison with its Schur expansion proves Schur orthonormality for the stated Hall product. Now expand
\[
 C(X+Y,Z)=C(X,Z)C(Y,Z)
\]
in the Schur basis in $Z$. The coefficient of $s_\rho[Z]$ gives the first equality in \eqref{eq:coproduct-background}. Equivalently, define $s_{\rho/\alpha}$ as the adjoint of multiplication by $s_\alpha$ applied to $s_\rho$. Orthonormality gives \eqref{eq:skew-adjoint-background}, and substitution yields the remaining coproduct identity. These are the usual skew Schur functions; their semistandard-tableau description implies the stated containment condition.
\end{proof}

\subsection{Proof of Lemma~\ref{lem:vandermonde}}
\begin{proof}
Expand $f$ in Schur polynomials and apply \eqref{eq:bialternant-background}. The exponent vector $\rho+\delta_d$ is strictly decreasing, so its monomial occurs with coefficient one in its own alternant and in no other alternant indexed by a partition. This proves the first assertion.

For the second, write $f(X)=\sum_v f_vX^v$ and expand the determinant. The left side is
\[
 \sum_{\sigma\in S_d}\sgn(\sigma)f_{\sigma a-b}
 =\sum_{\sigma\in S_d}\sgn(\sigma)f_{a-\sigma^{-1}b},
\]
because symmetry makes the coefficients invariant under coordinate permutations. Replacing $\sigma$ by $\sigma^{-1}$ gives the right side. The same argument applies to every coefficient of the additional formal variable.
\end{proof}

\subsection{Proof of Lemma~\ref{lem:F}}
\begin{proof}
The power-sum formula \eqref{eq:internal-power-sums} gives
\begin{equation}
 (s_\lambda*s_\mu)[Z]
       =\ip{s_\lambda[ZX]}{s_\mu[X]}_X.
\end{equation}
Indeed, for $p_\rho,p_\sigma$ the right side equals
$p_\rho[Z]\ip{p_\rho[X]}{p_\sigma[X]}_X$,
and bilinearity proves the identity. Take $Z=1+q$, so $ZX=X+qX$. Equation~\eqref{eq:coproduct-background} gives
\[
 s_\lambda[X+qX]=
 \sum_{\alpha,\beta}q^{|\beta|}c^\lambda_{\alpha,\beta}
                           s_\alpha[X]s_\beta[X].
\]
Pairing with $s_\mu$ proves \eqref{eq:F-LR}.

Schur functions of length greater than two vanish in two variables. For $0\le j\le\lfloor n/2\rfloor$, the two-variable bialternant gives
\[
 s_{(n-j,j)}(1,q)=q^j(1+q+\cdots+q^{n-2j}),
\]
and hence
\[
 (1-q)s_{(n-j,j)}(1,q)=q^j-q^{n-j+1}.
\]
The second exponent exceeds $n/2$. Taking $[q^k]$ in the Kronecker expansion therefore proves \eqref{eq:F-difference}.
\end{proof}

\subsection{Proof of Lemma~\ref{lem:rotation}}
\begin{proof}
Use the semistandard-tableau definition of skew Schur functions, as in \cite[Ch.~I, (5.12)]{Mac95}. In an alphabet $1,\ldots,M$, rotate a tableau and replace each entry $i$ by $M+1-i$. Rows are again weakly increasing and columns strictly increasing. The weight is obtained by reversing the variables. Since the skew Schur polynomial is symmetric, the generating function is unchanged. Stability proves the identity of symmetric functions. For components with disjoint rows and columns, all semistandard conditions are internal to one component, so their generating functions multiply.
\end{proof}

\subsection{Proof of Lemma~\ref{lem:one-box-pieri}}
\begin{proof}
Work in $d>\ell(\eta)$ variables. Multiplication of an alternant
$\A_v$ by $x_1+\cdots+x_d$ gives
$\sum_{j=1}^d\A_{v+\varepsilon_j}$, by expanding its determinant
and recording which exponent is increased. Take $v=\eta+\delta_d$.
Whenever increasing the $j$th part does not give a partition, two
alternant exponents agree and that term is zero. Every other term
corresponds to adding one box to $\eta$, with coefficient one.
Divide by $\Delta_d$ and use stability. The adjoint assertion follows
from $(s_1s_\eta)^\perp=s_1^\perp s_\eta^\perp$ and
$s_{\mu/\eta}=s_\eta^\perp s_\mu$.
\end{proof}

\subsection{Proof of Lemma~\ref{lem:binary-pieri}}
\begin{proof}
For $0\le r\le a+b$, the coefficient of $x^{a+b-r}y^r$ on the left counts the pairs $(i,j)$ with $0\le i\le a$, $0\le j\le b$, and $i+j=r$. Their number is
\[
 1+\min(a,b,r,a+b-r).
\]
On the right, the same coefficient counts the integers
$0\le z\le\min(a,b,r,a+b-r)$. Coefficients outside this range vanish on both sides.
\end{proof}

\subsection{Proof of Lemma~\ref{lem:gaussian-box}}
\begin{proof}
Let $C(u,p)$ denote the sum on the right. It is one if $u=0$ or $p=0$.
The terms with $J_u=0$ contribute $C(u-1,p)$. For the remaining terms,
subtracting one from each of the $u$ parts gives $q^u C(u,p-1)$. Hence
\[
 C(u,p)=C(u-1,p)+q^uC(u,p-1).
\]
The product defining the Gaussian polynomial satisfies this recurrence and
these boundary conditions, as follows by putting the two terms over a
common denominator. Induction proves~\eqref{eq:gaussian-box}. The map
\[
 (J_1,\ldots,J_u)\longmapsto(p-J_u,\ldots,p-J_1)
\]
replaces the size of a partition by $up-|J|$. This proves symmetry. The
empty and full rectangles give the constant and leading coefficients.
\end{proof}

\section{The tableau and monomial definitions in the required cases}
\label{app:tableau-comparison}

We prove the tableau assertions used in
Section~\ref{sec:rectangular-identity}. The first argument is ordinary
rectangle complementation. The second uses Greene's theorem on row
insertion \cite{Gre74}. Together with the independent monomial
calculation in the main text, they prove $K=\widehat K$ for two equal
rectangles and for all the three-rectangle shapes in
Theorem~\ref{thm:three-rectangle}. They do not assume Shimozono's
general equivalence theorem or the KSS fermionic identity.

\subsection{Two equal rectangles}

\begin{proof}[Tableau proof of Lemma~\ref{lem:two-rectangles}]
Suppose $c^\Omega_{E,E}>0$. The rectification version of the LR rule
gives a tableau in $\operatorname{LRT}(\Omega;E,E)$ on $2h$ letters.
Its restriction to the smallest $h$ letters is a straight tableau
whose insertion tableau is $Y_1$; hence it is exactly $Y_1$ in the
upper-left rectangle $E$. All other cells contain letters of $A_2$.
In particular column $w+1$ has at most $h$ cells, by column
strictness. Thus
\[
 \Omega_h\ge w,\qquad \Omega_{h+1}\le w,
 \qquad \ell(\Omega)\le2h.
\]
Put
\[
 \theta=(\Omega_1-w,\ldots,\Omega_h-w),\qquad
 \tau=(\Omega_{h+1},\ldots,\Omega_{2h}).
\]
The diagram $\Omega/E$ is the disjoint union of $\theta$ and $\tau$,
in disjoint rows and columns. Skew adjunction and
Lemma~\ref{lem:rotation} give
\[
 c^\Omega_{E,E}=\ip{s_\theta s_\tau}{s_E}=c^E_{\theta,\tau}.
\]
Nonvanishing forces $\theta\subseteq E$. Rotating $E/\theta$
through $180^\circ$ gives the straight partition
\[
 \theta^c=(w-\theta_h,\ldots,w-\theta_1).
\]
Consequently
\[
 c^E_{\theta,\tau}
 =\ip{s_{E/\theta}}{s_\tau}
 =\ip{s_{\theta^c}}{s_\tau}=\delta_{\theta^c,\tau}.
\]
Conversely, every $\theta\subseteq E$ and $\tau=\theta^c$ give
coefficient one by the same equalities. This proves the stated
multiplicity-free Schur product and uniqueness of its permissible
tableau in each shape $\Omega_\theta$. That tableau has exactly
$|\theta|$ cells to the right of column $w$. Since its charge is
$d_1$, its contribution to $K$ is $q^{|\theta|}$.
\end{proof}

This uniqueness also explains the simplification of generalized
charge for equal rectangles. In the switching construction of
\cite[\S2.5]{Shi01}, the adjacent-block subword is replaced by a word
with the same RSK recording tableau and the prescribed insertion
tableau for the switched rectangles. When the rectangles are equal,
the multiplicity-free assertion above makes this insertion tableau
unique and unchanged. Invertibility of RSK therefore makes the
subword unchanged. Every adjacent switch, and hence every permutation
of equal rectangles, fixes the original word. The averaged statistic
of \cite[\S2.6, (2.1)]{Shi01} is consequently
$\sum_i(N-i)d_i$, as stated in~\eqref{eq:tableau-K}.

\subsection{The charge of a three-block tableau}

For a word $u$, write $G_h(u)$ for the maximum number of positions
covered by a union of $h$ pairwise disjoint weakly increasing
subsequences. Greene's theorem \cite{Gre74} says that if
$\sigma=\operatorname{shape}(\operatorname{Ins}(u))$, then
\begin{equation}\label{eq:greene-row-invariant}
 G_h(u)=\sigma_1+\cdots+\sigma_h.
\end{equation}
Here disjointness concerns positions, so repeated letters cause no
ambiguity. For $h=1$ this is Schensted's longest-subsequence statement.
We use the theorem with the row-word convention fixed in
Definition~\ref{def:tableau-K}.

\begin{lemma}[Three-block charge]\label{lem:three-block-charge}
For the shapes and assumptions of Theorem~\ref{thm:three-rectangle},
every $T\in\operatorname{LRT}(\Gamma;E^3)$ satisfies
\begin{equation}\label{eq:three-block-charge}
 d_1(T)+d_2(T)=n,
 \qquad c_{E^3}(T)=n+d_1(T).
\end{equation}
In particular this lemma only requires
$\ell(P),\ell(Q)\le h$ and $Q_1\le w$; the stronger condition
$h\ge n$ is needed later for our local KSS grading proof.
\end{lemma}
\begin{proof}
The first alphabet block fills the upper-left rectangle $E$.
After it is erased, the remaining skew diagram is
$\Gamma/E=P\sqcup B$, with $P$ above and strictly to the right of
$B$. Both restrictions of $T$ are straight semistandard tableaux.
Let their row words be $p$ and $b$, respectively. The remaining word
is therefore $u=bp$.

Write $d=d_1(T)$. The first two alphabet blocks form a straight
tableau. All its cells to the right of column $w$ are the $A_2$
cells in $P$, so there are exactly $d$ such cells. The other $n-d$
cells of $P$ have letters in $A_3$.

Erase these $n-d$ positions from $u$, leaving
$v=b(p|_{A_2})$. Every weakly increasing subsequence of $v$ has
length at most $w$. Indeed, one that stays within $b$ has this
bound because $B$ has width $w$ and $b$ inserts to its straight
tableau. A subsequence entering the suffix $p|_{A_2}$ can use no
$A_3$ letter in $b$, since all $A_3$ letters exceed all $A_2$
letters. It is then a subsequence of the full $A_2$ word, which
inserts to $Y_2$ and also has longest weakly increasing subsequence of
length $w$. Restoring the erased positions to a union of $h$
disjoint subsequences adds at most $n-d$ positions. Hence
\begin{equation}\label{eq:greene-upper-bound}
 G_h(u)\le hw+n-d.
\end{equation}

For the reverse inequality, for each $i=1,\ldots,h$ take all
occurrences of the letter $h+i$ in $B$, followed by the entire
$i$th row of $P$ (an empty row is allowed). These are weakly increasing
subsequences of $bp$. The entries in row $i$ of $P$ are at least
$h+i$, because $P$ is straight, its alphabet begins at $h+1$, and
its columns are strict. The $h$ subsequences are disjoint. They
cover all $hw-d$ occurrences of $A_2$ in $B$ and all $n$ cells of
$P$. Thus
\begin{equation}\label{eq:greene-lower-bound}
 G_h(u)\ge hw-d+n.
\end{equation}
Together these bounds determine $G_h(u)$ exactly.

Let $\sigma$ be the insertion shape of $u$. Restriction of
Knuth-equivalent words to an interval of the alphabet preserves Knuth
equivalence, as one checks directly on the Knuth relations. Rectifying
the last two alphabet blocks therefore preserves their rectangular LR
conditions, so
$\sigma=\Omega_\eta$ for some $\eta\subseteq E$, by the two-block
lemma. In particular all its cells to the right of column $w$ lie
in its first $h$ rows, and these rows contain the rectangle $E$.
Using~\eqref{eq:greene-row-invariant},
\[
 d_2(T)=\sum_{i=1}^h\sigma_i-hw=G_h(u)-hw=n-d.
\]
Finally $c_{E^3}(T)=2d_1(T)+d_2(T)=n+d_1(T)$.
\end{proof}

To be explicit about the dependence of the arguments: the two-block
tableau proof uses only ordinary LR theory and rectangle
complementation. The charge lemma uses that result and Greene's
theorem. Grouping tableaux by their first two blocks therefore gives,
independently of any algebraic definition,
\[
 K_{\Gamma;E^3}(q)
 =q^n\sum_{\theta\subseteq E}q^{|\theta|}
                           c^\Gamma_{\Omega_\theta,E}.
\]
Skew adjunction replaces the last coefficient by
$c^{\Omega_\theta}_{B,P}$. The separate Vandermonde calculation in
\eqref{eq:algebraic-three-to-two} gives exactly this polynomial for
$\widehat K$. This is the full comparison of the two definitions
needed by the paper.

\section{The rectangular correspondence of Kirillov--Schilling--Shimozono}
\label{app:kss}\label{sec:full-bijection}

We give the column-splitting proof of the ungraded rectangular
correspondence of Kirillov--Schilling--Shimozono
\cite[Definition--Proposition~4.1]{KSS02}. Its two operations are deletion
of a column entry and splitting off a column. We prove admissibility,
the inverse statements, and both image comparisons, including the
inequalities needed for surjectivity. The tableau background is the
ordinary Littlewood--Richardson rule.

\subsection{The tableau convention}

Let $R=(R_1,\ldots,R_L)$ be a sequence of rectangles. Divide
$\{1,\ldots,|R|\}$ into consecutive intervals $B_a$ of sizes $|R_a|$,
and let $Z_a$ be the standard tableau of shape $R_a$ filled down columns
with the letters in $B_a$. We use the column-standard form of the ordinary
Littlewood--Richardson rule. Thus $\operatorname{CLR}(\Lambda;R)$ is the
set of standard tableaux $T$ of shape $\Lambda$ such that the restriction
to $B_a$ rectifies to $Z_a$ for every $a$.

We recall its rectangular compatibility criterion. If two cells in $Z_a$
are adjacent vertically, their entries occur in $T$ in strictly increasing
row positions; if they are adjacent horizontally, their entries occur in
$T$ in strictly increasing column positions. These conditions are
equivalent to the rectification condition when the source shape is a
rectangle. This is ordinary Littlewood--Richardson background: the
standard-tableau and Schensted formulations are treated by
White~\cite{White81} and Remmel--Whitney~\cite{RW84}; the
column-standard rectangular convention used here is recorded
in~\cite[Remark~2.3]{KSS02}. We use this tableau fact as part of the LR
rule, independently of any map to rigged configurations. It immediately
implies that a letter in source column $s$ occurs in a tableau column
at least $s$.

Write $R_L=(w^h)$, where $w>1$, and set
\[
 R_0=(R_1,\ldots,R_{L-1},((w-1)^h)),\qquad
 \widehat R=(R_0,(1^h)).
\]
Splitting off the last source column defines an inclusion
\[
 \iota_R:\operatorname{CLR}(\Lambda;R)
               \hookrightarrow\operatorname{CLR}(\Lambda;\widehat R)
\]
which leaves the standard tableau unchanged. For
$T\in\operatorname{CLR}(\Lambda;\widehat R)$, let $c_i$ be the column
containing the $i$th entry of the last source column, counted from its top,
and let $d_i$ be the column containing the $i$th entry of the preceding
source column, for $1\le i\le h$. All the rectangular compatibility
conditions except those between these two source columns already hold.
Consequently
\begin{equation}\label{eq:full-tableau-split-image}
 T\in\operatorname{im}\iota_R
 \quad\Longleftrightarrow\quad d_i<c_i\quad(1\le i\le h).
\end{equation}
Here and below a source rectangle of width zero is omitted.

\subsection{Deletion of a column entry}\label{subsec:full-deletion}

We give the deletion argument underlying the ungraded rectangular
correspondence.  The construction is the one in
Kirillov--Schilling--Shimozono~\cite{KSS02}, but all the assertions about
admissibility, inverses, and images needed below are proved here.

Let $R=(R_1,\ldots,R_L)$, where $R_a=(w_a^{h_a})$, and let
$\Lambda\vdash\sum_a w_ah_a$.  For a sequence of partitions
$\boldsymbol\nu=(\nu^1,\nu^2,\ldots)$ put $\nu^0=\varnothing$.
The size conditions for the transposed data $(\Lambda';R')$ are
\begin{equation}\label{eq:full-general-sizes}
 |\nu^k|=\sum_{t>k}\Lambda'_t-
                \sum_a h_a\max(w_a-k,0),\qquad k\ge1.
\end{equation}
For each $k\ge1$, let $\xi^k$ be the partition consisting of the heights
$h_a$ of those rectangles for which $w_a=k$.  Write
\begin{equation}\label{eq:full-general-vacancies}
 P_k(j)=Q_j(\nu^{k-1})-2Q_j(\nu^k)+Q_j(\nu^{k+1})+Q_j(\xi^k),
 \qquad j\ge0,
\end{equation}
where $Q_j(\alpha)=\sum_t\min(j,\alpha_t)$.
A rigged configuration is admissible if $P_k(j)\ge0$ for all $k,j$,
and each part of length $j$ at site $k$ has an integer label between
$0$ and $P_k(j)$.  Equal parts with equal labels are indistinguishable.
A part is \emph{singular} when its label is $P_k(j)$.
We write $\operatorname{RC}(\Lambda';R')$ for this set.
The size conditions imply that all sufficiently late partitions are
empty.

\begin{lemma}[Vacancy numbers between occupied lengths]
\label{lem:full-vacancy-concavity}
For any sequence of partitions satisfying
\eqref{eq:full-general-sizes}, its vacancy numbers have the following
properties.
\begin{enumerate}
\item They are eventually constant as functions of $j$, with
\begin{equation}\label{eq:full-vacancy-tail}
 P_k(\infty):=\lim_{j\longrightarrow\infty}P_k(j)
                  =\Lambda'_k-\Lambda'_{k+1}.
\end{equation}
\item For every $j\ge1$,
\begin{equation}\label{eq:full-vacancy-second-difference}
 2P_k(j)-P_k(j-1)-P_k(j+1)
 =m_j(\nu^{k-1})-2m_j(\nu^k)+m_j(\nu^{k+1})+m_j(\xi^k).
\end{equation}
In particular, $P_k$ is a discrete concave sequence on any interval
containing no part length of $\nu^k$ in its interior.
\item To prove $P_k(j)\ge0$ for every $j$, it suffices to prove it at
the lengths occurring in $\nu^k$, provided $P_k(\infty)\ge0$.
\item Suppose $P_k(j)\ge0$ for all $j$, and
$m_j(\nu^k)=0$ for $a<j<b$.  If $P_k(t)=0$ for some
$a<t<b$, then $P_k(j)=0$ throughout $a\le j\le b$.
Here $b=\infty$ is allowed.  Also, if $a$ is the largest part of
$\nu^k$ (with $a=0$ for the empty partition) and
$P_k(\infty)=0$, then $P_k(j)=0$ for every $j\ge a$.
\end{enumerate}
Whenever $P_k$ is zero on $[a,b]$ and there are no parts of $\nu^k$
of lengths strictly between $a$ and $b$, there are no parts of
$\nu^{k-1}$, $\nu^{k+1}$, or $\xi^k$ of these lengths either.
\end{lemma}

\begin{proof}
For large $j$, replace every $Q_j(\alpha)$ by $|\alpha|$ in
\eqref{eq:full-general-vacancies}.  Substitution of
\eqref{eq:full-general-sizes} gives
\[
 |\nu^{k-1}|-2|\nu^k|+|\nu^{k+1}|
 =\Lambda'_k-\Lambda'_{k+1}-\sum_{a:w_a=k}h_a,
\]
which proves~\eqref{eq:full-vacancy-tail}; the same calculation at
$k=1$ uses $|\nu^0|=0$ and $|\Lambda|=\sum_aw_ah_a$.
The identity
$2Q_j(\alpha)-Q_{j-1}(\alpha)-Q_{j+1}(\alpha)=m_j(\alpha)$
proves~\eqref{eq:full-vacancy-second-difference}.

On an interval on which $m_j(\nu^k)=0$, the successive differences
$P_k(j)-P_k(j-1)$ are nonincreasing.  Consequently the values lie
above the chord joining any two endpoints.  Apply this observation
between consecutive occupied lengths, using $P_k(0)=0$ at the left
boundary.  Beyond the largest occupied length, use a sufficiently
large right endpoint at which $P_k$ has its eventual constant value.
This proves the third assertion.

If a nonnegative concave sequence is zero at an interior point, its
two endpoint values must be zero by the chord inequality.  Its
nonincreasing successive differences then force the whole interval
to be zero.  For an infinite interval, choose a finite right endpoint
beyond both the specified interior point and the point of eventual
constancy.  For the final assertion about a zero tail, the successive
differences to the right of the largest occupied length are
nonincreasing and eventually zero.  They are therefore nonnegative.
The values on that tail are nondecreasing, nonnegative, and
eventually zero, so they are all zero.  Finally, substitute a zero
interval into~\eqref{eq:full-vacancy-second-difference}.  Its remaining
terms are nonnegative multiplicities whose sum is zero.
\end{proof}

Suppose now that the last rectangle is a column $R_L=(1^h)$,
where $h\ge1$.  Let $\bar R$ be obtained by replacing this column by
$(1^{h-1})$, omitting it if $h=1$.  Starting with an admissible
rigged configuration $X=(\boldsymbol\nu,J)$, set $\ell_0=h$.
At site $k=1,2,\ldots$, select a singular part of smallest length
$\ell_k\ge\ell_{k-1}$.  Stop at the first site $r$ where no such
part exists, and put $\ell_k=\infty$ for $k\ge r$.
The stopping index is denoted by $\operatorname{rk}_R(X)=r$.
It exists because the configurations have finite support.
Shorten every selected part by one, discard a part that becomes
zero, and give each shortened part its new vacancy number as label.
Leave all other labels unchanged.  Denote the proposed result by
$\delta_R X=\bar X=(\bar{\boldsymbol\nu},\bar J)$.
Our interval conventions make every interval with two infinite
endpoints empty.

\begin{proposition}[Deletion, inverse, and image]
\label{prop:full-deletion}
The preceding algorithm is well-defined and gives an injection
\begin{equation}\label{eq:full-deletion-map}
 \delta_R:\operatorname{RC}(\Lambda';R')
 \longrightarrow
 \coprod_{\rho\lessdot\Lambda}
        \operatorname{RC}(\rho';\bar R').
\end{equation}
The output component is obtained by deleting the corner of $\Lambda$
in column $r=\operatorname{rk}_R(X)$.

If $h=1$, the map is a bijection onto the entire displayed union.
If $h>1$, an element $Y\in\operatorname{RC}(\rho';\bar R')$ belongs
to its image if and only if
\begin{equation}\label{eq:full-deletion-rank-image}
 \operatorname{rk}_{\bar R}(Y)\ge c,
 \qquad c=\text{the column of the cell }\Lambda/\rho.
\end{equation}

For an element of this image the inverse is explicit.  Set
$s_k=\infty$ for $k\ge c$.  In the order
$k=c-1,c-2,\ldots,1$, choose a singular part of greatest length
$s_k\le s_{k+1}$, setting $s_k=0$ if no such part exists.
Add one box to each chosen part, treating $s_k=0$ as a new part of
length one.  Give the enlarged parts their new vacancy numbers as
labels and leave all other labels unchanged.
\end{proposition}

\begin{proof}
We prove the assertions in five steps, including the admissibility
of both algorithms.

\smallskip\noindent
\emph{1. The vacancy change and the removed corner.}
Writing $\bar P_k(j)$ for the vacancy numbers after deletion gives
\begin{equation}\label{eq:full-vacancy-change}
 \bar P_k(j)-P_k(j)
 =-\mathbf1_{\ell_{k-1}\le j<\ell_k}
   +\mathbf1_{\ell_k\le j<\ell_{k+1}},
 \qquad k\ge1,\quad j\ge0.
\end{equation}
Indeed, shortening a part of length $\ell_k$ decreases $Q_j(\nu^k)$
by $\mathbf1_{j\ge\ell_k}$.  At site one, shortening the source
column from height $h$ to height $h-1$ decreases $Q_j(\xi^1)$
by $\mathbf1_{j\ge h}$; this is exactly the contribution accounted
for by $\ell_0=h$.

We first show that column $r$ is a removable corner.  Otherwise
$\Lambda'_r=\Lambda'_{r+1}$, so $P_r(\infty)=0$.
Let $a$ be the largest part of $\nu^r$, taking $a=0$ if
$\nu^r=\varnothing$.  Lemma~\ref{lem:full-vacancy-concavity}
gives $P_r(j)=0$ for $j\ge a$ and shows that every part of
$\nu^{r-1}$ and of $\xi^r$ has length at most $a$.
If $r>1$, the part selected at site $r-1$ therefore has
$\ell_{r-1}\le a$.  If $r=1$, the source partition $\xi^1$
contains the part $h=\ell_0$, so the same inequality holds.
In either case $a\ge\ell_{r-1}\ge1$.  A part of length $a$
exists in $\nu^r$ and is singular, since $P_r(a)=0$.
It was eligible for selection at site $r$, a contradiction.
Thus $\Lambda'_r>\Lambda'_{r+1}$.

Let $\rho$ be obtained by removing this corner.
For $k<r$ the algorithm decreases $|\nu^k|$ by one, and for
$k\ge r$ it does not change it.  These are precisely the changes
in $\sum_{t>k}\Lambda'_t$ when passing to $\rho$.
Changing the height of a width-one rectangle has no effect on the
source subtraction in~\eqref{eq:full-general-sizes} for $k\ge1$.
Consequently, the new partitions have the required sizes for
$(\rho';\bar R')$.

\smallskip\noindent
\emph{2. Admissibility of deletion.}
An unselected part keeps a nonnegative label.  The only interval
on which its vacancy number decreases is
$\ell_{k-1}\le j<\ell_k$.  There was no singular part of an
eligible length in this interval, by the minimal choice of
$\ell_k$.  Every unchanged label in it is therefore at most
$P_k(j)-1=\bar P_k(j)$.  All other unchanged labels remain
within their upper bounds as well.

It remains to verify the nonnegativity of the labels assigned to
shortened parts.  Such a part has positive length
$t=\ell_k-1$.  Equation~\eqref{eq:full-vacancy-change} shows that
its new vacancy number can be negative only if
\[
 \ell_{k-1}<\ell_k,\qquad P_k(\ell_k-1)=0.
\]
If a part of length $\ell_k-1$ was already present at site $k$,
it was singular and eligible, contradicting the choice of
$\ell_k$.  Otherwise let $p<\ell_k$ be the largest smaller
part length at that site, with $p=0$ when there is none.
There are no occupied lengths strictly between $p$ and $\ell_k$,
and the zero at $\ell_k-1$ is interior to that interval.
Lemma~\ref{lem:full-vacancy-concavity} makes $P_k$ zero
throughout $[p,\ell_k]$ and excludes parts of
$\nu^{k-1}$ and $\xi^k$ of lengths in $(p,\ell_k)$.
For $k>1$ apply this to the selected part of length
$\ell_{k-1}$ at site $k-1$; for $k=1$ apply it to the source
part $h=\ell_0$ in $\xi^1$.  In both cases
$\ell_{k-1}\le p$.  Hence $p>0$, and the part of length $p$
at site $k$ is singular and eligible.  This is again a
contradiction.

All newly assigned labels are therefore nonnegative.  Every
occupied length in the new configuration has a label in its
claimed interval, and hence a nonnegative vacancy number.
The target $\rho$ is a partition, so the eventual vacancy
numbers are nonnegative by~\eqref{eq:full-vacancy-tail}.
The support criterion in
Lemma~\ref{lem:full-vacancy-concavity} now proves nonnegativity
also at every unoccupied length.  This proves admissibility.

\smallskip\noindent
\emph{3. Necessity of the rank condition.}
Suppose $h>1$.  After deletion, each selected part at site
$k<r$ still has positive length $\ell_k-1$ and is singular.
Run the deletion selection again, this time starting with
$h-1$ for the last column of $\bar R$.
Its first threshold is $h-1=\ell_0-1$.  Inductively, its chosen
length at site $k<r$ is at most $\ell_k-1$, since the latter
singular part is eligible.  It therefore cannot stop before
site $r$.  This proves
$\operatorname{rk}_{\bar R}(\bar X)\ge r$.

\smallskip\noindent
\emph{4. Admissibility of the proposed inverse.}
Take $Y\in\operatorname{RC}(\rho';\bar R')$, where
$\rho\lessdot\Lambda$, and let $c$ be the column of
$\Lambda/\rho$.  If $h>1$, assume
\eqref{eq:full-deletion-rank-image}.
Choose the lengths $s_k$ as in the statement and put $s_0=h-1$.
We first check
\begin{equation}\label{eq:full-inverse-monotonicity}
 s_k\le s_{k+1}\quad(0\le k<c),\qquad
 s_k<\infty\quad(0\le k<c),\qquad s_c=\infty.
\end{equation}
All comparisons except $s_0\le s_1$ are part of the
construction.  For $h=1$ that comparison follows from $s_0=0$.
For $h>1$, run the deletion selection on $Y$ and denote its
lengths by $t_k$, with $t_0=h-1$.  The rank assumption says
that $t_k$ exists for all $k<c$.  Descending induction gives
$t_k\le s_k$: at the last such site $s_{c-1}$ is the longest
singular part, and at earlier sites $t_k\le t_{k+1}\le s_{k+1}$
makes the part of length $t_k$ eligible for the maximum choice.
Thus $h-1=t_0\le t_1\le s_1$.  If $c=1$, the same comparison
is simply $s_0\le s_1=\infty$ and there are no selected sites.

Use $P^Y_k$ and $P^+_k$ for the vacancies before and after
the proposed insertion.  Direct substitution gives
\begin{equation}\label{eq:full-inverse-vacancy-change}
 P^+_k(j)-P^Y_k(j)
  =\mathbf1_{s_{k-1}<j\le s_k}
   -\mathbf1_{s_k<j\le s_{k+1}}.
\end{equation}
This includes the source change at site one because
$s_0=h-1$.
The inserted boxes have the correct size changes for the
target $\Lambda$.  Every unchanged label remains nonnegative.
If its vacancy decreases, its length lies in
$(s_k,s_{k+1}]$, which contains no singular part by the
maximal choice of $s_k$.  Thus its old label is at most the
new vacancy number.

At a selected site $k<c$, the new part has length
$t=s_k+1$.  Its new vacancy can be negative only if
\begin{equation}\label{eq:full-inverse-forbidden-zero}
 s_k<s_{k+1},\qquad P^Y_k(s_k+1)=0.
\end{equation}
If a part of length $s_k+1$ already existed, it would be a
singular eligible part longer than $s_k$.  We may therefore
assume that no such part exists.  Let $p>s_k$ be the smallest
larger occupied length at site $k$, setting $p=\infty$ if
there is none.  The zero in
\eqref{eq:full-inverse-forbidden-zero} is interior to the
gap $(s_k,p)$.  Lemma~\ref{lem:full-vacancy-concavity} gives
\[
 P^Y_k(j)=0\quad(s_k\le j\le p)
\]
and excludes parts of $\nu^{k+1}$ of lengths in $(s_k,p)$.

If $k=c-1$ and $p<\infty$, the part of length $p$ is a
singular eligible part, contradicting maximality.
If $k=c-1$ and $p=\infty$, the zero tail implies
$\rho'_k=\rho'_{k+1}$.  But adding the prescribed cell in
column $c=k+1$ to $\rho$ gives the partition $\Lambda$,
which requires $\rho'_k>\rho'_{k+1}$.  This is a contradiction.
For $k<c-1$, the strict inequality in
\eqref{eq:full-inverse-forbidden-zero} makes $s_{k+1}$ a
positive, finite occupied length at site $k+1$.
If $p=\infty$, its existence contradicts the absence of
parts longer than $s_k$ at that site.
If $p<\infty$, the absence of intermediate lengths forces
$s_{k+1}\ge p$.  The singular part of length $p$ at site
$k$ is then eligible and again contradicts maximality.
Thus~\eqref{eq:full-inverse-forbidden-zero} is impossible.

Every new label is nonnegative.  As in step 2, all occupied
lengths consequently have nonnegative vacancies; the target
$\Lambda$ gives nonnegative eventual vacancies.  The support
criterion proves admissibility at all remaining lengths.

\smallskip\noindent
\emph{5. The algorithms are inverse.}
Start with $X$, delete, and retain the output component
specified by $r$.  The inverse chooses
\[
 s_k=\ell_k-1,\qquad 1\le k<r.
\]
To see this, use descending induction on $k$.
The shortened part of that length is singular, or is the
allowed zero-length choice.  Every larger candidate length
$j$ with $\ell_k\le j<\ell_{k+1}$ has had its vacancy
increased by one in~\eqref{eq:full-vacancy-change}, while
its label was unchanged.  Such a part cannot be singular.
This proves the claimed maximum choice at each site.
The inverse therefore restores exactly the deleted boxes
and the old labels.

Conversely, start with an admissible $Y$ satisfying the
stated image condition and perform the insertion.
In deletion from the resulting configuration, the lengths
chosen at sites $k<c$ are
$\ell_k=s_k+1$, with initial threshold
$\ell_0=h=s_0+1$.  Each enlarged part is singular.
Every possible shorter eligible length satisfies
$s_{k-1}<j\le s_k$; by
\eqref{eq:full-inverse-vacancy-change} its vacancy has
increased by one with unchanged label, so it is not singular.
At site $c$ every eligible length satisfies $j>s_{c-1}$
and has likewise had its vacancy increased by one.
There is therefore no eligible singular part, and deletion
stops exactly at $c$.  It removes all the inserted boxes
and restores $Y$ and its labels.

The two identities prove injectivity of deletion and
surjectivity onto exactly the asserted image.  When $h=1$
no rank condition was needed for insertion, so that image
is the whole disjoint union.
\end{proof}

\begin{lemma}[The matching tableau deletion condition]
\label{lem:full-tableau-deletion}
Use the columnwise labeling of each rectangle in a standard
rectangular Littlewood--Richardson tableau.  If the last
rectangle is a column of height $h$, deletion of the largest
letter is injective.  For fixed output shape
$\rho\lessdot\Lambda$, let $c$ be the column of
$\Lambda/\rho$.
If $h=1$ every compatible tableau of shape $\rho$ has a
preimage.  If $h>1$, it has a preimage exactly when
$c\le d$, where $d$ is the column of its largest letter.
\end{lemma}

\begin{proof}
Reinsert the largest letter in the prescribed corner.
It automatically gives a standard tableau, and all
previous rectangular compatibility conditions are unchanged.
For $h=1$ there is no additional condition.
For $h>1$ the new letter and the previous largest letter
are consecutive entries of the last source column.
The only new condition is that the new letter lie in a
strictly lower row.
For two consecutive entries $a,a+1$ in a standard tableau,
the latter lies in a lower row if and only if its column is
weakly to the left.  Indeed, if it lay both lower and
strictly to the right, the cell in the row of $a$ and the
column of $a+1$ would have an entry strictly between them.
If it does not lie lower, standardness forces it strictly
to the right: a weakly upper, weakly left position would
have a smaller entry.  Applying this observation to the
two largest letters gives exactly $c\le d$.
\end{proof}

\subsection{Splitting a column on configurations}

Return to a sequence with last rectangle $R_L=(w^h)$, where $w>1$, and retain $R_0$ and $\widehat R$ from the tableau splitting construction. Define $\jmath_R$ by adding a singular string of length
$h$ to each rigged partition $\nu^k$ with $1\le k<w$, and leaving all
other strings and labels unchanged.

\begin{lemma}[Column splitting]\label{lem:full-column-splitting}
The map
\[
 \jmath_R:\operatorname{RC}(\Lambda';R')
             \hookrightarrow\operatorname{RC}(\Lambda';\widehat R')
\]
is an injection. Here $R'$ denotes the list obtained by transposing each
rectangle in $R$, and similarly for $\widehat R'$, in the convention
of~\eqref{eq:full-general-sizes}. The map preserves every vacancy number.
Its image consists exactly of the configurations having a singular
string of length $h$ at every site $1\le k<w$.
\end{lemma}
\begin{proof}
The change in the prescribed size at site $k$ is $h\one_{1\le k<w}$,
which is exactly the size of the added row. For every $j\ge0$, the change
in $Q_j(\nu^k)$ is
\[
 \min(j,h)\one_{1\le k<w}.
\]
The change in the source term of the vacancy at site $k$ is
\[
 \min(j,h)(\one_{k=w-1}+\one_{k=1}-\one_{k=w}).
\]
The discrete second difference of the preceding change in $Q_j$ is the
negative of this expression. Thus the vacancy numbers are unchanged.
Existing riggings remain valid, and the new strings can be assigned their
vacancy numbers. Deleting one singular $h$-string from each indicated
site reverses the construction. Conversely, whenever these strings are
present, that deletion gives the required original sizes and vacancies
and leaves valid labels. Since equal strings are indistinguishable, the
deletion is unique.
\end{proof}

For a rigged configuration $C$, let $P_C^k(j)$ be its vacancy number,
let $J_C^k(j)$ be the largest label on a length-$j$ string at site $k$
(zero if there is no such string), and put
\[
 S_C^k(j)=P_C^k(j)-J_C^k(j).
\]
Admissibility says $S_C^k(j)\ge0$. In particular, if
$S_C^k(j)\ge1$, there is no singular length-$j$ string at that site.
We set $[a,b)=\{j\in\Z:a\le j<b\}$, allowing $b=\infty$;
an interval with both endpoints $\infty$ is empty.

\begin{lemma}[Barriers along one source column]\label{lem:full-column-barriers}
Suppose $C_h$ has a last source column of height $h$, and put
$C_i=\delta^{h-i}C_h$ for $0\le i\le h$. At the step $C_i\to C_{i-1}$,
write $u_i^0=i$, and let $u_i^k$ be the selected string length at site $k$,
with $u_i^k=\infty$ at and after the stopping site. For fixed $k$ the
sequence $u_1^k,\ldots,u_h^k$ is nondecreasing. Moreover,
$u_{i-1}^k<u_i^k$ whenever $i\ge2$ and $u_i^k<\infty$.
For every $k,j\ge1$ and $0\le t\le h$,
\begin{align}
 S_{C_t}^k(j)&\ge
       \sum_{i=t+1}^{h}\one_{u_i^k\le j<u_i^{k+1}},
                    \label{eq:full-suffix-barrier}\\
 S_{C_t}^k(j)&\ge
       \sum_{i=1}^{t}\one_{u_i^{k-1}\le j<u_i^k}.
                    \label{eq:full-prefix-barrier}
\end{align}
\end{lemma}
\begin{proof}
The strict assertion about finite selected lengths follows by induction
on $k$. Its initial value is $u_{i-1}^0=i-1<i=u_i^0$. If $u_i^k$ is
finite, the row selected in $C_i$ remains singular after shortening to
$u_i^k-1$ in $C_{i-1}$. By induction the next deletion reaches site $k$
with threshold at most $u_i^k-1$, so its shortest possible choice is at
most that length. Here $u_i^k\ge i\ge2$, so this candidate is a genuine
row. When $u_i^k=\infty$, the nonstrict comparison is automatic.

We prove~\eqref{eq:full-suffix-barrier} by downward induction on $t$.
For $t=h$ it is admissibility. Assume it at $t+1$. If
$j<u_{t+1}^k$, all terms of its desired right side vanish, by the
monotonicity just proved. If $j\ge u_{t+1}^k$, the vacancy-change formula
\eqref{eq:full-vacancy-change} gives
\[
 P_{C_t}^k(j)=P_{C_{t+1}}^k(j)
               +\one_{u_{t+1}^k\le j<u_{t+1}^{k+1}}.
\]
The shortened row cannot increase the largest label at length $j$:
at $j=u_{t+1}^k$ it removes a row, and at greater lengths it makes no
change. Thus the slack increases by at least the displayed indicator,
which proves the induction.

For~\eqref{eq:full-prefix-barrier}, proceed upward from $t=0$ using the
inverse deletion algorithm. If $j\ge u_t^k$, all its right-side terms
vanish. If $j<u_t^k$, the vacancy change in the inverse direction is
\[
 P_{C_t}^k(j)=P_{C_{t-1}}^k(j)
               +\one_{u_t^{k-1}\le j<u_t^k}.
\]
At these lengths the inverse insertion can only remove the old selected
row, of length $u_t^k-1$, and cannot increase the largest label. The slack
therefore increases by at least this indicator. This proves the second
induction. The same arguments apply when a selected length is $\infty$:
no row changes at that site, and the relevant interval formulas still
hold.
\end{proof}

\subsection{The split-image comparison}

Take $C_h$ for the list $\widehat R=(R_0,(1^h))$, and let
$C_i=\delta^{h-i}C_h$. Thus $C_0$ has list $R_0$. Split the last column
of the last rectangle of $R_0$, and put
\[
 D_h=\jmath_{R_0}(C_0),\qquad
 D_i=\delta^{h-i}D_h\quad(0\le i\le h).
\]
When $w=2$, the last rectangle of $R_0$ is already a column and
$\jmath_{R_0}$ is the identity. Denote the selected lengths in these two
chains by $u_i^k$ and $v_i^k$, with $u_i^0=v_i^0=i$. Denote their stopping
sites by $c_i$ and $d_i$, respectively. Independently of $C_h$, the
definition of $D_h$ gives
\begin{equation}\label{eq:full-comparison-forced}
 v_i^k=i\qquad(0\le k<w-1,\ 1\le i\le h).
\end{equation}
Indeed the new singular $h$-strings are successively shortened and remain
singular, while the successive initial thresholds are $h,h-1,\ldots,1$.

\begin{lemma}[Matching the two split images]\label{lem:full-split-image}
With this notation,
\begin{equation}\label{eq:full-split-equivalence}
 C_h\in\operatorname{im}\jmath_R
 \quad\Longleftrightarrow\quad d_i<c_i\quad(1\le i\le h).
\end{equation}
\end{lemma}
\begin{proof}
We prove both implications. No equality of counting functions is used.

\smallskip\noindent
\emph{Forward implication.}
Suppose $C_h$ has a singular $h$-string at each site $1\le k<w$.
Successive deletion then gives
\begin{equation}\label{eq:full-candidate-forced}
 u_i^k=i\qquad(0\le k<w,\ 1\le i\le h).
\end{equation}
We establish the following barrier, successively for $i=h,h-1,\ldots,1$:
\begin{equation}\label{eq:full-forward-cross-barrier}
 S_{D_i}^k(j)\ge
       \sum_{r=1}^{i}\one_{u_r^k\le j<u_r^{k+1}}.
\end{equation}
At $i=h$, apply~\eqref{eq:full-suffix-barrier} to $C_0$.
The passage from $C_0$ to $D_h$ preserves vacancies and only adds
singular $h$-strings at sites $k<w-1$. At these sites all intervals on
the right are empty by~\eqref{eq:full-candidate-forced}. At every other
site the labels are unchanged. This proves the initial cross-barrier.

Assume~\eqref{eq:full-forward-cross-barrier} at $i$. It implies
\begin{equation}\label{eq:full-forward-interlacing}
 u_i^{k+1}\le v_i^k\qquad(k\ge0).
\end{equation}
For $k=0$ this is equality, by~\eqref{eq:full-candidate-forced}.
For the induction step, the threshold for the choice $v_i^k$ is
$v_i^{k-1}\ge u_i^k$. The cross-barrier excludes singular strings at
all lengths in $[u_i^k,u_i^{k+1})$. Hence the next selected length is
at least $u_i^{k+1}$, or is $\infty$. In particular, at $k=d_i-1$ the
finite value $v_i^{d_i-1}$ implies that $u_i^{d_i}$ is finite.
Therefore $d_i<c_i$.

For $i>1$, we propagate the cross-barrier to $D_{i-1}$. If
$j\ge u_{i-1}^{k+1}$, all terms required at $i-1$ vanish, by
Lemma~\ref{lem:full-column-barriers}; admissibility suffices. Otherwise
$j<u_{i-1}^{k+1}$. If $v_i^k$ is finite, strict monotonicity of the
finite $u$-lengths and~\eqref{eq:full-forward-interlacing} give
\[
 j\le v_i^k-2.
\]
If $v_i^k=\infty$, no row at site $k$ is changed. In either case the
largest label at length $j$ is unchanged when passing from $D_i$ to
$D_{i-1}$, and its vacancy can decrease only by
\[
 \one_{v_i^{k-1}\le j<v_i^k}.
\]
Whenever this indicator is one, the interlacing inequalities give
$u_i^k\le j$, while $j<u_{i-1}^{k+1}\le u_i^{k+1}$. Thus the lost
unit is covered by the $r=i$ term of
\eqref{eq:full-forward-cross-barrier}. Its other terms give exactly the
cross-barrier at $i-1$. This completes the downward induction and proves
the forward implication.

\smallskip\noindent
\emph{Reverse implication.}
Suppose $d_i<c_i$ for every $i$. We establish, successively for
$i=1,\ldots,h$, the barriers
\begin{equation}\label{eq:full-reverse-cross-barrier}
 S_{C_{i-1}}^k(j)\ge
       \sum_{r=i}^{h}\one_{v_r^{k-1}\le j<v_r^k}.
\end{equation}
The prefix barrier~\eqref{eq:full-prefix-barrier} for the $D$-chain gives
this inequality at $D_h$. Removing the extra singular strings to recover
$C_0$ keeps every vacancy and can only decrease each largest label.
Hence~\eqref{eq:full-reverse-cross-barrier} holds at $i=1$.

Assume it at $i$. We claim
\begin{equation}\label{eq:full-reverse-interlacing}
 u_i^k\le v_i^{k-1}\qquad(k\ge1).
\end{equation}
For $k>d_i$ the right side is $\infty$. At $k=d_i$, the cross-barrier
excludes every singular string of length at least $v_i^{d_i-1}$ in
$C_{i-1}$. Since $d_i<c_i$, the inverse deletion inserts a cell at this
site. Its selected old length is $u_i^{d_i}-1$, so it is smaller than
$v_i^{d_i-1}$, proving the claimed inequality there.
Proceed downward in $k$. By the inverse algorithm and the induction
hypothesis, its selected old length is at most
$u_i^{k+1}-1<v_i^k$. The cross-barrier excludes singular lengths in
$[v_i^{k-1},v_i^k)$. Thus that selected old length is smaller than
$v_i^{k-1}$, proving~\eqref{eq:full-reverse-interlacing}. The convention
of a new row of length zero causes no exception, since all finite
$v_i^{k-1}$ are at least $i\ge1$.

For $i<h$, we propagate the barrier from $C_{i-1}$ to $C_i$ using the
inverse deletion. If $j<v_{i+1}^{k-1}$, the right side required at the
next step is zero. Otherwise $v_{i+1}^{k-1}$ is finite, and the strict
finite-length inequalities, including $v_i^0=i$, give
\[
 u_i^k\le v_i^{k-1}<v_{i+1}^{k-1}\le j.
\]
Both the old and new lengths of the inserted row are therefore less than
$j$, so the largest label at length $j$ is unchanged. The vacancy can
decrease only by $\one_{u_i^k\le j<u_i^{k+1}}$. If this indicator is
one, then
\[
 v_i^{k-1}\le j<u_i^{k+1}\le v_i^k,
\]
so the $r=i$ term in~\eqref{eq:full-reverse-cross-barrier} covers the
lost unit. This proves the next cross-barrier and completes the upward
induction.

Finally, every selected length satisfies $u_i^k\ge u_i^0=i$.
For $k<w$, equations~\eqref{eq:full-reverse-interlacing}
and~\eqref{eq:full-comparison-forced} give the reverse inequality.
Thus $u_h^k=h$ for $1\le k<w$, so the required singular $h$-strings
are present in $C_h$. Lemma~\ref{lem:full-column-splitting} proves that
$C_h\in\operatorname{im}\jmath_R$.
\end{proof}

\subsection{The recursive bijection}

\begin{theorem}[Ungraded KSS correspondence]\label{thm:kss-ungraded}
For every rectangle sequence $R$ and partition $\Lambda$ of $|R|$, there
is a bijection
\[
 \phi_R:\operatorname{CLR}(\Lambda;R)
            \longrightarrow\operatorname{RC}(\Lambda';R').
\]
It is uniquely characterized by the following rules. If the last rectangle
is a column, deleting its largest letter corresponds to $\delta$. If the
last rectangle has width greater than one, splitting its last column by
$\iota_R$ corresponds to $\jmath_R$.
\end{theorem}
\begin{proof}
Induct on the pair consisting of $|R|$ and the width of its last
rectangle, in lexicographic order. For the empty sequence both sets
consist only of their empty object. If $|\Lambda|\ne|R|$, both sets are
empty and can be omitted from the induction.

Suppose first that $R_L=(1^h)$. After deleting the largest tableau entry,
the remaining source has $h-1$ cells in its last column; omit that column
when $h=1$. By induction, the smaller-shape tableau sets are in bijection
with their configuration sets, and the column of the largest entry equals
the stopping site of the corresponding deletion. For $h=1$ both deletion
maps are bijections onto the disjoint unions over the possible removed
corners. For $h>1$, a smaller tableau lies in the image of tableau deletion
exactly when the column $c$ of the cell to be restored does not exceed
the column of its largest remaining entry, by
Lemma~\ref{lem:full-tableau-deletion}. The configuration image has the
identical condition $c\le\operatorname{rk}(C)$, by
Proposition~\ref{prop:full-deletion}. Induction identifies these columns
and stopping sites. The two images therefore agree, and the inverse
deletion maps give the desired unique bijection.

Now suppose $R_L=(w^h)$ with $w>1$. The induction hypothesis gives the
bijection for $\widehat R$, whose last width is one. To restrict it to
the images of $\iota_R$ and $\jmath_R$, take a tableau for $\widehat R$
and its configuration $C_h$. Delete the last $h$ letters to obtain
$T_0$ and $C_0$. Induction at the smaller size identifies these objects.
Splitting the final column of the preceding rectangle in $T_0$ corresponds
to forming $D_h=\jmath_{R_0}(C_0)$, again by induction at that smaller
size. Its successive deletion ranks are then the columns
$d_i$ of the preceding source column. Likewise the ranks $c_i$ of the
$C$-chain are the columns of the final source column.

Equation~\eqref{eq:full-tableau-split-image} and
Lemma~\ref{lem:full-split-image} now show that the known bijection for
$\widehat R$ takes one image onto the other. Hence
\[
 \phi_R=\jmath_R^{-1}\circ\phi_{\widehat R}\circ\iota_R
\]
is a well-defined bijection onto all configurations for $R$.
The defining rules also force this expression, proving uniqueness.
\end{proof}

\subsection{Equivalence with the direct insertion algorithm}

\begin{proposition}[The direct algorithm]\label{prop:full-direct-algorithm}
The bijection in Theorem~\ref{thm:kss-ungraded} is computed by the
following procedure. Process the letters of $T$ in increasing order.
If the current letter lies in column $c$ of $T$ and column $s$ of its
source rectangle, select strings successively at sites
$c-1,c-2,\ldots,s$. At each site choose a longest singular string whose
length does not exceed the preceding selected length; at the first site
there is no upper bound. If none exists, choose length zero. Add one cell
to each selected string, reset its label to its new vacancy number, and
leave all other labels unchanged.

If the current source rectangle has height $h$, and $t$ entries of its
column $s$ have been processed, compute the intermediate vacancies using
the completed rectangles and the two partial rectangles
\[
 (s^t),\qquad ((s-1)^{h-t}),
\]
with empty rectangles omitted.
\end{proposition}
\begin{proof}
We prove agreement one source column at a time, using the already proved
recursive bijection. A source column of width one is exactly the inverse
algorithm of Proposition~\ref{prop:full-deletion}, so consider the last
column of $R_L=(w^h)$, $w>1$.

Let $T_t$ retain $t$ of these $h$ last-column letters and all earlier
letters. View it first with source list
\[
 (R_1,\ldots,R_{L-1},((w-1)^h),(1^t)),
\]
and let $V_t$ be its recursively constructed configuration.
Because $V_h=\jmath_R(\phi_R(T))$, the forced selections in the forward
part of Lemma~\ref{lem:full-split-image} show that the inverse step
$V_{t-1}\to V_t$ grows a distinguished row from length $t-1$ to $t$
at each site $1\le k<w$. Remove these distinguished rows and call the
remaining rigged partitions $W_t$. At $t=0$ there is no such row, and
at $t=h$ one has $W_h=\phi_R(T)$.

We check the vacancies used on $W_t$. Its partial source is
\[
 (R_1,\ldots,R_{L-1},(w^t),((w-1)^{h-t})).
\]
Since $V_t$ has one extra length-$t$ row at sites $1\le k<w$, direct
substitution into the vacancy formula gives
\begin{equation}\label{eq:full-partial-source-correction}
 P_{V_t}^k(j)-P_{W_t}^k(j)
 =\one_{k=w-1}
   \bigl(\min(j,h)-\min(j,h-t)-\min(j,t)\bigr).
\end{equation}
For completeness, the row contribution is the second difference in $k$
of $\min(j,t)\one_{1\le k<w}$. The source difference is
\[
 \one_{k=w-1}\bigl(\min(j,h)-\min(j,h-t)\bigr)
      +\one_{k=1}\min(j,t)-\one_{k=w}\min(j,t).
\]
Adding these expressions gives
\eqref{eq:full-partial-source-correction}.

The bracket in~\eqref{eq:full-partial-source-correction} is nonpositive,
since $\min(j,h)\le\min(j,h-t)+\min(j,t)$. Hence
$P_{W_t}^k(j)\ge P_{V_t}^k(j)$ at every site and length: all retained
labels remain nonnegative and within their new vacancy bounds.
The prescribed sizes also agree. Indeed, the source terms subtracted
in~\eqref{eq:full-general-sizes} differ by
\[
 h(w-1-k)_+
 -\bigl(t(w-k)_++(h-t)(w-1-k)_+\bigr)
 =-t\one_{1\le k<w}.
\]
Thus the prescribed size for $V_t$ exceeds that for $W_t$ by exactly
$t$ at each site $1\le k<w$, which is the size of the removed row.
Consequently every $W_t$ is an admissible configuration for its stated
partial source, including the endpoints $t=0,h$.

In particular, at every site $k\ge w$ the strings, labels, and vacancies
of $V_t$ and $W_t$ coincide. The reverse greedy choices made by the
inverse deletion at these sites therefore coincide with the proposed
direct choices, starting at site $c-1$ and ending at site $w$. The
remaining inverse choices, at sites below $w$, only extend the
distinguished rows and disappear upon passing to $W_t$. All its other
labels stay unchanged. Its new labels at sites $k\ge w$ are its new
vacancies, by the equality of vacancies just proved. Thus
$W_{t-1}\to W_t$ is exactly the direct update. The index range is empty
when $c=w$; the same conclusion then holds without additions. The
tableau compatibility criterion ensures $c\ge w$.

At $t=0$ the direct construction agrees with the recursive construction
for the preceding columns, by induction. The preceding comparison
therefore gives agreement through $t=h$, at which point the correction
in~\eqref{eq:full-partial-source-correction} vanishes and
$W_h=\phi_R(T)$. This proves the proposition for every source column
and hence for the entire tableau.
\end{proof}

\section{The KSS fermionic formula in the required range}
\label{app:kss-special-grading}

We prove the specialization of the KSS fermionic formula
\cite[Theorem~2.10]{KSS02} used in the main text. The symmetric-function
identity already established there gives a weighted LR expansion.
We first express this expansion using column-standard tableaux, and
then calculate its grading under the singular-string map. The
ungraded bijection is proved in Appendix~\ref{app:kss}; no general KSS
statistic-preservation, embedding, evacuation or transpose theorem is
used below.

\subsection{The special shapes and a weighted LR rule}

Throughout this section let $P,Q\vdash n>0$, let $h,w$ be positive
integers, and assume
\begin{equation}\label{eq:special-kss-hypotheses}
 h\ge n,\qquad \ell(P),\ell(Q)\le h,\qquad w\ge Q_1.
\end{equation}
Pad $P,Q$ with zeros to length $h$, and put
\begin{align}
 E&=(w^h),\qquad R=(E,E,E),\notag\\
 B&=(w^h,w-Q_h,\ldots,w-Q_1),\notag\\
 \Gamma&=(w+P_1,\ldots,w+P_h,B).
 \label{eq:special-kss-shapes}
\end{align}
These are partitions, $|\Gamma|=3wh$, and $\ell(\Gamma)\le3h$.
The polynomial $K_{\Gamma;R}(q)$ has the combinatorial normalization
fixed in the main text.

For $a=1,2,3$, let
\[
 \mathcal B_a=\{(a-1)wh+1,\ldots,awh\},
\]
and let $Z_a$ be the standard tableau of shape $E$ on this alphabet,
filled successively down its columns.  As in the ungraded bijection,
$\operatorname{CLR}(\Gamma;R)$ is the set of standard tableaux $T$ of
shape $\Gamma$ for which the restriction to each alphabet
$\mathcal B_a$ rectifies to $Z_a$.
For such a tableau define
\begin{equation}\label{eq:special-kss-prefix-statistic}
 d(T)=\#\{\text{cells strictly to the right of column $w$ in }
                  T|_{\mathcal B_1\cup\mathcal B_2}\}.
\end{equation}
The restriction in this definition is a straight tableau, because its
entries are the smallest $2wh$ entries of $T$.

\begin{lemma}[A weighted prefix rule]\label{lem:special-kss-prefix-rule}
For the data in~\eqref{eq:special-kss-shapes},
\begin{equation}\label{eq:special-kss-prefix-rule}
 K_{\Gamma;R}(q)
   =\sum_{T\in\operatorname{CLR}(\Gamma;R)}q^{n+d(T)}.
\end{equation}
\end{lemma}
\begin{proof}
For $\theta\subseteq(w^h)$ put
\[
 \Omega_\theta=(w+\theta_1,\ldots,w+\theta_h,
                         w-\theta_h,\ldots,w-\theta_1).
\]
The symmetric-function identity~\eqref{eq:three-to-two} gives
\begin{equation}\label{eq:special-kss-coefficient-sum}
 K_{\Gamma;R}(q)
   =q^n\sum_{\theta\subseteq(w^h)}q^{|\theta|}
                           c^{\Omega_\theta}_{B,P}.
\end{equation}
The skew diagram $\Gamma/E$ is the disjoint union of a copy of $P$
in columns strictly greater than $w$ and a copy of $B$ in columns at
most $w$.  Its components have disjoint rows and columns.  Hence
ordinary skew adjunction gives
\[
 c^\Gamma_{\Omega_\theta,E}
 =\ip{s_{\Gamma/E}}{s_{\Omega_\theta}}
 =\ip{s_Ps_B}{s_{\Omega_\theta}}
 =c^{\Omega_\theta}_{B,P}.
\]

Every LR constituent of $s_E^2$ has at most $2h$ rows, by the ordinary
LR rule. Lemma~\ref{lem:two-rectangles} at $q=1$ and
Proposition~\ref{prop:K-one} show that $s_E^2$ is multiplicity-free,
with exactly the constituents $s_{\Omega_\theta}$ above.
The ordinary LR rule therefore supplies exactly one permissible prefix
tableau of each shape $\Omega_\theta$.  For a fixed such prefix, the
number of extensions to a tableau in
$\operatorname{CLR}(\Gamma;R)$ is
$c^\Gamma_{\Omega_\theta,E}$.  This is the usual rectification version
of the LR rule applied to the remaining skew diagram
$\Gamma/\Omega_\theta$ and the prescribed tableau $Z_3$.
The shape $\Omega_\theta$ has exactly $|\theta|$ cells to the right
of column $w$.  Grouping the tableaux by their prefix shape now
identifies~\eqref{eq:special-kss-coefficient-sum} with
\eqref{eq:special-kss-prefix-rule}.
This argument compares generating polynomials by their prefix shapes.
It does not require a pointwise assertion about the charge of an
arbitrary standardization of a semistandard LR tableau.
\end{proof}

\subsection{Configuration sizes and the source during an update}

The ungraded singular-string map sends these tableaux to rigged
configurations for the transposed data $(\Gamma';R')$.
For clarity, their size conditions are
\begin{equation}\label{eq:special-kss-sizes}
 N_i:=|\nu^i|
 =\sum_{t>i}\Gamma'_t-3h\max(w-i,0),\qquad i\ge1,
\end{equation}
with $\nu^0=\varnothing$ and all sufficiently late partitions empty.
Their source and vacancy numbers are
\begin{align}
 S_i(j)&=3\min(j,h)\mathbf1_{i=w},\notag\\
 P_i(j)&=Q_j(\nu^{i-1})-2Q_j(\nu^i)+Q_j(\nu^{i+1})+S_i(j).
 \label{eq:special-kss-vacancies}
\end{align}
Write $H_{ij}=(\nu^i)'_j$ and set
\begin{equation}\label{eq:special-kss-cocharge}
 c(\boldsymbol\nu)=\sum_{i,j\ge1}H_{ij}(H_{ij}-H_{i+1,j}),
 \qquad
 C(\boldsymbol\nu,J)=c(\boldsymbol\nu)+\sum_{i,j}|J^{i,j}|.
\end{equation}
Thus $c$ is the base cocharge and $C$ is total cocharge, with the
labels supplied by the direct, uncomplemented map.

\begin{lemma}[The height bound]\label{lem:special-kss-height-bound}
The sizes in~\eqref{eq:special-kss-sizes} satisfy
\begin{equation}\label{eq:special-kss-explicit-sizes}
 N_i=
 \begin{cases}
 \displaystyle\sum_{t=w-i+1}^{w}Q'_t,&1\le i\le w,\\[4pt]
 \displaystyle\sum_{t>i-w}P'_t,&i\ge w.
 \end{cases}
\end{equation}
In particular, $0\le N_i\le n$ and $N_w=n$.
Every string created by the direct singular-string algorithm on
$T\in\operatorname{CLR}(\Gamma;R)$ has length at most $n\le h$,
at every intermediate stage.
\end{lemma}
\begin{proof}
Reading the columns of~\eqref{eq:special-kss-shapes} gives
\[
 \Gamma'=(3h-Q'_w,\ldots,3h-Q'_1,P').
\]
Substituting in~\eqref{eq:special-kss-sizes} proves the two size
formulas and their bounds.

One can also check the size conditions directly from the algorithm.
Suppose an entry $x$ is in column $c$ of $T$ and column $c'$ of its
reference tableau $Z_a$.  Then $c\ge c'$: ordinary jeu de taquin
rectification moves entries only north or west, and the restriction of
$T$ to $\mathcal B_a$ rectifies to $Z_a$.
The algorithm adds one cell at precisely the sites
$i=c',\ldots,c-1$.  Therefore the total number of cells added at site
$i$ is
\begin{align*}
 \sum_x\mathbf1_{c'(x)\le i<c(x)}
 &=\sum_x\bigl(\mathbf1_{c(x)>i}-\mathbf1_{c'(x)>i}\bigr)\\
 &=\sum_{t>i}\Gamma'_t-3h\max(w-i,0)=N_i.
\end{align*}
At each site the algorithm only adds cells.  Every intermediate string
is therefore bounded in length by the final size $N_i$ of that site.
This proves the asserted height bound independently of any grading
theorem.
\end{proof}

We specify the sources immediately before and after one update.  Let
$x\in\mathcal B_a$ occur in row $t$ and column $c'$ of $Z_a$, where
$1\le t\le h$ and $1\le c'\le w$.  The $a-1$ preceding rectangles
are complete.  Immediately before processing $x$, the current partial
rectangle splits into
\[
 ((c')^{t-1}),\qquad ((c'-1)^{h-t+1});
\]
immediately after processing it, the two pieces are
\[
 ((c')^t),\qquad ((c'-1)^{h-t}).
\]
Empty pieces are omitted.  Thus for $i,j\ge1$ the two sources are
\begin{align}
 S_i^-(j)
  &=(a-1)\min(j,h)\mathbf1_{i=w}
     +\min(j,t-1)\mathbf1_{i=c'}
     +\min(j,h-t+1)\mathbf1_{i=c'-1},\notag\\
 S_i^+(j)
  &=(a-1)\min(j,h)\mathbf1_{i=w}
     +\min(j,t)\mathbf1_{i=c'}
     +\min(j,h-t)\mathbf1_{i=c'-1}.
 \label{eq:special-kss-update-sources}
\end{align}
These formulas also apply when $t=1$, when $t=h$, and at transitions
between blocks.  The terms with $i=c'-1=0$ never occur, since all
configuration sites have positive index.

\subsection{The local cocharge calculation}

\begin{lemma}[One-step grading change]\label{lem:special-kss-local-grading}
When the direct algorithm processes an entry from block $\mathcal B_a$
in column $c$ of $T$, its uncomplemented total cocharge changes by
\begin{equation}\label{eq:special-kss-local-grading}
 \Delta C=(a-1)\mathbf1_{c>w}.
\end{equation}
\end{lemma}
\begin{proof}
Let $c'$ be the column of this entry in $Z_a$.
If $c=c'$, no string changes.  Since $c'\le w$, both sides
of~\eqref{eq:special-kss-local-grading} are zero.  We may therefore
assume that the selected sites form the nonempty interval
\[
 I=\{c',c'+1,\ldots,c-1\},\qquad m=|I|.
\]
For $i\in I$, let $j_i-1$ be the old length of the selected singular
string and $j_i$ its new length.  A selected new string has old length
zero and old label zero.  The selection rule gives
\begin{equation}\label{eq:special-kss-selected-order}
 j_{c'}\le j_{c'+1}\le\cdots\le j_{c-1}.
\end{equation}
Put
\[
 z=\#\{i:i,i+1\in I,\ j_i=j_{i+1}\},\qquad
 D_{ij}=2H_{ij}-H_{i-1,j}-H_{i+1,j},
\]
where $H$ denotes the old configuration columns, and $H_{0j}=0$.
The update changes $H_{ij}$ by
$\varepsilon_{ij}=\mathbf1_{i\in I,\ j=j_i}$.
Expanding the quadratic expression for base cocharge gives
\begin{align}
 \Delta c
 &=\sum_{i,j}\varepsilon_{ij}D_{ij}
      +\sum_{i,j}\varepsilon_{ij}
                         (\varepsilon_{ij}-\varepsilon_{i+1,j})\notag\\
 &=\sum_{i\in I}D_{i,j_i}+m-z.
 \label{eq:special-kss-delta-base}
\end{align}

Write $P_i^-$ and $P_i^+$ for the old and new vacancies, using the
sources in~\eqref{eq:special-kss-update-sources}.  The old selected
label is $P_i^-(j_i-1)$, because the string is singular.  This remains
true for a new string since $P_i^-(0)=0$.  Its new label is
$P_i^+(j_i)$.  Consequently its label change is
\begin{align*}
 P_i^+(j_i)-P_i^-(j_i-1)
 ={}&S_i^+(j_i)-S_i^-(j_i-1)-D_{i,j_i}-2\\
 &+\mathbf1_{i-1\in I,\ j_{i-1}\le j_i}
   +\mathbf1_{i+1\in I,\ j_{i+1}\le j_i}.
\end{align*}
Indeed, the old vacancy difference from length $j_i-1$ to $j_i$
contributes $-D_{i,j_i}$; the added cell at site $i$ contributes $-2$;
and an added cell at a neighboring site contributes $+1$ exactly when
its new column index is at most $j_i$.
By~\eqref{eq:special-kss-selected-order}, the first neighbor indicators
sum to $m-1$ and the second sum to $z$.  All unselected labels are
unchanged.  Summing therefore gives
\begin{equation}\label{eq:special-kss-delta-labels}
 \Delta|J|
 =\sum_{i\in I}
       \bigl(S_i^+(j_i)-S_i^-(j_i-1)-D_{i,j_i}\bigr)
       -m-1+z.
\end{equation}
Adding~\eqref{eq:special-kss-delta-base}
and~\eqref{eq:special-kss-delta-labels} cancels every term involving
the old configuration and the equal-column count:
\begin{equation}\label{eq:special-kss-delta-total-source}
 \Delta C
 =\sum_{i\in I}\bigl(S_i^+(j_i)-S_i^-(j_i-1)\bigr)-1.
\end{equation}

It remains to evaluate these source contributions.  The partial
rectangle contributes only at site $c'$ in the selected interval,
because $c'-1\notin I$.  Its contribution is exactly one:
\[
 \min(j_{c'},t)-\min(j_{c'}-1,t-1)=1
 \qquad(j_{c'},t\ge1).
\]
This cancels the $-1$ in~\eqref{eq:special-kss-delta-total-source}.
The completed rectangles contribute only if $w\in I$, and their
contribution is then
\[
 (a-1)\bigl(\min(j_w,h)-\min(j_w-1,h)\bigr)
 =(a-1)\mathbf1_{j_w\le h}.
\]
Since $c'\le w$, the condition $w\in I$ is equivalent to $c>w$.
Lemma~\ref{lem:special-kss-height-bound} gives $j_w\le h$ whenever
that site is selected.  Substitution proves
\eqref{eq:special-kss-local-grading}.
\end{proof}

\begin{proposition}[The complete grading in this specialization]
\label{prop:special-kss-grading}
For $T\in\operatorname{CLR}(\Gamma;R)$ let
$\phi_R(T)=(\boldsymbol\nu,J)$ be its image under the direct
singular-string map.  Complement every rigging in its vacancy
rectangle, and denote this involution by $\theta_R$.
Then
\begin{equation}\label{eq:special-kss-final-grading}
 C\bigl(\phi_R(T)\bigr)=2n-d(T),\qquad
 C\bigl(\theta_R\phi_R(T)\bigr)=n+d(T).
\end{equation}
\end{proposition}
\begin{proof}
The initial configuration and labels are empty, so their total cocharge
is zero.  The first block is $Z_1$ itself and contains no cell to the
right of column $w$.  Block two contains $d(T)$ such cells.  The whole
shape $\Gamma$ has exactly $|P|=n$ cells to the right of column $w$,
so block three contains $n-d(T)$ such cells.
Summing Lemma~\ref{lem:special-kss-local-grading} over the three blocks
therefore gives
\[
 C\bigl(\phi_R(T)\bigr)=d(T)+2\bigl(n-d(T)\bigr)=2n-d(T).
\]

We next calculate the effect of complementing the labels.  For any
partitions $\alpha,\beta$,
\[
 \sum_{j\ge1}m_j(\alpha)Q_j(\beta)
       =\sum_{j\ge1}\alpha'_j\beta'_j.
\]
To see this, a row of length $r$ in $\alpha$ contributes exactly the
first $r$ columns of $\beta$ to either side.
Multiplying~\eqref{eq:special-kss-vacancies} by $m_j(\nu^i)$ and
summing gives
\begin{equation}\label{eq:special-kss-vacancy-area}
 \sum_{i,j}m_j(\nu^i)P_i(j)
       =3Q_h(\nu^w)-2c(\boldsymbol\nu)=3n-2c(\boldsymbol\nu).
\end{equation}
Here $Q_h(\nu^w)=|\nu^w|=n$ follows from
Lemma~\ref{lem:special-kss-height-bound}.
At a pair $(i,j)$, complementation replaces a partition $J^{i,j}$
in a rectangle of area $m_j(\nu^i)P_i(j)$ by one of size
$m_j(\nu^i)P_i(j)-|J^{i,j}|$.  Hence
\begin{align*}
 C(\boldsymbol\nu,\theta_RJ)
 &=c(\boldsymbol\nu)
     +\sum_{i,j}\bigl(m_j(\nu^i)P_i(j)-|J^{i,j}|\bigr)\\
 &=3n-C(\boldsymbol\nu,J).
\end{align*}
Combining this equality with the first identity proves the second.
\end{proof}

\subsection{The specialized fermionic identity}

\begin{theorem}[The required three-rectangle fermionic identity]
\label{thm:kss-special-fermionic}
Assume~\eqref{eq:special-kss-hypotheses} and define
$E,R,B,\Gamma$ by~\eqref{eq:special-kss-shapes}.
Then
\begin{equation}\label{eq:special-kss-fermionic}
 K_{\Gamma;E,E,E}(q)
 =\sum_{\substack{\boldsymbol\nu\text{ satisfying }
                         \eqref{eq:special-kss-sizes}\\
                    P_i(j)\ge0\text{ for all }i,j\ge1}}
 q^{c(\boldsymbol\nu)}
 \prod_{i,j\ge1}
   \qbinom{P_i(j)+m_j(\nu^i)}{m_j(\nu^i)},
\end{equation}
where the vacancies are those of~\eqref{eq:special-kss-vacancies}.
\end{theorem}
\begin{proof}
The ungraded bijection of Theorem~\ref{thm:kss-ungraded} is
\[
 \phi_R:\operatorname{CLR}(\Gamma;R)
              \longrightarrow\operatorname{RC}(\Gamma';R').
\]
Rigging complementation is an involution of its target, so
$\theta_R\phi_R$ is also a bijection.
Lemma~\ref{lem:special-kss-prefix-rule} and
Proposition~\ref{prop:special-kss-grading} give
\begin{align*}
 K_{\Gamma;R}(q)
 &=\sum_{T\in\operatorname{CLR}(\Gamma;R)}q^{n+d(T)}\\
 &=\sum_{(\boldsymbol\nu,J)\in
                  \operatorname{RC}(\Gamma';R')}
                 q^{c(\boldsymbol\nu)+\sum_{i,j}|J^{i,j}|}.
\end{align*}
For a fixed configuration, riggings at distinct pairs $(i,j)$ can be
chosen independently.  Their generating functions are Gaussian
polynomials by Lemma~\ref{lem:gaussian-box}.  Grouping the last sum by
its underlying configuration proves~\eqref{eq:special-kss-fermionic}.
\end{proof}

\begin{example}[The two possible prefix weights]
\label{ex:special-kss-grading}
Take $n=h=w=1$ and $P=Q=(1)$.  Then $E=(1)$ and $\Gamma=(2,1)$.
The two tableaux are
\[
 T_1=\begin{array}{cc}1&2\\3&\end{array},\qquad
 T_2=\begin{array}{cc}1&3\\2&\end{array}.
\]
Their prefix statistics are $d(T_1)=1$ and $d(T_2)=0$.
There is one underlying configuration, namely $\nu^1=(1)$, with
vacancy $P_1(1)=1$ and base cocharge one.  The direct algorithm gives
label zero for $T_1$ and label one for $T_2$, so their uncomplemented
total cocharges are one and two.  After complementation they are two
and one, exactly $n+d(T_1)$ and $n+d(T_2)$.  Therefore
\[
 K_{(2,1);(1),(1),(1)}(q)=q+q^2
            =q\qbinom{2}{1}.
\]
\end{example}

\paragraph{Scope.}
For the application to two-row Kronecker coefficients take
$h=n$, $w=\ell(\mu)$, $P=\lambda'$ and $Q=\mu'$.
The hypotheses~\eqref{eq:special-kss-hypotheses} hold for every pair
$\lambda,\mu\vdash n$.  The shape $\Gamma$ is exactly the transpose
used in~\eqref{eq:transpose-bridge}, so Theorem~\ref{thm:kss-special-fermionic} provides the entire fermionic input needed for the centered identity, but does not generalize to arbitrary $\Gamma$.  Outside this specialization, selected string lengths may
exceed $h$; the local source calculation retains the additional test
$\mathbf1_{j_w\le h}$ and no longer sums to $2n-d(T)$.
The ungraded bijection remains essential: the update calculation proves
the grading, while bijectivity establishes that every admissible rigged
configuration occurs exactly once.

\providecommand{\Gaus}[2]{\genfrac{[}{]}{0pt}{}{#1}{#2}_{q}}
\providecommand{\qfac}[1]{(q;q)_{#1}}

\section{An algebraic proof of the normalized KOH identity}
\label{sec:koh-algebraic}

For $r\geq0$ put
\[
 (q;q)_r=\prod_{i=1}^r(1-q^i),\qquad (q;q)_0=1,
 \qquad
 \Gaus{M}{r}=\frac{(q;q)_M}{(q;q)_r(q;q)_{M-r}}
 \quad(0\leq r\leq M).
\]
For $M\geq0$, set the Gaussian equal to zero when $r<0$ or $r>M$.
For a partition $\lambda$, write
\[
 \nstat(\lambda)=\sum_i(i-1)\lambda_i
       =\sum_j\binom{\lambda'_j}{2},\qquad
 b_\lambda(q)=\prod_{i\geq1}(q;q)_{m_i(\lambda)},\qquad
 Q_i(\lambda)=\sum_{j=1}^i\lambda'_j.
\]
The argument below is Macdonald's algebraic proof~\cite{Mac89},
with Hall's auxiliary partition identity~\cite{Hall38} proved explicitly.  We use the
normalized range $x\geq y$ so that every Gaussian upper index occurring
in the argument is nonnegative.  This avoids any extension convention
for Gaussians with negative upper indices.

\begin{lemma}[Finite $q$-binomial identities]
\label{lem:koh-qbinomial}
For $M\geq0$,
\begin{equation}
 \prod_{i=0}^{M-1}(1+tq^i)
 =\sum_{r=0}^M q^{\binom r2}\Gaus{M}{r}t^r.
 \label{eq:koh-finite-binomial}
\end{equation}
Consequently, for $a,k\geq1$,
\begin{equation}
 \Gaus{a+k-1}{k}
 =\sum_{r=1}^{\min(a,k)}
 q^{r(r-1)}\Gaus{a}{r}\Gaus{k-1}{k-r}.
 \label{eq:koh-vandermonde}
\end{equation}
Finally, for an integer $N$ and $k\geq0$, define the Laurent rational function
\[
 G(N,k)=\frac{\prod_{j=1}^k(1-q^{N+j})}{(q;q)_k}.
\]
Then
\begin{equation}
 G(N,k)=\sum_{r=0}^k
 \frac{q^{Nr}}{(q^{-1};q^{-1})_r(q;q)_{k-r}}.
 \label{eq:koh-A}
\end{equation}
If $N+k\geq0$, this is the Gaussian $\Gaus{N+k}{k}$, including its zero
value when $N<0$.
\end{lemma}

\begin{proof}
Induction on $M$ proves~\eqref{eq:koh-finite-binomial}: multiplication by
the last factor gives the usual Gaussian Pascal recurrence, which also
follows directly from the displayed factorial definition.
Split its left-hand side for $M=a+k-1$ into factors with exponents
$0,\ldots,k-2$ and $k-1,\ldots,k+a-2$, and compare coefficients of $t^k$.
The contribution taking $r$ factors from the second block has, after
division by $q^{\binom k2}$, exponent
\[
 \binom{k-r}{2}+\binom r2+(k-1)r-\binom k2=r(r-1).
\]
This proves~\eqref{eq:koh-vandermonde}.
Replacing $t$ by $-q^{N+1}$ in~\eqref{eq:koh-finite-binomial} with $M=k$
and dividing by $(q;q)_k$ gives~\eqref{eq:koh-A}, since
\[
 (q^{-1};q^{-1})_r=(-1)^rq^{-r(r+1)/2}(q;q)_r.
\]
When $-k\leq N<0$, the numerator defining $G(N,k)$ has a factor $1-q^0$;
the last assertion follows.
\end{proof}

\begin{lemma}[Hall's partition identity]
\label{lem:koh-hall}
For $k\geq0$,
\begin{equation}
 \sum_{\lambda\vdash k}\frac{q^{2\nstat(\lambda)}}{b_\lambda(q)}
 =\frac1{(q;q)_k}.
 \label{eq:koh-hall}
\end{equation}
\end{lemma}

\begin{proof}
We first prove the finite identity
\begin{equation}
 H_{a,k}:=
 \sum_{\substack{\lambda\vdash k\\\ell(\lambda)\leq a}}
 \frac{q^{2\nstat(\lambda)}}{b_\lambda(q)}
 \frac{(q;q)_a}{(q;q)_{a-\ell(\lambda)}}
 =\Gaus{a+k-1}{k}
 \qquad(a\geq1)
 \label{eq:koh-hall-finite}
\end{equation}
by induction on $k$.  The case $k=0$ is immediate.  If
$\ell(\lambda)=r$, remove the first column to obtain $\mu\vdash k-r$,
where $\ell(\mu)\leq r$.  Then
\[
 \nstat(\lambda)=\nstat(\mu)+\binom r2,\qquad
 b_\lambda(q)=(q;q)_{r-\ell(\mu)}b_\mu(q).
\]
Grouping the sum by $r$ consequently gives
\[
 H_{a,k}=
 \sum_{r=1}^{\min(a,k)}
 q^{r(r-1)}\Gaus{a}{r}H_{r,k-r}.
\]
The induction hypothesis and~\eqref{eq:koh-vandermonde} prove
\eqref{eq:koh-hall-finite}.
Let $a$ tend to infinity coefficientwise in the formal power series ring
$\mathbb Q[[q]]$.  For each of the finitely many partitions of $k$,
the factorial ratio in~\eqref{eq:koh-hall-finite} tends to $1$, whereas
its right-hand side tends to $1/(q;q)_k$.  This proves~\eqref{eq:koh-hall}.
\end{proof}

\begin{proof}[Proof of Theorem~\ref{thm:koh-algebraic}]
First allow all $\mu\vdash y$ and interpret each factor as $G(p_j,u_j)$
from Lemma~\ref{lem:koh-qbinomial}.  Expand every factor using
\eqref{eq:koh-A}.  Choosing an integer $r_j$ between $0$ and $u_j$
amounts to splitting the multiset of parts of $\mu$ into two partitions
$\rho,\sigma$, with $m_j(\rho)=r_j$ and
$m_j(\sigma)=u_j-r_j$.  Thus $\mu=\rho\cup\sigma$ and
$\mu'=\rho'+\sigma'$.
The exponent contributed by this choice is
\begin{align*}
 2\nstat(\mu)+\sum_j p_j(\mu)m_j(\rho)
 &=2\nstat(\mu)+(x+2)|\rho|
        -2\sum_i\mu'_i\rho'_i\\
 &=x|\rho|-2\nstat(\rho)+2\nstat(\sigma).
\end{align*}
The denominator is $b_\rho(q^{-1})b_\sigma(q)$.  Summing first over
$\mu$, and then over its splittings, gives
\begin{align*}
 &\sum_{\mu\vdash y}q^{2\nstat(\mu)}\prod_jG(p_j(\mu),m_j(\mu))\\
 &\quad=\sum_{r=0}^y q^{xr}
 \left(\sum_{\rho\vdash r}
       \frac{q^{-2\nstat(\rho)}}{b_\rho(q^{-1})}\right)
 \left(\sum_{\sigma\vdash y-r}
       \frac{q^{2\nstat(\sigma)}}{b_\sigma(q)}\right)\\
 &\quad=\sum_{r=0}^y
       \frac{q^{xr}}{(q^{-1};q^{-1})_r(q;q)_{y-r}}
 =\Gaus{x+y}{y}.
\end{align*}
Here we used Hall's identity, also with $q$ replaced by $q^{-1}$,
and finally~\eqref{eq:koh-A}.

It remains to justify the zero convention in the stated positive sum.
Every occupied Gaussian upper index $p_j+u_j$ is nonnegative.  For
$j\geq2$, this follows from $Q_j(\mu)\leq y$ and $x\geq y$:
\[
 p_j+u_j\geq y(j-2)+2j+u_j\geq0.
\]
For $j=1$, use $y\geq2\ell(\mu)-m_1(\mu)$ to obtain
\[
 p_1+u_1=x+2-2\ell(\mu)+m_1(\mu)\geq x+2-y\geq0.
\]
Thus if an occupied width $p_j$ is negative, the corresponding factor
is zero by Lemma~\ref{lem:koh-qbinomial}.  Such terms may be removed.

Finally,
\[
 \sum_j u_jp_j
 =(x+2)y-2\sum_i(\mu'_i)^2
 =xy-4\nstat(\mu).
\]
Each Gaussian has degree $u_jp_j$ and is symmetric about half that degree,
by complementing partitions in its rectangle.  After the shift
$q^{2\nstat(\mu)}$, the common symmetry center is $xy/2$.
\end{proof}

\section{Normalization and specialization of the PPS framework}
\label{app:pps-framework}

We record the normalization and specialization arguments used
in Section~\ref{sec:forests}. The tree expansion and marking rule are
given in \cite[Proposition~3.4 and Lemmas~4.1--4.2]{PPS26}, with the
normalization of Gaussian sides stated in
Definition~\ref{def:normalized-koh-tree}. The algebraic KOH identity
itself is proved in Appendix~\ref{sec:koh-algebraic}.

\subsection{Gaussian trees and homogenization}

\begin{proof}[Proof of Proposition~\ref{prop:normalized-koh-expansion}]
At an expansion vertex with normalized sides $(x,y)$, write
$u_j=m_j(\eta)$ and $p_j=(x+2)j-2Q_j(\eta)$. The elementary identity
\eqref{eq:Q-dot-product} gives
\begin{equation}\label{eq:pps-local-area}
 \sum_j u_jp_j
 =(x+2)y-2\sum_j(\eta'_j)^2
 =xy-4\nstat(\eta).
\end{equation}
Every retained child has positive area, and all omitted children have
area zero. If $\eta\ne(y)$, then $\nstat(\eta)\ge1$, so every child
has area at most $xy-4$. If $\eta=(y)$, the only child has sides
$(xy,1)$ and is a factor leaf. Thus along any path every expansion
decreases the positive integer area, except for a final step to a
factor leaf. There are finitely many possible labels at a vertex,
and a uniform bound on the path length for each fixed root area.
This proves that each tree is finite and that only finitely many
trees are possible.

For area zero the assertion is the empty-tree convention; for a root
with normalized height one it is
$\qbinom{x+1}{1}=1+q+\cdots+q^x$. For every other root, apply
Theorem~\ref{thm:koh-algebraic}. Its summand indexed by $\eta$ has
shift $2\nstat(\eta)$ and one factor for each occupied $j$.
The factors of width zero are one. Interchanging the two sides of
each remaining Gaussian leaves it unchanged. Induction on area,
with the single-row case handled by its factor leaf, now gives
\[
 \qbinom{a+b}{b}
 =\sum_{T\in\mathcal T(a,b)}q^{S(T)}
      \prod_{i=1}^{L(T)}(1+q+\cdots+q^{d_i(T)}).
\]
The recursive choices of $\eta$ and its ordered subtrees specify
exactly one tree, so the expansion has no multiplicity beyond that
of these choices. Sum~\eqref{eq:pps-local-area} over all expansion
vertices. The areas of internal children cancel, leaving
$ab=2S(T)+\sum_i d_i(T)$.
\end{proof}

\begin{proof}[Proof of Lemma~\ref{lem:homogeneous-gaussian}]
The first identity is the Gaussian specialization in
\cite[Section~3.2]{PPS26}. In
\eqref{eq:gaussian-plethysm-product}, each proposed summand is
homogeneous of degree $2e+\sum_{i,j}u_{ij}p_{ij}=n$.
Theorem~\ref{thm:centered-kirillov} identifies the specialization of the sum at
$(1,q)$ with $F_{\lambda,\mu}(q)=(s_\lambda*s_\mu)(1,q)$.
The map $f(x,y)\mapsto f(1,q)$ is injective on homogeneous
polynomials of fixed degree, since it sends
$x^{n-r}y^r$ to $q^r$. This proves the homogeneous identity.
\end{proof}

\subsection{Successive differences and the leaf labels}

We recall the two-factor statement \cite[Lemma~4.1]{PPS26}.

\begin{proposition}[PPS, Lemma~4.1]\label{prop:pps-product-rule}
Let $A(q)=\sum_{i=0}^r a_iq^i$ and
$B(q)=\sum_{j=0}^s b_jq^j$ be symmetric unimodal polynomials with
nonnegative coefficients, of degrees $r$ and $s$. Put
$a_{-1}=b_{-1}=0$. If $C(q)=A(q)B(q)=\sum_k c_kq^k$, then
for $0\le k\le(r+s)/2$,
\begin{equation}\label{eq:pps-product-rule}
 c_k-c_{k-1}
 =\sum_{\substack{0\le i\le r/2,\ 0\le j\le s/2\\
       0\le k-i-j\le\min(r-2i,s-2j)}}
       (a_i-a_{i-1})(b_j-b_{j-1}).
\end{equation}
\end{proposition}

The two-variable Pieri rule gives the highest-weight interpretation.
The identity
\[
 (xy)^c h_H(x,y)=s_{(H+c,c)}(x,y)
\]
shows that each marking specifies one successive two-variable Pieri
choice. Its terminal value $H_t$ is the highest weight for
$\mathfrak{sl}_2$, while $c_t$ records the determinant exponent.
The count uses these explicit choices, so it does not require the
construction of a crystal for the original Kronecker product.

\subsection{The rectangular-square specialization}

\begin{proof}[Configuration for Proposition~\ref{prop:rectangle-square}]
The rectangular identity is \cite[Lemma~1.3]{PPS26}; see also
\cite[proof of Lemma~3.1]{PP14}.

The corresponding configuration is
\[
 \nu^i=(p^i)\quad(0\le i\le u),\qquad
 \nu^{u+t}=(p^{u-t})\quad(0\le t\le u).
\]
At every occupied pair except $(u,p)$ its vacancy is zero.
At $(u,p)$ its multiplicity and vacancy are $u$ and $p$.
Thus the configuration is admissible, has $A=pu=n$ and $e=0$,
and contributes the entire Gaussian. Every admissible configuration
contributes a nonzero polynomial with nonnegative coefficients to
\eqref{eq:centered-kirillov}. There can therefore be no second
configuration. The forest rule becomes one normalized KOH tree,
with precisely the PPS cumulative leaf marks.
\end{proof}

\end{document}